%% file: main.tex
\documentclass[11pt,letterpaper,reqno]{amsart}
\usepackage[foot]{amsaddr}
\usepackage[margin=1in]{geometry}
\usepackage{amsmath,amsthm,amsfonts,amssymb,mathrsfs}
\usepackage{hyperref,color,enumerate}
\usepackage{graphicx}
\usepackage{pgfplots}
\usepgfplotslibrary{groupplots}
\pgfplotsset{compat=1.18}

\def\R{\mathbb{R}}

\def\g{\mathbf{g}}
\def\e{\mathbf{e}}
\def\r{\mathbf{r}}
\def\s{\mathbf{s}}
\def\u{\mathbf{u}}
\def\v{\mathbf{v}}
\def\x{\mathbf{x}}
\def\y{\mathbf{y}}
\def\z{\mathbf{z}}
\def\w{\mathbf{w}}

\def\P{\mathbb{P}}
\def\C{\mathbb{C}}
\def\E{\mathbb{E}}
\def\N{\mathbb{N}}
\def\1{\mathbf{1}}
\def\cA{\mathcal{A}}

\def\cR{\mathcal{R}}

\def\cN{\mathcal{N}}

\def\bD{\mathbf{D}}

\def\Im{\operatorname{Im}}
\def\Re{\operatorname{Re}}
\def\op{\mathrm{op}}

\def\eps{\varepsilon}
\def\Oprec{O_{\prec}}

\def\Tr{\operatorname{Tr}}

\def\supp{\operatorname{supp}}
\def\rank{\operatorname{rank}}
\def\spec{\operatorname{spec}}

\def\<{\langle} % Angle brackets
\def\>{\rangle}

\newtheorem{theorem}{Theorem}[section]
\newtheorem{lemma}[theorem]{Lemma}

\newtheorem{assumption}{Assumption}

\theoremstyle{definition}
\newtheorem{defi}[theorem]{Definition}
\newtheorem{example}[theorem]{Example}

\numberwithin{equation}{section}
\numberwithin{figure}{section}
\numberwithin{table}{section}

\allowdisplaybreaks

\title[Edge universality under quadratic form concentration]{Tracy-Widom-Airy
statistics at each spectral edge for sample covariance matrices with non-linear data}
\author{Renyuan Ma}
\email{jack.ma.rm2545@yale.edu}

\author{Zhou Fan}
\email{zhou.fan@yale.edu}

\author{Theodor Misiakiewicz$^{\ast}$}
\email{theodor.misiakiewicz@yale.edu}

\address{$^{\ast}$Department of Statistics and Data Science, Yale University}

\begin{document}

\begin{abstract}
The Tracy-Widom distribution and Airy kernel statistics for the
largest eigenvalues of sample covariance matrices form a cornerstone of
multivariate statistical theory, enabling principled procedures for
disambiguating signal from noise in high-dimensional data. With a few
exceptions, the mathematical theory establishing convergence to this
Tracy-Widom-Airy limit has largely been restricted to data of the linear form $\x=T\z$ where $\z$ has independent entries, although
numerical evidence suggests a much broader universality of this limit for
non-linear data.
In this work, for any data distribution with general population covariance and
satisfying a concentration property for quadratic forms, we establish
the validity of the Tracy-Widom-Airy limit for the joint distribution of the
$k$ largest eigenvalues of the sample covariance matrix, and of the $k$ largest/smallest eigenvalues
at each regular edge of the bulk spectrum.
The proof verifies the loop equation hierarchy recently shown by Bourgade and Huang \cite{bourgade2026loop} to
characterize Tracy-Widom-Airy statistics,
using as input recently developed local laws for the sample covariance model
under similar (non-linear) data assumptions.
\end{abstract}

\maketitle

\section{Introduction}

Tracy-Widom-Airy statistics \cite{tracy1994level,tracy1996orthogonal} for the
largest eigenvalues of real and complex sample covariance matrices
\cite{johansson2000shape,johnstone2001distribution}
have formed a cornerstone of multivariate statistical theory for several
decades, underlying many principled hypothesis testing procedures for
disambiguating low-rank signal from statistical noise in high-dimensional data
\cite{kritchman2008determining,kritchman2009non,onatski2009testing,bianchi2011performance,cai2020limiting,ding2022tracy}.
Applications span principal components analysis in statistics \cite{johnstone2007high},
the identification of population structure in genetics \cite{patterson2006population},
and factor analysis in econometrics and finance \cite{onatski2010determining},
and we refer to \cite{paul2014random,johnstone2018pca} for reviews.

The earliest statistical developments of this theory \cite{johansson2000shape,johnstone2001distribution}
established Tracy-Widom-Airy limits for the 
largest eigenvalues of the sample covariance matrix
\[\widehat \Sigma=\frac{1}{n}\sum_{i=1}^n \x_i\x_i^*\]
constructed from (real or complex) Gaussian data
$\x_1,\ldots,\x_n \overset{iid}{\sim} \cN(0,I_{d \times d})$,
with identity population covariance $\Sigma=I_{d \times d}$.
A substantial body of literature has since extended this theory in many directions,
including:
\begin{enumerate}
\item For Gaussian data
$\x_1,\ldots,\x_n \overset{iid}{\sim} \cN(0,\Sigma)$ with non-identity covariance, under a deterministic
regularity condition on the edge behavior of the asymptotic ``bulk''
eigenvalue law, Tracy-Widom fluctuations have been shown for the
largest eigenvalue of $\widehat\Sigma$ in
\cite{elkaroui2007tracy,onatski2008tracy,lee2016tracy} and for the largest/smallest eigenvalue
at each regular spectral edge in \cite{hachem2016fluctuations,fan2022tracy}.
\item For non-Gaussian data of the linear form $\x=T\z$, where $TT^*=\Sigma$ and $\z$
has independent standardized entries, universality
of the Tracy-Widom-Airy statistics has been shown in
\cite{soshnikov2002note,peche2009universality,feldheim2010universality,pillai2014universality,bao2015universality,lee2016tracy,knowles2017anisotropic,ding2018necessary}.
\item Quantitative rates of convergence to the Tracy-Widom law have been
studied in both Gaussian and non-Gaussian settings in
\cite{elkaroui2006rate,ma2012accuracy,schnelli2023convergence,wang2024quantitative}.
\item Tracy-Widom fluctuations of the largest eigenvalue have also been
shown for a variety of statistical random matrix models beyond the sample covariance model
--- including MANOVA $F$-test matrices \cite{johnstone2008multivariate}, sample correlation
matrices \cite{pillai2012edge,bao2012tracy}, canonical correlation matrices
\cite{han2018unified,yang2022sample},
nonparametric Spearman's-$\rho$ and Kendall's-$\tau$ rank correlation matrices
\cite{bao2019tracy},
and sample covariance and Gram matrices with dependent or heterogeneous
observations \cite{yang2019edge,ding2022tracy}. These results
typically assume independent coordinates for the data $\x$ or some analogue of the linear/separable assumption
$\x=T\z$.
\end{enumerate}

Despite the nomenclature of ``universality'' for the second set of
developments above, these results arguably remain quite non-universal from a
statistical perspective, as they require the coordinates of $\x \in \R^d$ to be
independent when $\Sigma=I$ or, more generally, to be defined from a vector
$\z$ with independent coordinates via a linear map $\x=T\z$. In many
statistical settings, there is no particular reason
why data should have this form, and indeed, we believe that such an assumption
may fail in certain applications of the Tracy-Widom theory in which the Tracy-Widom law nonetheless appears empirically valid. Extensions of this
theory beyond data with independent entries have been obtained in the
special cases of unconditionally log-concave distributions with $\Sigma=I$
\cite{bao2025extreme} and certain classes of elliptical distributions
\cite{jun2022tracy,ding2025tracy},
suggesting a more general universality principle that encompasses
non-linear distributions of data $\x \in \R^d$.

In this paper, we show that two recent developments in
random matrix theory --- a characterization of the Airy point process via a
loop equation hierarchy in the breakthrough work of Bourgade and
Huang \cite{bourgade2026loop}, and the development of optimal local laws for
sample covariance matrices with non-linear data by Paquette, Wang, and the
authors \cite{fan2026anisotropic,ma2026anisotropic} ---
imply this broader Tracy-Widom-Airy universality for general
distributions of (real-valued) data $\x \in \R^d$ satisfying a mild moment assumption $\E\|\x\|_2^k \leq d^{C_k}$ and a simple
concentration condition for quadratic forms,
\begin{equation}\label{eq:concentrationintro}
\P[\,|\x^\top A \x-\E \x^\top A\x| \geq d^\eps\|A\|_F\,] \leq Cd^{-D} \text{ for any }
\eps,D>0,\text{ any deterministic } A \in \R^{d \times d},
\end{equation}
and some constant $C \equiv C(\eps,D)>0$. This general condition
covers the linear/separable setting $\x=T\z$ \cite[Lemma B.26]{bai2010spectral}
but also many non-linear data distributions, and we discuss a few examples below.
Under this condition, our main result shows that for any fixed $k \geq 1$,
as $n,d \to \infty$ proportionally,
\begin{equation}\label{eq:Airyintro}
  \P[c_*^{-1}n^{2/3}(\lambda_1-E_*)
\leq s_1,\ldots,c_*^{-1}n^{2/3}(\lambda_k-E_*)\leq s_k]
 \to \P[\cA_1 \leq s_1,\ldots,\cA_k \leq s_k]
\end{equation}
where $\lambda_1,\ldots,\lambda_k$ are the $k$ largest (resp.~smallest) eigenvalues
of $\widehat\Sigma$ near any upper (resp.\ lower) regular edge $E_*$ of the spectrum,
$c_*$ is a constant determined by the scaling of the
eigenvalue density at that edge, and $\cA_1>\cA_2>\ldots$ are the ordered points
of the $\mathrm{Airy}_1$ point process. In particular,
\begin{equation}\label{eq:TWintro}
\P[c_*^{-1}n^{2/3}(\lambda_1-E_*) \leq s] \to F_1(s)
\end{equation}
where $F_1(\cdot)$ is the Tracy-Widom distribution
\cite{tracy1996orthogonal}.

Most recently, while this manuscript was in preparation,
independent work of Chen and Lyu \cite{chen2026tracy} established the Tracy-Widom limit
\eqref{eq:TWintro} for the largest eigenvalue of $\widehat\Sigma$ under a
condition similar to \eqref{eq:concentrationintro}  and an additional quantitative invertibility assumption for $\Sigma$, using the local law
of \cite{fan2026anisotropic} and the three-step dynamical approach to universality
of \cite{erdos2017dynamical}, which builds upon previous results of \cite{lee2016tracy,ding2022tracy}. Here, we establish the full Tracy-Widom-Airy limit \eqref{eq:Airyintro} for the joint distribution of $k$ eigenvalues at each regular edge of the spectrum, using a different proof strategy based on verifying the loop equation hierarchy. We note that previous proofs of the Tracy-Widom limit for $k=1$ were quite involved even in the setting of real Gaussian data
$\x \sim \cN(0,\Sigma)$ \cite{lee2016tracy,fan2022tracy}, and these works had omitted the detailed proofs of the full joint limit for $k>1$; our paper thus also provides a complete and simpler proof of these results for Gaussian data, which is newly enabled by \cite{bourgade2026loop}. This joint limit of $k$ eigenvalues enables, among other applications, statistical
hypothesis tests using the gap statistics between these eigenvalues
\cite{onatski2009testing}.

We close this introduction with four illustrative classes of data
distributions and applications that fall under our assumptions.

\begin{example}\label{ex:lipschitz}
Let $\z \sim \cN(0,I_{d \times d})$, and let $\x=F(\z)-\E F(\z)$
for any (possibly non-linear) Lipschitz map $F$ with uniformly bounded
Lipschitz constant. This includes data generated by
deep neural networks with Lipschitz activations, or by normalizing-flow
generative models with Lipschitz transport maps.
Then $\x$ satisfies \eqref{eq:concentrationintro} by concentration
of Gaussian measure. More generally, $\x$ satisfies \eqref{eq:concentrationintro}
whenever $\z \in \R^d$ satisfies a dimension-free log-Sobolev inequality; see \cite[Example 2.11]{ma2026anisotropic} and the
discussion in \cite{louart2018concentration} for details.
\end{example}

\begin{example}\label{ex:log-concave}
Let $\x$ have any mean-zero log-concave distribution on
$\R^d$ --- for example, the uniform distribution on a convex body --- whose covariance
$\Sigma=\E\x\x^\top$ is uniformly bounded in operator norm. Then $\x$
satisfies \eqref{eq:concentrationintro} by the KLS-inequality and
the arguments of \cite{bao2025extreme}; see \cite[Example 2.9]{ma2026anisotropic} for details.
\end{example}

\begin{example}\label{ex:markov}
Let $\x \in \R^d$ have mean-zero uniformly bounded coordinates $x_1,\ldots,x_d$
that form a Markov chain $x_{i+1} \sim K_i(\cdot \mid x_{i})$, such that
$\sup_{x,y} \|K_i(\cdot \mid x)-K_i(\cdot \mid
y)\|_\text{TV} \leq 1-c$ for all $i=1,\ldots,d-1$ and some constant $c>0$. Then $\x$
satisfies \eqref{eq:concentrationintro} by the convex concentration
property shown in \cite{samson2000concentration} and the Hanson-Wright inequality of \cite{adamczak2015note};
see also \cite[Example 2.7]{ma2026anisotropic}. More generally, if $\x$ has mean-zero bounded
coordinates, then it satisfies \eqref{eq:concentrationintro} under
various notions of sufficiently weak dependence between its coordinates
as discussed in \cite{samson2000concentration}.
\end{example}

\begin{example}
Our results also recover the Tracy-Widom limit for the largest eigenvalues of certain correlation matrices when the data have independent coordinates. Consider i.i.d.\ samples $\x_1,\ldots,\x_n \in \R^d$ having independent mean-zero coordinates with uniformly bounded moments of each order $k \geq 1$. For $j = 1,\ldots,d$, let $\x^{(j)} \in \R^n$ collect the $j$th coordinates of the $n$ samples, let $\y^{(j)}$ be the vector of ordered ranks (in $1,\ldots,n$) of the values in $\x^{(j)}$, and let
\[\s^{(j)}=\frac{\x^{(j)}-\frac{1}{n}\1\1^\top\x^{(j)}}{\|\x^{(j)}-\frac{1}{n}\1\1^\top\x^{(j)}\|_2},
\qquad \r^{(j)}=\frac{\y^{(j)}-\frac{1}{n}\1\1^\top\y^{(j)}}{\|\y^{(j)}-\frac{1}{n}\1\1^\top\y^{(j)}\|_2}\]
be the standardized versions of $\x^{(j)}$ and $\y^{(j)}$ with mean 0 and variance $1/n$, and consider
\[S=\big(\s^{(i)\top}\s^{(j)}\big)_{i,j=1}^d \in \R^{d \times d}, \qquad R=\big(\r^{(i)\top}\r^{(j)}\big)_{i,j=1}^d \in \R^{d \times d}.\]
These are the Pearson correlation and Spearman rank correlation matrices, respectively, of the data $\x_1,\ldots,\x_n$.
Under these assumptions, $\x^{(j)}$ satisfies \eqref{eq:concentrationintro} (see, e.g., \cite[Lemma B.26]{bai2010spectral}), and $\y^{(j)}$ also satisfies \eqref{eq:concentrationintro} by the convex concentration property shown in \cite[Theorem 3.1]{adamczak2016circular} and the Hanson-Wright inequality of \cite{adamczak2015note}. Then it is readily checked that $\sqrt{d}\,\s^{(j)}$ and $\sqrt{d}\,\r^{(j)}$ also satisfy \eqref{eq:concentrationintro}, so our results (reversing the roles of $n$ and $d$) imply a Tracy-Widom-Airy limit for the largest eigenvalues of $\sum_{j=1}^d \s^{(j)}\s^{(j)\top}$ and $\sum_{j=1}^d \r^{(j)}\r^{(j)\top}$. These matrices have the same eigenvalues as $S$ and $R$ up to a set of $|n-d|$ zeros, implying the same Tracy-Widom-Airy limits for $S$ and $R$.
\end{example}

\subsection*{Notation}
For a positive integer $k$, we write $[k]=\{1,\ldots,k\}$. We denote by $\e_1,\e_2,\ldots$ the standard basis vectors of $\R^d$ or $\R^n$, as determined by the context. For a vector $\v$ and a matrix $A$, we write $\v[\alpha]$ and $A[\alpha,\beta]$ for their entries. We write $A^*$ for the conjugate transpose of $A$ (so that $A^*=A^\top$ when $A$ is real), $|A|=(A^*A)^{1/2}$, and $\|A\|_\op$, $\|A\|_F$, and $\|A\|_1=\Tr|A|$ for the operator, Frobenius, and trace norms of $A$. We set $\C^+=\{z\in\C:\Im z>0\}$. For positive quantities $a$ and $b$, we write $a\asymp b$ if $c\leq a/b\leq C$ for some constants $C,c>0$. Throughout, $C,C',c,c'>0$ denote constants that do not depend on $n$ or $d$ and whose values may change from line to line. Unless stated otherwise, they may depend on the constants in Assumptions \ref{ass:A1} and \ref{ass:A2} and on the parameters $\delta$ and $\tau$ introduced below; however, a constant appearing in an exponent, such as $C$ in $n^{-5/6+C\tau}$, never depends on $\tau$.

\begin{figure}[t]
\centering
\begin{minipage}{0.95\linewidth}   % try 0.7 to 0.85
\centering
\input{Fig/fig_deformed_mp.tex}
\end{minipage}
\caption{Edges of the spectrum as critical values of $z_0(m)$, for $\Sigma$ with $d/2$ eigenvalues equal to $1$ and $d/2$ equal to $6$, and $\gamma=d/n=0.15$. \emph{Left:} $z_0(m)=-\frac1m+\frac\gamma2\bigl(\frac1{1+m}+\frac6{1+6m}\bigr)$ on the real line, with poles at $m=0,-1,-\frac16$ (vertical lines). On the thick blue branches, where $z_0'>0$, the value $E=z_0(m)$ lies outside the support of $\mu_0$ and $m=\widetilde m_0(E)$. The critical points $m_1,\dots,m_4$ give the edges $E_j=z_0(m_j)$; local minima of $z_0$ give right edges and local maxima give left edges. \emph{Right:} the density of $\mu_0$, the deterministic equivalent of the empirical spectral distribution of $\widehat\Sigma$, drawn on the same vertical axis. Its support is $[E_4,E_3]\cup[E_2,E_1]$, each bulk component has mass $\frac12$, and the blue branch between $m_3$ and $m_2$ is mapped by $z_0$ onto the spectral gap $(E_3,E_2)$.}
\label{fig:z0}
\end{figure}
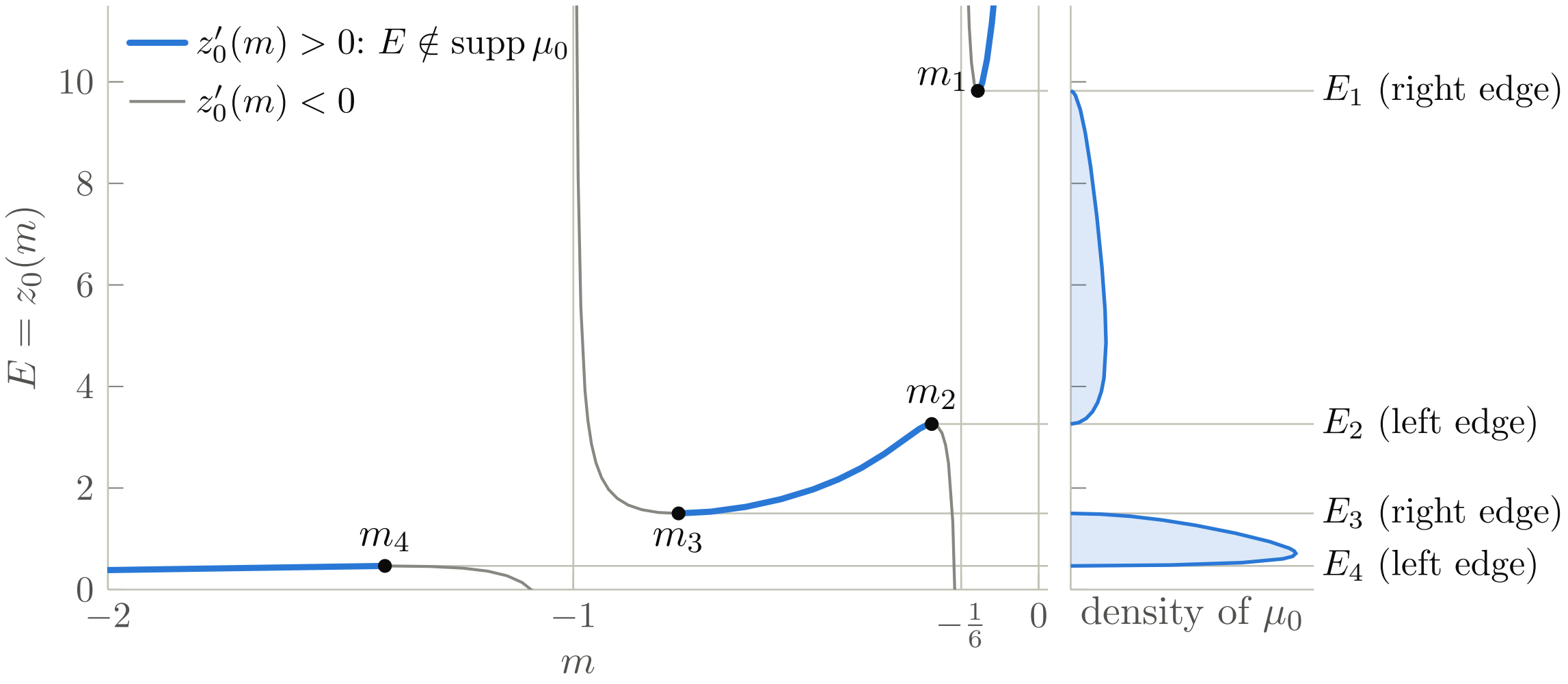

\section{Model and main result}

\subsection{Sample covariance matrices and the Marchenko-Pastur law}\label{sec:model}

Let $\x_1,\ldots,\x_n\in\R^d$ be independent centered random vectors with common covariance matrix $\Sigma=\E\x_i\x_i^*$. Define
\begin{equation}\label{eq:Kdef}
\begin{gathered}
 \widehat\Sigma=\frac1n\sum_{i=1}^n\x_i\x_i^*
   =\frac{1}{n}X X^* \in \R^{d \times d},\qquad \widetilde\Sigma=\frac{1}{n}X^*X \in \R^{n \times n},\\ X=[\x_1,\ldots,\x_n]\in \R^{d \times n},\qquad \gamma=\frac{d}{n}.
   \end{gathered}
\end{equation}
Thus $\widehat\Sigma$ is the sample covariance estimator of $\Sigma$, and $\widetilde \Sigma$ is its ``companion'' Gram matrix.
Throughout, we work under the following two assumptions from \cite[Assumptions~1 and~2]{fan2026anisotropic}.

\begin{assumption}[Population covariance]\label{ass:A1}
    There exist constants $c,C >0$ such that $c\le \gamma\le C$, $\| \Sigma \|_\op \leq C$, and $\Sigma$ is positive semidefinite with at most $(1-c)d$ of its eigenvalues in $[0,c]$.
\end{assumption}

\begin{assumption}[Quadratic-form concentration]\label{ass:A2}
 The data vectors $\x_1,\ldots,\x_n\in\R^d$ are independent with $\E\x_i = 0$ and $\E\x_i \x_i^* = \Sigma$. For each $k \geq 1$, there exists a constant $C_k>0$ such that
\[
\max_{1 \leq i \leq n} \E\|\x_i\|_2^k\le d^{C_k}.
\]
Furthermore, for any $\eps,D >0$, there exists a constant $C \equiv C(\eps,D)>0$ such that for any $i = 1, \ldots, n$ and deterministic matrix $A\in\R^{d\times d}$,
\begin{equation}\label{eq:assumption-qf}
 \P \big[ |\x_i^*A\x_i-\Tr \Sigma A| > n^\eps \|A\|_F \big] \le C n^{-D}.
\end{equation}
\end{assumption}

Under general conditions encompassing those of Assumptions \ref{ass:A1} and
\ref{ass:A2}, the empirical eigenvalue distributions of
$\widehat\Sigma,\widetilde\Sigma$ are well approximated in large dimensions by
deterministic laws $\mu_0,\tilde \mu_0$ respectively
\cite{marvcenko1967distribution,silverstein1995strong,silverstein1995empirical}.  Denote the ordered eigenvalues of $\Sigma$ by
\[\sigma_1 \geq \ldots \geq \sigma_d \geq 0.\]
For each $z \in \C^+$, there exists a unique solution $\widetilde m_0(z) \in
\C^+$ \cite{marvcenko1967distribution} to the Marchenko-Pastur equation
\begin{equation}\label{eq:MP}
z=-\frac{1}{\widetilde{m}_0(z)}+\frac{1}{n}\sum_{\alpha=1}^d
\frac{\sigma_\alpha}{1+\sigma_\alpha\widetilde{m}_0(z)}.
\end{equation}
Define also $m_0(z) \in \C^+$ by
\begin{equation}\label{eq:m0m0tilde}
\widetilde{m}_0(z)=\gamma m_0(z)+(1-\gamma)(-1/z).
\end{equation}
Then $\mu_0,\tilde \mu_0$ are the probability distributions
with Stieltjes transforms $m_0,\widetilde m_0:\C^+ \to \C^+$ given by
\begin{equation}\label{eq:stieltjesdef}
m_0(z)=\int \frac{1}{x-z}\,d \mu_0(x),
\qquad \widetilde m_0(z)=\int \frac{1}{x-z}\,d \tilde \mu_0(x).
\end{equation}
Here, $\mu_0$ is the deformed Marchenko-Pastur law, which approximates for large $n$ and $d$ the ``bulk'' eigenvalue distribution of the sample covariance matrix $\widehat\Sigma$, and $\tilde \mu_0$ is its companion measure, which approximates the eigenvalue distribution of the Gram matrix $\widetilde \Sigma$.

It is shown in \cite{silverstein1995analysis} that $\tilde \mu_0$
admits a continuous density at each point $x>0$, given by
\[\rho_0(x)=\lim_{z\in\C^+\rightarrow x}\frac{1}{\pi}\Im \widetilde
m_0(z).\]
The relation \eqref{eq:m0m0tilde} implies that
$\tilde \mu_0=\gamma \mu_0+(1-\gamma)\delta_0$ (denoting a mixture of
$\mu_0$ and an atom at 0) if $\gamma \leq 1$, or
$\mu_0=(1/\gamma)\tilde \mu_0+(1-1/\gamma)\delta_0$ if $\gamma \geq 1$. In
particular,
\[\supp(\mu_0) \cap (0,\infty)=\supp(\tilde \mu_0) \cap (0,\infty).\]
% \begin{remark}
% The law $\mu_0$ is sometimes referred to as the \emph{deformed Marchenko-Pastur
% law}, and is given by the multiplicative free convolution \cite{voiculescu1987multiplication} of the
% standard Marchenko-Pastur law with the empirical eigenvalue distribution of
% $\Sigma$. Its Stieltjes transform $m_0(z)$ is equivalently the unique solution
% in $\{m\in\C:\gamma m+(1-\gamma)(-1/z)\in\C^+\}$ to the fixed point equation
% \[m_0(z)=\frac{1}{d}\sum_{\alpha=1}^d \frac{1}{\sigma_\alpha(1-\gamma-\gamma
% zm_0(z))-z}.\]
% \end{remark}
Furthermore, $\supp(\tilde \mu_0) \cap (0,\infty)$ is a finite union of
intervals characterized in the following way, as illustrated in Figure \ref{fig:z0}: Let $\bar d=\rank(\Sigma)$ and
consider the meromorphic function
with poles $P=\{0,{-}\sigma_1^{-1},\ldots,-\sigma_{\bar d}^{-1}\}$,
\begin{equation}\label{eq:z0m}
z_0(m)={-}\frac{1}{m}+\frac{1}{n}\sum_{\alpha=1}^d
\frac{\sigma_\alpha}{1+\sigma_\alpha m}, \qquad m \in \C \setminus P,
\end{equation}
which locally inverts $\widetilde m_0(z)$ defined by \eqref{eq:MP}.
Then under Assumption \ref{ass:A1} (cf.\ \cite[Lemmas 2.4--2.6]{knowles2017anisotropic}),
$z_0$ has an even number $2p$ of critical points counting multiplicity on the
extended real line $\bar \R=\R \cup \{\infty\}$.
%with exactly one critical point $m_1 \in
%(-\sigma_1^{-1},0)$, either 0 or 2 critical points in each interval
%$(-\sigma_{k+1}^{-1},-\sigma_k^{-1})$ where $\sigma_k \neq \sigma_{k+1}$,
%and exactly one critical point $m_{2p} \in (-\infty,-\sigma_{\bar d}^{-1}) \cup
%(0,\infty]$ which is $m_{2p}=\infty$ if $\bar d=n$.
Ordering these critical points as
\[0>m_1>m_2 \geq m_3>m_4 \geq m_5> \ldots >m_{2p-2} \geq m_{2p-1}>-\sigma_{\bar d}^{-1} \text{ and }
m_{2p} \in (-\infty,-\sigma_{\bar d}^{-1}) \cup (0,\infty],\]
we have
\begin{equation}\label{eq:edges}
C> E_1>E_2 \geq E_3>E_4 \geq E_5>\ldots>E_{2p-2}\geq E_{2p-1}>E_{2p} \geq 0,
\quad \text{ where } E_j=z_0(m_j),
\end{equation}
for a constant $C>0$ and
\[\supp(\tilde \mu_0) \cap (0,\infty)=\bigg(\bigcup_{k=1}^p
[E_{2k},E_{2k-1}]\bigg) \cap (0,\infty)\subseteq[0,C].\]
If $m_j$ is a critical point of multiplicity 1, then $E_j$ is an edge of
$\tilde \mu_0$ (i.e., a boundary point of $\supp(\tilde \mu_0)$),
which is a right edge for $j$ odd and a left edge for $j$ even. If
$m_{2k}=m_{2k+1}$ is a critical point of multiplicity 2, then $E_{2k}=E_{2k+1}$
is a cusp of $\tilde \mu_0$ (i.e., an interior point $x \in \supp(\widetilde
\mu_0)$ at which $\rho_0(x)=0$). 

\subsection{Main result}

We use the definition of a regular edge from \cite[Definition~2.7(i), eq.\ (2.14)]{knowles2017anisotropic}:
\begin{defi}[Regular edge]\label{def:regular-edge}
An edge $E_*=z_0(m_*)$ is a \emph{$\delta$-regular edge} for a constant $\delta>0$ if $(E_*-\delta,E_*+\delta)\subset (0,\infty)$, this interval contains no edge other than $E_*$, and $|\sigma_\alpha^{-1}+m_*|>\delta$ for all $\alpha\in[d]$ such that $\sigma_\alpha\neq 0$.
\end{defi}
The latter condition $|\sigma_\alpha^{-1}+m_*|>\delta$ was first introduced in \cite{elkaroui2007tracy} and requires that the critical point $m_*$ of $z_0(m)$ corresponding to $E_*$ be at distance greater than $\delta$ from each pole $-\sigma_\alpha^{-1}$ of $z_0(m)$. Importantly, it implies that the bulk eigenvalue density $\rho_0(x)$ has a uniform square-root decay near $E_*$, and that the extremal eigenvalues of $\widehat \Sigma$ near $E_*$ fluctuate on the $n^{-2/3}$ scale. If $E_*$ is the rightmost edge of the spectrum, for example, then this condition is satisfied whenever the largest eigenvalue of the population covariance matrix $\Sigma$ has multiplicity proportional to $d$ (including the isotropic case $\Sigma=I_{d \times d}$); see \cite{elkaroui2007tracy,bao2015universality} for additional examples and further discussion.

We will use the following convention for indexing the eigenvalues of $\widehat\Sigma$ near $E_*$.
\begin{defi}[Eigenvalue indexing]
For a $\delta$-regular edge $E_*$, the \emph{eigenvalues $\lambda_1,\lambda_2,\lambda_3,\ldots$ near $E_*$} are indexed locally as follows: For a right edge, $\lambda_1$ is the largest eigenvalue in $(E_*-\delta,E_*+\delta)$, and $\lambda_1\geq\lambda_2\geq\cdots$. For a left edge, $\lambda_1$ is the smallest eigenvalue in $(E_*-\delta,E_*+\delta)$, and $\lambda_1\leq\lambda_2\leq\cdots$.
\end{defi}

Our main result is the following theorem on the joint distribution of the $k$ largest or smallest eigenvalues near each regular edge $E_*$ of the bulk spectral law $\mu_0$.

\begin{theorem}\label{thm:edge universality}
Under Assumptions \ref{ass:A1} and \ref{ass:A2}, suppose $E_*=z_0(m_*)$ is a $\delta$-regular edge for some constant $\delta>0$. Let $c_*=(z_0''(m_*)/2)^{1/3}$. Then, for any fixed $k \geq 1$ and $s_1,\ldots,s_k\in\R$, we have
\[ \lim_{n,d\rightarrow\infty}\P[c_*^{-1}n^{2/3}(\lambda_1-E_*)\leq s_1,\ldots,c_*^{-1}n^{2/3}(\lambda_k-E_*)\leq s_k]=\P[\cA_1\leq s_1,\ldots,\cA_k\leq s_k],
\]
where $\cA_1>\cA_2>\ldots$ are the ordered points
of the $\mathrm{Airy}_1$ point process. In particular, for any $s \in \R$,
\[ \lim_{n,d\rightarrow\infty}\P[c_*^{-1}n^{2/3}(\lambda_1-E_*)\leq s]=F_1(s)
\]
where $F_1(\cdot)$ is the type-1 (real) Tracy-Widom distribution.
\end{theorem}
\noindent We note that $z_0''(m_*)$ and $c_*$ are positive for a right edge and negative for a left edge, so in both cases $c_*^{-1}n^{2/3}(\lambda_1-E_*) \geq \ldots \geq c_*^{-1}n^{2/3}(\lambda_k-E_*)$.

\subsection{Simulations}\label{sec:simulations}

We illustrate the accuracy of the Tracy-Widom approximation of Theorem \ref{thm:edge universality} at moderate $n$ and $d$ for two non-linear models of $\x$. Simulations of this kind for Gaussian data were reported by Johnstone \cite[Table~1 and Figure~4]{johnstone2001distribution} for $\Sigma=I$ and by El Karoui \cite[Section~4.3.2]{elkaroui2007tracy} for $\Sigma\neq I$; we use one covariance matrix from each of these
two works. We simulate data from the following two models:
\begin{enumerate}[(a)]
\item \emph{Uniform distribution on an $\ell_1$-ball.} Let $\x=\Sigma^{1/2}\z$, where $\z$ is uniformly distributed on $\{\z\in\R^d:\|\z\|_1\leq r\}$ with $r=\sqrt{(d+1)(d+2)/2}$, so that $\E\z\z^*=I$. Then $\x$ is uniformly distributed on a convex body with $\E\x=0$ and $\E \x\x^*=\Sigma$ (Example \ref{ex:log-concave}).
%We sample $\z$ as $r\,(\epsilon_1E_1,\ldots,\epsilon_dE_d)/(E_1+\cdots+E_{d+1})$, where $E_1,\ldots,E_{d+1}$ are i.i.d.\ standard exponential and $\epsilon_1,\ldots,\epsilon_d$ are i.i.d.\ uniform signs.
\item \emph{Two-layer network.} Fix a weight matrix $W\in\R^{d\times d}$ generated with i.i.d.~$\cN(0,1/d)$ entries (common to all data samples), and let
$\x=\Sigma^{1/2}\z$, where $\z=A\tanh(W\g)$, $\g\sim\cN(0,I_d)$, $\tanh$ is applied entrywise, and $A=(\E\tanh(W\g)\tanh(W\g)^*)^{-1/2}$, with the expectation taken over $\g$ for fixed $W$. Then $\x$ is a Lipschitz function of $\g$ with $\E\x=0$ and $\E \x\x^*=\Sigma$ (Example \ref{ex:lipschitz}).
%Each entry $\Sigma_\y[j,k]=\E[\tanh(\w_j^\top\g)\tanh(\w_k^\top\g)]$, where $\w_j^\top$ is the $j$-th row of $W$, is a two-dimensional Gaussian integral, which we compute by Gauss-Hermite quadrature.
\end{enumerate}
For comparison, we also simulate Gaussian data $\x=\Sigma^{1/2}\g$. Since $E_*$ and $c_*$ depend only on $n,d$ and the eigenvalues of $\Sigma$, the three models share the same centering and scaling of the Tracy-Widom law, and the differences between them show the effect of the non-linearity of $\x$.

We consider two covariance matrices: $\Sigma=I$, and the diagonal matrix $\Sigma$ with $0.3d$ eigenvalues equal to $10$ and $0.7d$ eigenvalues equal to $1$, which we call the ``atoms covariance''. In all settings, $n=4d$ with $d \in \{50,100,200,400,800\}$. For $\Sigma=I$, we record the largest eigenvalue of $\widehat\Sigma$. For the atoms covariance, $\supp(\tilde\mu_0)\cap(0,\infty)=[E_4,E_3]\cup[E_2,E_1]=[0.293,1.887]\cup[5.476,16.417]$ consists of two intervals, and Theorem \ref{thm:edge universality} applies at each of its four edges. We record the largest eigenvalue, near $E_1$, and the smallest eigenvalue of the upper bulk component, while lies near the inner edge $E_2$. In each case, we compute
\[
    T=c_*^{-1}n^{2/3}(\lambda-E_*),
\]
where $\lambda$ is the recorded eigenvalue, $E_*=z_0(m_*)$ is the corresponding edge, and $c_*=(z_0''(m_*)/2)^{1/3}$, all computed from the eigenvalues of $\Sigma$ via \eqref{eq:z0m}.
%Since $d/n$ and the proportions of the eigenvalues of $\Sigma$ are fixed, these constants do not depend on $d$: $(E_*,c_*)=(2.250,2.163)$ for $\Sigma=I$, and $(E_*,c_*)=(16.417,21.257)$ at $E_1$ and $(5.476,-10.010)$ at $E_2$ for the atoms covariance. Since $c_*<0$ at the left edge $E_2$, large values of $T$ correspond to $\lambda$ moving into the gap.
We evaluate $F_1$ numerically from its representation as the Fredholm determinant $F_1(s)=\det(I-K)$ on $L^2(s,\infty)$, where $K(x,y)=\frac12\mathrm{Ai}(\frac{x+y}2)$; see \cite{bornemann2010numerical}. We compute this determinant with 80-point Gauss--Legendre quadrature.

\begin{table}[t]
\caption{Fraction of the $10{,}000$ replications with $T>q_p$, where $q_p=F_1^{-1}(p)$, for $p=0.95$ and $p=0.99$, with $n=4d$. If $T$ had distribution $F_1$, these fractions would be close to $0.05$ and $0.01$, respectively; twice their binomial standard errors are $0.004$ and $0.002$. The three blocks correspond to the three rows of Figure \ref{fig:tw simulation}.}
\label{tab:tw simulation}
\centering
\small
\setlength{\tabcolsep}{4pt}
\begin{tabular}{l|rrrrr|rrrrr}
\hline
 & \multicolumn{5}{c|}{$\P[T>q_{0.95}]$} & \multicolumn{5}{c}{$\P[T>q_{0.99}]$} \\
$d$ & 50 & 100 & 200 & 400 & 800 & 50 & 100 & 200 & 400 & 800 \\
\hline
\multicolumn{11}{l}{$\Sigma=I$, largest eigenvalue} \\
Gaussian & 0.039 & 0.042 & 0.043 & 0.046 & 0.042 & 0.008 & 0.009 & 0.006 & 0.010 & 0.007 \\
(a) $\ell_1$-ball & 0.025 & 0.026 & 0.027 & 0.034 & 0.037 & 0.004 & 0.005 & 0.004 & 0.006 & 0.006 \\
(b) network & 0.025 & 0.029 & 0.035 & 0.029 & 0.040 & 0.003 & 0.004 & 0.007 & 0.005 & 0.008 \\
\hline
\multicolumn{11}{l}{atoms covariance, largest eigenvalue near edge $E_1$} \\
Gaussian & 0.033 & 0.034 & 0.039 & 0.043 & 0.046 & 0.006 & 0.006 & 0.008 & 0.007 & 0.008 \\
(a) $\ell_1$-ball & 0.107 & 0.099 & 0.088 & 0.076 & 0.068 & 0.035 & 0.028 & 0.022 & 0.017 & 0.016 \\
(b) network & 0.015 & 0.022 & 0.025 & 0.030 & 0.030 & 0.002 & 0.003 & 0.003 & 0.006 & 0.005 \\
\hline
\multicolumn{11}{l}{atoms covariance, smallest eigenvalue near edge $E_2$} \\
Gaussian & 0.034 & 0.042 & 0.040 & 0.043 & 0.041 & 0.006 & 0.007 & 0.006 & 0.009 & 0.008 \\
(a) $\ell_1$-ball & 0.088 & 0.079 & 0.077 & 0.072 & 0.064 & 0.021 & 0.019 & 0.017 & 0.016 & 0.014 \\
(b) network & 0.021 & 0.026 & 0.032 & 0.038 & 0.037 & 0.003 & 0.004 & 0.005 & 0.007 & 0.007 \\
\hline
\end{tabular}
\end{table}

\begin{figure}[tbp]
\centering
\includegraphics[width=\linewidth]{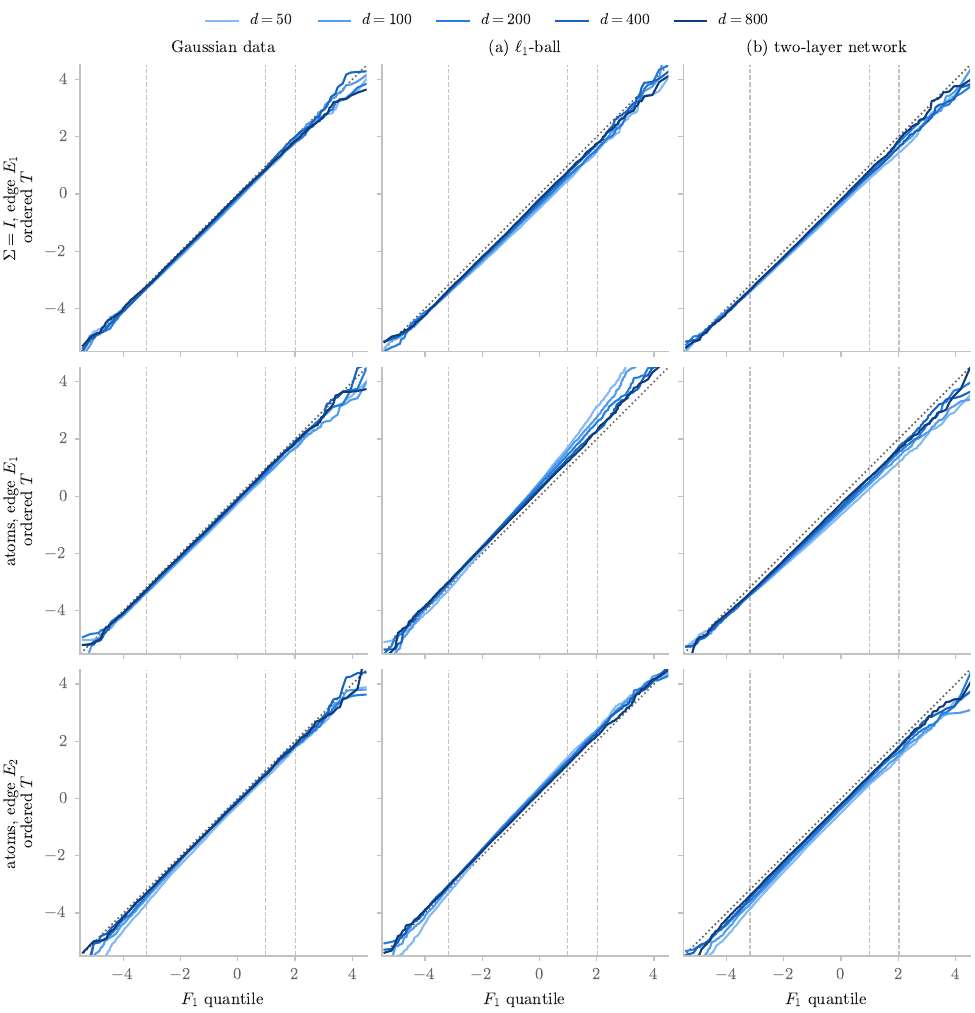}
\caption{Probability plots of $T$ against $F_1$: the $10{,}000$ ordered values of $T$ are plotted against $F_1^{-1}((i-\frac12)/10{,}000)$, $i=1,\ldots,10{,}000$, for $d=50,100,200,400,800$ (light to dark) and $n=4d$. Columns: Gaussian data and models (a) and (b). Rows: the largest eigenvalue for $\Sigma=I$; the largest eigenvalue for the atoms covariance near edge $E_1$; and the smallest eigenvalue for the atoms covariance near edge $E_2$. The vertical dashed lines mark the 5th, 95th and 99th percentiles of $F_1$.}
\label{fig:tw simulation}
\end{figure}

Table \ref{tab:tw simulation} reports the fraction of the  replications across 10{,}000 simulations in which $T$ exceeds the 95th and 99th percentiles of $F_1$, and Figure \ref{fig:tw simulation} shows probability plots of $T$ against $F_1$. For Gaussian data, the distribution of $T$ is close to $F_1$ but shifted slightly to the left: in all three cases and for all five sizes, $\P[T>q_{0.95}] \in [0.033,0.046]$. For $\Sigma=I$, replacing $n$ by $n-1$ in $E_*$ and $c_*$, as in \cite[(1.3)--(1.4)]{johnstone2001distribution}, removes most of this shift: $\P[T>q_{0.95}] \in [0.045,0.049]$. Refined centering and scaling constants for Gaussian data with $\Sigma=I$ are studied in \cite{ma2012accuracy}.

The departures in models (a) and (b) from $F_1$ are generally larger than those of Gaussian data, and they depend on the model and on $\Sigma$. Model (b) is conservative in all three cases: $T$ is shifted to the left of the Gaussian results, with $\P[T>q_{0.95}] \in [0.015,0.040]$. Model (a) is also conservative for $\Sigma=I$ but is anti-conservative for the atoms covariance: $T$ is shifted to the right of $F_1$ and is more spread out
%and as $d$ increases from $50$ to $800$, $\P[T>q_{0.95}]$ decreases from $0.107$ to $0.068$ and $\P[T>q_{0.99}]$ from $0.035$ to $0.016$ at $E_1$, and from $0.088$ to $0.064$ and from $0.021$ to $0.014$ at $E_2$.
%The results at the inner edge $E_2$ are similar to those at $E_1$ for all three models. In all cases,
at both $E_1$ and $E_2$, and the departures from $F_1$ tend to decrease slowly as $d$ grows: for $d=800$, $\P[T>q_{0.95}] \in [0.030,0.068]$ for models (a) and (b), compared with $[0.041,0.046]$ for Gaussian data.

We note that in our arguments (cf.\ the proof sketch in Section \ref{sec:proof ideas}), the leading-order error terms arising from non-Gaussianity of $\x_i$ are governed by contractions of the fourth cumulant tensor $\kappa_4(\x_i)$ with $(I+m_*\Sigma)^{-1}R(z)\otimes R(z)$ and $(I+m_*\Sigma)^{-1}R(z)\otimes R(z')^2$ 
for $z,z' \approx E_*$, where $R(z) = (\widehat \Sigma - z I_d)^{-1}$ is the resolvent. Empirical calculations of the signs and magnitudes of these errors seem to be predictive of the deviations of the law of $T$ from $F_1$ in the above examples; we leave a further investigation of this phenomenon, and of possible finite-sample corrections to the Tracy–Widom limit, to future work.

\subsection{Proof ideas}\label{sec:proof ideas}

The proof of Theorem \ref{thm:edge universality} combines two ingredients: the averaged local law for sample covariance matrices with non-linear data established in \cite{fan2026anisotropic}, and the loop equation criterion of Bourgade and Huang \cite{bourgade2026loop} for the $\mathrm{Airy}_1$ point process. We first state these two results, and then explain how the local law is used to verify the criterion.

\subsubsection*{The averaged local law}
For $z\in\C^+$, let
\[
    R(z)=(\widehat\Sigma-zI_d)^{-1},\qquad \widetilde m_n(z)=n^{-1}\Tr(\widetilde\Sigma-zI_n)^{-1}
\]
denote the resolvent of $\widehat\Sigma$ and the Stieltjes transform of the empirical eigenvalue distribution of its companion Gram matrix $\widetilde\Sigma$, respectively.
%Since $\widehat\Sigma$ and $\widetilde\Sigma$ have the same nonzero eigenvalues, $n^{-1}\Tr R(z)=\widetilde m_n(z)+(1-\gamma)/z$.
The deterministic equivalent of $\widetilde m_n(z)$ is the solution $\widetilde m_0(z)$ of the Marchenko-Pastur equation \eqref{eq:MP}. For a constant $0<\tau<1/100$, define the spectral domain
\[
    \bD:=\{z\in\C^+:|z-E_*|\leq |c_*| n^{-2/3+\tau},\,\Im z\geq \tau|c_*|n^{-2/3}\},
\]
which is a region of $\C^+$ around $E_*$ at the scale $n^{-2/3}$ of the typical eigenvalue spacing near $E_*$. Writing $z = E_* + c_* n^{-2/3} w$, we have $z \in \bD$ if and only if $|w | \leq n^\tau$, $|\Im w| \geq \tau$, and $c_* \Im w >0$. The following is the averaged local law of \cite[Theorem~2.5 and Remark~2.6]{fan2026anisotropic}, specialized to $\bD$.
\begin{theorem}[Averaged local law]\label{thm:local law}
Under Assumptions \ref{ass:A1} and \ref{ass:A2}, let $E_*$ be a $\delta$-regular edge for some constant $\delta>0$. Then, for all $\eps,D>0$, there exists a constant $C\equiv C(\delta,\eps,D)>0$ such that, with probability at least $1-Cn^{-D}$,
\[
    |\widetilde m_n(z)-\widetilde m_0(z)|\leq \frac{n^\eps}{n\Im z}\quad\text{for all }z\in\bD.
\]
\end{theorem}
Since $n\Im z\geq \tau|c_*|n^{1/3}$ on $\bD$, the error here is at most of order $n^{-1/3+\eps}$. Combined with the square-root behavior of $\widetilde m_0$ near a regular edge and with related estimates of \cite{fan2026anisotropic}, Theorem \ref{thm:local law} yields, with high probability, the bounds
\begin{align}
    |\widetilde m_n(z)-m_*|&=O(n^{-1/3+\eps+\tau/2}),\label{eq:a priori m}\\
    n^{-1}\|R(z)\|_F&=O(n^{-1/3+\eps+\tau/4}),\label{eq:a priori R}
\end{align}
uniformly over $z\in\bD$, as well as rigidity of the eigenvalues of $\widehat\Sigma$ near $E_*$ on the scale $n^{-2/3}$. We collect these consequences in Lemma \ref{lem:eigenvalue rigidity} of Section \ref{sec:preliminaries}.

\subsubsection*{The loop equation criterion}
Our main tool is the following specialization of the loop equation criterion in \cite[Theorem~1.12]{bourgade2026loop} to $\beta=1$ and finite particle configurations.
\begin{theorem}\label{thm:loop equation}
For a family of real random variables $\xi_1\geq\cdots\geq \xi_n$ and some deterministic $c_n\in\R$, define, for $w\in\C\setminus\R$,
\[
    \Theta_n:=\sum_{i=1}^n\delta_{\xi_i},\quad s_n(w):=\sum_{i=1}^n\frac{1}{\xi_i-w}+c_n=\int\frac{1}{x-w}\;d\Theta_n(x)+c_n,
\]
where $\delta_{\xi_i}$ is the Dirac measure at $\xi_i$, so $\Theta_n$ is an unnormalized counting measure. Suppose that, for any fixed $p\in\N$, any fixed compact set $K\subseteq\C\setminus\R$, and any $w_1,\ldots,w_p\in K$, we have
\begin{align*}
    &\left|\E\left[(s_n'(w_1)+(s_n(w_1))^2-w_1)\prod_{j=2}^ps_n(w_j)\right]+2\sum_{j=2}^p\E\left[\partial_{w_j}\left(\frac{s_n(w_1)-s_n(w_j)}{w_1-w_j}\right)\prod_{\substack{2\leq l\leq p\\ l\neq j}}s_n(w_l)\right]\right|\\
    &\leq \eps_{p,K,n}(1+\E\max_{1\leq j\leq p}|s_n(w_j)|^{p+1}),
\end{align*}
for some $\eps_{p,K,n}\rightarrow 0$ as $n\rightarrow\infty$. Then $\Theta_n$ converges in distribution, with respect to the vague topology, to the $\mathrm{Airy}_1$ point process (the standard GOE edge point process), whose largest point has the Tracy–Widom-1 distribution $F_1$. In particular, for any fixed $k\in\N$ and any fixed continuous compactly supported functions $h_1,\ldots,h_k$, we have
\[
    \left(\sum_{i=1}^nh_l(\xi_i)\right)_{l=1}^k\xrightarrow{\quad d\quad}\left(\sum_{i=1}^\infty h_l(\cA_i)\right)_{l=1}^k,
\]
where $\cA_1>\cA_2>\cdots$ are the ordered points of the limiting $\mathrm{Airy}_1$ point process.
\end{theorem}
For $p=1$, the hypothesis of Theorem \ref{thm:loop equation} states that $s_n$ satisfies the Riccati equation $s'+s^2=w$ in expectation, up to a vanishing error; for $p\geq 2$, it gives analogous identities for the joint moments of $s_n$ at several spectral parameters. The theorem asserts that this hierarchy of identities characterizes the $\mathrm{Airy}_1$ point process.

\subsubsection*{Verifying the criterion}
We apply Theorem \ref{thm:loop equation} to the rescaled eigenvalues $\xi_\lambda=c_*^{-1}n^{2/3}(\lambda-E_*)$ for $\lambda\in\spec(\widetilde\Sigma)$, with the centering $c_n=-c_*m_*n^{1/3}$. Then $s_n$ a rescaled and centered version of the Stieltjes transform $\widetilde m_n$ of $\widetilde\Sigma$ around the edge:
\[
    s_n(w)=c_*n^{1/3}\big(\widetilde m_n(z)-m_*\big),\qquad z=E_*+c_*n^{-2/3}w.
\]
For $w$ in a fixed compact subset of $\C\setminus\R$ and $\tau$ sufficiently small, either $z$ or $\bar z$ belongs to $\bD$, so \eqref{eq:a priori m} gives the a priori bound $|s_n(w)|=O(n^{\eps+\tau/2})$ with high probability. Our main estimate, Lemma \ref{lem:loop equation verify}, verifies the hypothesis of Theorem \ref{thm:loop equation} with $\eps_{p,K,n}=O(n^{-1/6+\eps+C\tau})$. In Section \ref{sec:proof of main theorem}, we combine this with a tightness estimate for the largest rescaled eigenvalue, which is itself derived from the loop equations via a moment bound for $\Im s_n$, to deduce Theorem \ref{thm:edge universality}.

We now sketch the proof of Lemma \ref{lem:loop equation verify}, first for $p=1$ and Gaussian data $\x_i\sim\cN(0,\Sigma)$. Fix $w$ with $z=E_*+c_*n^{-2/3}w\in\bD$, and abbreviate $\widetilde m_n=\widetilde m_n(z)$ and $R=R(z)$. The main terms below are of order $n^{-2/3}$, and we write $A\approx B$ if $A-B=O(n^{-5/6+\eps+C\tau})$. Unless stated otherwise, the errors hidden in $\approx$ are bounded using only the a priori estimates \eqref{eq:a priori m} and \eqref{eq:a priori R} from the local law.

The starting point is the identity
\begin{equation}\label{eq:sketch identity}
    \widetilde m_n\big[z-z_0(\widetilde m_n)\big]=\underbrace{\frac1n\Tr(I+\widetilde m_n\Sigma)^{-1}R\widehat\Sigma}_{\mathbf{I}}+\underbrace{z\widetilde m_n\cdot\frac1n\Tr(I+\widetilde m_n\Sigma)^{-1}\Sigma R}_{\mathbf{II}},
\end{equation}
which follows from $R\widehat\Sigma=I+zR$, the relation $n^{-1}\Tr R=\widetilde m_n+(1-\gamma)/z$, and the definition \eqref{eq:z0m} of $z_0(m)$. Since $z_0(\widetilde m_0(z))=z$ by \eqref{eq:MP}, the left side would vanish if $\widetilde m_n$ were replaced by its deterministic equivalent $\widetilde m_0(z)$. To compute the expectation of $\mathbf{I}$, we write it as
\[
    \mathbf{I}=n^{-1}\sum_{i=1}^n n^{-1}\x_i^*(I+\widetilde m_n\Sigma)^{-1}R\x_i=n^{-1}\sum_{i=1}^nn^{-1}\sum_{\alpha=1}^d\x_i[\alpha]\e_\alpha^*(I+\widetilde m_n\Sigma)^{-1}R\x_i
\]
and apply the Gaussian integration-by-parts formula
\[
    \E[\x_i[\alpha]f(\x_i)]=\sum_{\beta=1}^d\Sigma[\alpha,\beta]\E[\partial_{\x_i[\beta]}f(\x_i)].
\]
Differentiating with $\partial_{\x_i[\beta]}R=-n^{-1}R(\e_\beta\x_i^*+\x_i\e_\beta^*)R$, which also gives $\partial_{\x_i[\beta]}\widetilde m_n=-2n^{-2}\e_\beta^*R^2\x_i$, and averaging over $i$, we obtain (see Lemma \ref{lem:differentiation})
\begin{align}
    \E[\mathbf{I}]=\E\Big[\frac1n\Tr(I+\widetilde m_n\Sigma)^{-1}R\widehat\Sigma\Big]&=\underbrace{\E\Big[\Big(1-\frac1n\Tr R\widehat\Sigma\Big)\frac1n\Tr(I+\widetilde m_n\Sigma)^{-1}\Sigma R\Big]}_{\mathbf{(a)}}\nonumber\\
    &-\underbrace{\E\Big[\frac1{n^2}\Tr R(I+\widetilde m_n\Sigma)^{-1}\Sigma R\widehat\Sigma\Big]}_{\mathbf{(b)}}
    +\underbrace{\E\Big[\frac2{n^3}\Tr R^2(I+\widetilde m_n\Sigma)^{-2}\Sigma^2R\widehat\Sigma\Big]}_{\mathbf{(c)}}.\label{eq:sketch IBP}
\end{align}
%On the right side, the factor $\mathbf{(a)}$ comes from differentiating the explicit factor $\x_i$, the term $\mathbf{(b)}$ comes from differentiating $R$, and the term $\mathbf{(c)}$ comes from differentiating $\widetilde m_n$.
By \eqref{eq:a priori R}, the last term $\mathbf{(c)}$ is $O(\|\widehat\Sigma\|_\op(n^{-1}\|R\|_F)^3)=O(n^{-1+3\eps+\tau})$, which is negligible. Since $1-n^{-1}\Tr R\widehat\Sigma=-z\widetilde m_n$, the term $\mathbf{(a)}$ on the right of \eqref{eq:sketch IBP} cancels the expectation of term $\mathbf{II}$ of \eqref{eq:sketch identity}, and we arrive at
\begin{equation}\label{eq:sketch second order}
    \E\big[\widetilde m_n\big[z-z_0(\widetilde m_n)\big]\big]\approx-\E\Big[\frac1{n^2}\Tr R(I+\widetilde m_n\Sigma)^{-1}\Sigma R\widehat\Sigma\Big].
\end{equation}
The right side is a second-order correction to the Marchenko-Pastur equation. It is bounded by $C(n^{-1}\|R\|_F)^2$, which %is $O(n^{-1})$ when $\Im z$ is of order $1$, while
on $\bD$ is of order $n^{-2/3}$, the same order as the left side.

On the left side of \eqref{eq:sketch second order}, since $z=E_*+c_*n^{-2/3}w$, $z_0(m_*)=E_*$, $z_0'(m_*)=0$, and $z_0''(m_*)=2c_*^3$, a Taylor expansion of $z_0$ around $m_*$ and \eqref{eq:a priori m} gives
\[
    \widetilde m_n\big[z-z_0(\widetilde m_n)\big]\approx m_*\big[c_*n^{-2/3}w-c_*^3(\widetilde m_n-m_*)^2\big]=m_*c_*n^{-2/3}\big(w-s_n(w)^2\big).
\]
This is the origin of the term $s_n^2-w$ in Theorem \ref{thm:loop equation}. The right side of \eqref{eq:sketch second order} depends on the eigenvectors of $\widehat\Sigma$, and not only on its eigenvalues, unless $\Sigma$ is a multiple of the identity: if $\{ \u_\lambda \}_{\lambda\in\spec(\widehat\Sigma)}$ is an orthonormal basis of eigenvectors of $\widehat\Sigma$, with $\widehat \Sigma \u_\lambda = \lambda \u_\lambda$, then
\[
    \frac1{n^2}\Tr R(I+\widetilde m_n\Sigma)^{-1}\Sigma R\widehat\Sigma=\frac1{n^2}\sum_{\lambda\in\spec(\widehat\Sigma)}\frac{\lambda\,\u_\lambda^*(I+\widetilde m_n\Sigma)^{-1}\Sigma\u_\lambda}{(\lambda-z)^2}.
\]
This sum is dominated by the eigenvalues closest to $E_*$, so we need the quadratic forms $\u_\lambda^*G\u_\lambda$, for the edge eigenvectors $\u_\lambda$ and $G=(I+m_*\Sigma)^{-1}\Sigma$, to concentrate around a deterministic value. This is the content of our QUE-type estimate, Lemma \ref{lem:covariance alignment}: for any deterministic symmetric matrix $G$ with $\|G\|_\op\leq\delta^{-1}$, a unit eigenvector $\u_i$ of the $i$th eigenvalue of $\widehat\Sigma$ near $E_*$ satisfies, with high probability and uniformly over $1\leq i\leq n^{1-\eps}$,
\begin{equation}\label{eq:sketch QUE}
    \u_i^*G\u_i=E_*^{-1}n^{-1}\Tr G\Sigma(I+m_*\Sigma)^{-2}+O\big(n^{\eps}(i/n)^{1/3}\big).
\end{equation}
For $G=(I+m_*\Sigma)^{-1}\Sigma$, the conditions $z_0'(m_*)=0$ and $z_0''(m_*)=2c_*^3$ give $n^{-1}\Tr G\Sigma(I+m_*\Sigma)^{-2}=n^{-1}\sum_{\alpha=1}^d\sigma_\alpha^2(1+\sigma_\alpha m_*)^{-3}=-m_*c_*^3$. Hence $\lambda\,\u_\lambda^*(I+\widetilde m_n\Sigma)^{-1}\Sigma\u_\lambda$ is close to $-m_*c_*^3$ for the eigenvalues $\lambda$ closest to $E_*$. Combining this with eigenvalue rigidity, which controls the contribution of the remaining eigenvalues, we obtain (see Lemma \ref{lem:scalar replacement})
\[
    \frac1{n^2}\Tr R(I+\widetilde m_n\Sigma)^{-1}\Sigma R\widehat\Sigma\approx-m_*c_*^3\,\frac1{n^2}\Tr R^2\approx-m_*c_*n^{-2/3}s_n'(w),
\]
where the last step uses $s_n'(w)=c_*^2n^{-1/3}\widetilde m_n'(z)$, $n^{-2}\Tr R^2=n^{-1}\widetilde m_n'(z)-(1-\gamma)n^{-1}z^{-2}$, and $|z^{-1}|=O(1)$ near a regular edge $E_*$. Substituting the last two displays into \eqref{eq:sketch second order} and dividing by $m_*c_*n^{-2/3}$ gives
\[
    \E\big[s_n'(w)+s_n(w)^2-w\big]=O(n^{-1/6+\eps+C\tau}),
\]
which is the hypothesis of Theorem \ref{thm:loop equation} for $p=1$. For $p\geq 2$, we apply the same argument at $w=w_1$ to \eqref{eq:sketch identity} multiplied by $\prod_{j=2}^ps_n(w_j)$. Differentiating $s_n(w_j)$ in $\x_i$ then produces additional terms, and after the same eigenvector replacement, these give the divided-difference terms of Theorem \ref{thm:loop equation}.

For non-Gaussian $\x_i$ and general $p\geq 1$, the integration-by-parts formula used in \eqref{eq:sketch IBP} holds only approximately. Let $z_j=E_*+c_*n^{-2/3}w_j\in\bD$ for $1\leq j\leq p$, so that $z_1=z$, and let $S=\prod_{j=2}^ps_n(w_j)$ and $S_j=\prod_{2\leq l\leq p,\,l\neq j}s_n(w_l)$. Resolving the dependence on $\x_i$ by the Sherman--Morrison formula and taking the expectation over $\x_i$, we show in Section \ref{sec:proof of integration by part} that, for each $i\in[n]$,
\begin{align*}
    &\E\Big[\frac1n\x_i^*(I+\widetilde m_n\Sigma)^{-1}R\x_i\,S\Big]-\sum_{\alpha,\beta=1}^d\Sigma[\alpha,\beta]\,\E\Big[\partial_{\x_i[\beta]}\Big(\frac1n\e_\alpha^*(I+\widetilde m_n\Sigma)^{-1}R\x_i\,S\Big)\Big]\\
    &\qquad=-\big(z\widetilde m_0(z)\big)^2\,\frac1{n^2}\,\E\big[\big\langle\kappa_4(\x_i),(I+m_*\Sigma)^{-1}R\otimes R\big\rangle S\big]\\
    &\qquad\qquad-z\widetilde m_0(z)\sum_{j=2}^pz_j\widetilde m_0(z_j)\,c_*n^{1/3}\,\frac1{n^3}\,\E\big[\big\langle\kappa_4(\x_i),(I+m_*\Sigma)^{-1}R\otimes R(z_j)^2\big\rangle S_j\big]+O(n^{-1+\eps+C\tau}),
\end{align*}
where $\kappa_4(\x_i)\in(\R^d)^{\otimes 4}$ is the fourth cumulant tensor of $\x_i$, which vanishes in the Gaussian case. Using only the quadratic-form concentration in Assumption \ref{ass:A2}, we show that
\[
    |\<\kappa_4(\x_i),A\otimes B\>|\leq Cn^\eps\|A\|_F\|B\|_F
\]
for all matrices $A,B\in\C^{d\times d}$ (Lemma \ref{lem:2-to-2 norm}). Since \eqref{eq:a priori R} gives $\|R(z_j)\|_F=O(n^{2/3+\eps+\tau/4})$, and hence $\|R(z_j)^2\|_F\leq\|R(z_j)\|_F^2=O(n^{4/3+2\eps+\tau/2})$, this bounds both cumulant terms above by $O(n^{-2/3+C\eps+C\tau})$. This falls just short of what is needed, as it is of the same order as the main terms in \eqref{eq:sketch second order}. We gain an additional factor $n^{-1/6}$ by showing that, in expectation, the resolvent $R$ in the first tensor factor of both contractions may be replaced by $-z^{-1}(I+\widetilde m_n\Sigma)^{-1}$. This matrix has bounded operator norm, and hence Frobenius norm $O(n^{1/2})$ instead of $O(n^{2/3})$. The replacement relies on a leave-one-out argument that uses the independence of the columns of $X$ (Lemma \ref{lem:kappa 4 expectation}), and it improves the error to $O(n^{-5/6+\eps+C\tau})$.

The remainder of the paper carries out this strategy. Section \ref{sec:preliminaries} introduces the notion of stochastic domination and collects properties of $\widetilde m_0$ near a regular edge and the consequences of the local law used in the proof. Section \ref{sec:loop equation} proves Lemma \ref{lem:loop equation verify}, assuming Lemmas \ref{lem:covariance alignment} and \ref{lem:approximate integration by part}, and Section \ref{sec:proof of main theorem} completes the proof of Theorem \ref{thm:edge universality}. Lemmas \ref{lem:covariance alignment} and \ref{lem:approximate integration by part} are proved in Sections \ref{sec:proof of QUE} and \ref{sec:proof of integration by part}, respectively.

\section{Preliminaries}\label{sec:preliminaries}

In this section, we introduce the notion of stochastic domination, and we collect properties of the deterministic equivalent $\widetilde m_0$ near a regular edge and the consequences of the averaged local law (Theorem \ref{thm:local law}) that we use in the proof.

We will use the following standard notation.
\begin{defi}[Stochastic domination]
For $(n,d)$-dependent random variables $X \in \C$ and $Y \geq 0$, we write, 
\[X \prec Y \quad \text{ or } \quad X=\Oprec(Y)\]
if, for any constants $\eps,D>0$, there exists $C \equiv C(\eps,D)>0$ such that
$\P[|X| \geq n^\eps Y] \leq Cn^{-D}$. (Equivalently, there exists $n_0 \equiv
n_0(\eps,D)$ such that $\P[|X| \geq n^\eps Y] \leq n^{-D}$ for all $n \geq
n_0$.) For $X \equiv X(u)$ and $Y \equiv Y(u)$ depending on a parameter $u$ in a (possibly $n$-dependent) set  $U$, we say that
\[X \prec Y \quad \text{ or } \quad X=\Oprec(Y) \qquad \text{ uniformly over }
u \in U\]
if the preceding bound holds for a uniform constant $C \equiv C(\eps,D)>0$ and all $u
\in U$.

This constant $C(\eps,D)$ may depend on other fixed quantities in the
context of the statement, including $\delta$ for a $\delta$-regular edge and $\tau$ in the definition of the spectral domain.
\end{defi}

We will often use the following well-known properties of stochastic domination $\prec$ without further mention. For a proof, see \cite[Appendix~D, Lemmas~D.1(b,c) and~D.2]{fan2022tracy}. 
\begin{lemma}\label{lemma:domination}
\phantom{ }
    \begin{enumerate}[(a)]
        \item If $X(u,v)\prec \zeta(u,v)$ uniformly over $u\in U$ and $v\in V$,
and $|V|\leq d^C$ for some constant $C>0$, then uniformly over $u \in U$,
        \begin{align*}
            \sum_{v\in V} X(u,v) \prec \sum_{v\in V}\zeta(u,v).
        \end{align*}
        \item If $X_1 \prec \zeta_1$ and $X_2 \prec \zeta_2$
uniformly over $u \in U$, then also $X_1X_2\prec \zeta_1\zeta_2$
uniformly over $u \in U$.
        \item 
Suppose $X \prec \zeta$ uniformly over $u \in U$, where $\zeta$ is
deterministic, $\zeta>d^{-C}$,
and $\E[|X|^k] \leq d^{C_{k}}$ for all $k \in [1,\infty)$ and some constants
$C,C_{k}>0$. Then $\E[X \mid \mathscr{G}] \prec \zeta$ uniformly over
$u \in U$ and over all sub-sigma-fields $\mathscr{G} \subseteq \mathscr{F}$
of the underlying probability space $(\Omega,\mathscr{F},\P)$.
    \end{enumerate}
\end{lemma}

Recall the spectral domain $\bD$ from Section \ref{sec:proof ideas}. We will use the following well-known properties on $\bD$ throughout.
\begin{lemma}\label{lem:properties of m}
Under Assumption \ref{ass:A1}, let $E_*=z_0(m_*)$ be a $\delta$-regular edge. Then there exists $\delta'>0$ such that the following hold:
\begin{enumerate}[(a)]
    \item For all $z\in\bD$, we have, for some constants $c,C>0$,
    \[
        c\leq |\widetilde m_0(z)|\leq C,\quad \min_\alpha|1+\sigma_\alpha\widetilde m_0(z)|\geq c,\quad \Im\widetilde m_0(z)\leq C\sqrt{\kappa+\eta}, 
    \]
    where $\kappa:=|\Re z-E_*|$ and $\eta:=\Im z$.
    \item For all $x\in[E_*-\delta',E_*+\delta']\cap\supp(\tilde\mu_0)$, we have
    \[
        \rho_0(x)\asymp\sqrt{|E_*-x|}.
    \]
    \item For some constant $c>0$, we have
    \[
        |m_*|\asymp 1,\quad z_0'(m_*)=0,\quad |z_0''(m_*)|\geq c,\quad \min_\alpha|1+\sigma_\alpha m_*|\geq c.
    \]
\end{enumerate}
\end{lemma}
\begin{proof}
Part (a) follows from \cite[Lemma~2.4(b) and Definition~2.3(a)]{fan2026anisotropic}. For part (b), see \cite[Proposition~2.6(b)]{fan2022tracy}; the first three claims of part (c) follow from \cite[Lemma~A.3 and equation~(A.11)]{knowles2017anisotropic}. For the last claim of part (c), if $\sigma_\alpha\leq 1/(2|m_*|)$, then $|\sigma_\alpha m_*|\leq 1/2$, so $|1+\sigma_\alpha m_*|\geq 1/2$. If $\sigma_\alpha> 1/(2|m_*|)$, then $\sigma_\alpha>c$ because $|m_*|\asymp 1$. Hence,
\[
    |1+\sigma_\alpha m_*|=\sigma_\alpha|\sigma_\alpha^{-1}+m_*|>c\delta.
\]
This completes the proof.
\end{proof}

We next record the consequences of the averaged local law that we will need, following
\cite[Corollary~2.7(a)--(c)]{fan2026anisotropic}. For a $\delta$-regular edge
$E_*$ and a constant $\delta'>0$, if $E_*$ is a right edge, define the classical locations $\theta(i)$ and the integer $J_{\delta'}$
by
\[
    n\int_{\theta(i)}^{E_*}\rho_0(x)\;dx=i-\frac{1}{2},\quad J_{\delta'}:=\left\lfloor n\int_{E_*-\delta'}^{E_*}\rho_0(x)\;dx+\frac{1}{2}\right\rfloor.
\]
Similarly, if $E_*$ is a left edge, define $\theta(i)$ and $J_{\delta'}$ by
\[
    n\int_{E_*}^{\theta(i)}\rho_0(x)\;dx=i-\frac{1}{2},\quad J_{\delta'}:=\left\lfloor n\int_{E_*}^{E_*+\delta'}\rho_0(x)\;dx+\frac{1}{2}\right\rfloor.
\]

\begin{lemma}\label{lem:eigenvalue rigidity}
Under Assumptions \ref{ass:A1} and \ref{ass:A2}, let $E_*$ be a
$\delta$-regular edge for some constant $\delta>0$. Then there exists a constant
$\delta'>0$ such that $J_{\delta'}\asymp n$; $\theta(i)\in[E_*-\delta',E_*]$ (for a
right edge) or $\theta(i)\in[E_*,E_*+\delta']$ (for a left edge) if and only if
$1\leq i\leq J_{\delta'}$; and $|E_*-\theta(i)|\asymp (i/n)^{2/3}$ uniformly in
$1\leq i\leq J_{\delta'}$. Moreover, there exist a constant $C'>0$ and, for all
$\eps,D>0$, a constant $C\equiv C(\delta,\eps,D)>0$ such that, with probability at
least $1-Cn^{-D}$, the following hold:
\begin{enumerate}[(a)]
    \item For all $z\in\bD$,
    \[
        |\widetilde m_n(z)-m_*|\leq C'n^{-1/3+\eps+\tau/2},\quad n^{-1}\|R(z)\|_F\leq C'n^{-1/3+\eps+\tau/4},
    \]
    where $R(z)=(\widehat\Sigma-zI_d)^{-1}$ and $\widetilde m_n(z)=n^{-1}\Tr(\widetilde\Sigma-zI_n)^{-1}$.
    \item $\|\widehat\Sigma\|_\op\leq C'$.
    \item If $E_*$ is a right edge, then no eigenvalues of $\widehat\Sigma$ lie in
    $[E_*+n^{-2/3+\eps},E_*+\delta']$. If $E_*$ is a left edge, then no eigenvalues of
    $\widehat\Sigma$ lie in $[E_*-\delta',E_*-n^{-2/3+\eps}]$.
    \item The eigenvalues $\lambda_1,\lambda_2,\ldots,\lambda_{J_{\delta'}}$ near $E_*$ satisfy
    \[
        |\lambda_i-\theta(i)|\leq C'n^\eps i^{-1/3}n^{-2/3}\quad\text{for all }1\leq i\leq J_{\delta'}.
    \]
\end{enumerate}
\end{lemma}
\begin{proof}
We prove the result when $E_*$ is a right edge; the case of a left edge is analogous. If $E_*$ is $\delta$-regular, then Lemma \ref{lem:properties of m} shows that, for all $x\in(E_*-\delta',E_*)$, the density satisfies $\rho_0(x)\asymp\sqrt{E_*-x}$. This implies
\[
    J_{\delta'}\asymp n\delta'^{3/2},\quad |E_*-\theta(i)|\asymp (i/n)^{2/3}.
\]
The quantile equation also gives the exact relation
\[
    \theta(i)\in[E_*-\delta',E_*]\iff 1\leq i\leq J_{\delta'}.
\]
Parts (b), (c), and (d) follow from
\cite[Corollary~2.7(a)--(c)]{fan2026anisotropic}, respectively, using the
local indexing convention. For the first claim of part (a), Theorem \ref{thm:local law} implies
\[
    |\widetilde m_n(z)-\widetilde m_0(z)|\leq C'n^\eps(n\Im z)^{-1}\leq C'n^{-1/3+\eps}.
\]
On the other hand, \cite[Proposition~3.3]{fan2022tracy} implies
\[
    |\widetilde m_0(z)-m_*|\leq C'\sqrt{|z-E_*|+\Im z}\leq C'n^{-1/3+\tau/2}.
\]
So the triangle inequality gives
\[
    |\widetilde m_n(z)-m_*|\leq |\widetilde m_n(z)-\widetilde m_0(z)|+|\widetilde m_0(z)-m_*|\leq C'n^{-1/3+\eps+\tau/2}.
\]
For the second claim, \cite[Theorem~2.5 and Lemma~4.2]{fan2026anisotropic} and Lemma \ref{lem:properties of m} imply
\begin{align*}
    n^{-1}\|R(z)\|_F&\leq C'n^{\eps}\sqrt{\frac{\Im\widetilde m_0(z)}{n\Im z}+\frac{1}{(n\Im z)^2}}\leq C'n^{\eps}\sqrt{\frac{\sqrt{|z-E_*|+\Im z}}{n\Im z}+\frac{1}{(n\Im z)^2}}\\
    &\leq C'n^{-1/3+\eps+\tau/4}.
\end{align*}
\end{proof}

\section{Loop equation}\label{sec:loop equation}
In this section we verify the loop equation hierarchy of Theorem \ref{thm:loop equation}. To also deduce tightness of the leading eigenvalue $\lambda_1$, we prove the estimates on a compact set $K \equiv K(n)$ that grows slowly with $n$. Throughout, $\spec(\widehat\Sigma)$ and $\spec(\widetilde\Sigma)$ denote the multi-sets of eigenvalues of $\widehat\Sigma$ and $\widetilde\Sigma$, counted with multiplicity.

\begin{lemma}\label{lem:loop equation verify}
Under Assumptions \ref{ass:A1} and \ref{ass:A2}, let $E_*=z_0(m_*)$ be a
$\delta$-regular edge for some $\delta>0$, and let
$c_*:=(z_0''(m_*)/2)^{1/3}$. For any $\lambda\in\spec(\widetilde\Sigma)$, let $\xi_\lambda=c_*^{-1}n^{2/3}(\lambda-E_*)$ and let $c_n=-n^{1/3}c_*m_*$. For $w\in\C\setminus\R$, define, as in Theorem \ref{thm:loop equation},
\[
    s_n(w):=\sum_{\lambda\in\spec(\widetilde\Sigma)}\frac{1}{\xi_\lambda-w}+c_n.
\]
Then, for any $0<\eps,\tau<1/100$ and any $p\in\N$, there exist constants $C\equiv C(\eps,\tau, p)>0$ and $C'\equiv C'(p)>0$ such that for all $w_1,\ldots,w_p$ satisfying $|w_j|\leq n^{\tau}$ and $|\Im w_j|\geq \tau$ for $1 \leq j \leq p$,
\begin{align*}
    &\left|\E\left[(s_n'(w_1)+(s_n(w_1))^2-w_1)\prod_{j=2}^ps_n(w_j)\right]+2\sum_{j=2}^p\E\left[\partial_{w_j}\left(\frac{s_n(w_1)-s_n(w_j)}{w_1-w_j}\right)\prod_{\substack{2\leq l\leq p\\ l\neq j}}s_n(w_l)\right]\right|\\
    &\leq Cn^{-1/6+\eps+C'\tau}.
\end{align*}
\end{lemma}

For $z\in\C^+$, define the resolvents and Stieltjes transforms of $\widehat\Sigma$ and $\widetilde\Sigma$:
\[
    R(z)=(\widehat\Sigma-zI_d)^{-1},\quad \widetilde R(z)=(\widetilde\Sigma-zI_n)^{-1},\quad m_n(z)=d^{-1}\Tr R(z),\quad \widetilde m_n(z)=n^{-1}\Tr\widetilde R(z).
\]
The two transforms satisfy
\begin{equation}\label{eq:covariance gram relation}
    \widetilde m_n(z)=\gamma m_n(z)+(1-\gamma)(-1/z).
\end{equation}

The proof of Lemma \ref{lem:loop equation verify} has two key ingredients. The first is a QUE-type approximation for the quantity $\u_i^*G\u_i$, where $\u_i$ is a single eigenvector of $\widehat\Sigma$ at a regular edge of the spectrum, and $G$ is a bounded deterministic matrix. Such quantities also arise in applications to eigenvalue shrinkage estimation of $\Sigma$ \cite{ledoit2011eigenvectors,ledoit2012nonlinear}. For linear sample covariance models with $\x=\Sigma^{1/2}\z$, related estimates have been shown (for both bulk and edge eigenvectors, with different quantitative rates) in \cite[Theorem 2.4]{ding2026eigenvector} and \cite[Theorem 2.2]{lin2026eigenvector}. Here, in the setting of our non-linear model, we develop a simple version of this estimate restricted to a regular edge of the spectrum, with a rate that is suboptimal but is sufficient for our purposes.

\begin{lemma}\label{lem:covariance alignment}
Under the assumptions of Lemma \ref{lem:loop equation verify}, let $G\in\R^{d\times d}$ be a deterministic symmetric matrix such that $\|G\|_\op\leq \delta^{-1}$. Fix any constant $0<\eps<1$. Then uniformly over all local indices $1\leq i\leq n^{1-\eps}$, we have
\[
    \left|\u_i^*G\u_i-E_*^{-1}n^{-1}\Tr G\Sigma(I+m_*\Sigma)^{-2}\right|\prec(i/n)^{1/3},
\]
where $\u_i$ is a unit-norm eigenvector of $\widehat\Sigma$ corresponding to the $i$th eigenvalue $\lambda_i$ near $E_*$.
\end{lemma}

The second ingredient is the following approximate Gaussian integration-by-parts identity. In the Gaussian case $\x_i \sim \cN(0,\Sigma)$, the identity is exact without the $n^{-5/6+C\tau}$ error. For general non-Gaussian and non-linear $\x_i$, the proof bounds the integration-by-parts error via a suitable bound on the fourth cumulant tensor $\kappa_4(\x_i) \in (\R^d)^{\otimes 4}$.

\begin{lemma}\label{lem:approximate integration by part}
Under the assumptions of Lemma \ref{lem:loop equation verify}, let
$z_j=E_*+c_*n^{-2/3}w_j$ for all $1\leq j\leq p$. Then there exists
a constant $C\equiv C(p)>0$ such that uniformly over $i\in[n]$,
\begin{align*}
    &n^{-1}\E\left[\x_i^*(I+\widetilde
m_n(z_1)\Sigma)^{-1}R(z_1)\x_i\prod_{j=2}^ps_n(w_j)\right]\\
    &=\sum_{\alpha,\beta=1}^d\Sigma[\alpha,\beta]\E\left[\partial_{\x_i[\beta]}\left(n^{-1}\e_\alpha^*(I+\widetilde m_n(z_1)\Sigma)^{-1}R(z_1)\x_i\prod_{j=2}^ps_n(w_j)\right)\right]+\Oprec(n^{-5/6+C\tau}).
\end{align*}
\end{lemma}

We defer the proofs of these two lemmas to Sections \ref{sec:proof of QUE} and \ref{sec:proof of integration by part}, respectively. In this section, we show how these ingredients combine to yield the loop equation of Lemma \ref{lem:loop equation verify}. First, Lemma \ref{lem:covariance alignment} and the averaged local law imply the following bounds.

\begin{lemma}\label{lem:scalar replacement}
Under the assumptions of Lemma \ref{lem:loop equation verify}, for some constant $C>0$, uniformly over all $z\in\bD$,
\begin{align*}    n^{-2}\sum_{\lambda\in\spec(\widehat\Sigma)}\frac{|\lambda\u_\lambda^*(I+\widetilde m_n\Sigma)^{-1}\Sigma\u_\lambda+m_*c_*^3|}{|\lambda-z|^2}&\prec n^{-5/6+C\tau},\\
n^{-3/2}\sum_{\lambda\in\spec(\widehat\Sigma)}\frac{1}{|\lambda-z|^{3/2}}&\prec n^{-1/2+C\tau},
\end{align*}
where $\{ \u_\lambda \}$ is an orthonormal eigenbasis of $\widehat \Sigma$ as in Section \ref{sec:proof ideas}. Note that the first bound also holds with $\widetilde m_n$ replaced by $m_*$.
\end{lemma}
\begin{proof}
To apply Lemma \ref{lem:covariance alignment}, let $G=\Sigma(I+m_*\Sigma)^{-1}$, which satisfies $\| G \|_\op < \delta^{-1}$ by Definition \ref{def:regular-edge}. We have
\begin{align*}
    n^{-1}\Tr G\Sigma(I+m_*\Sigma)^{-2}
    &=n^{-1}\sum_{\alpha=1}^d\frac{\sigma_\alpha^2}{(1+\sigma_\alpha m_*)^3}\\
    &=n^{-1}\sum_{\alpha=1}^d\frac{\sigma_\alpha^2}{(1+\sigma_\alpha m_*)^2}-n^{-1}\sum_{\alpha=1}^d\frac{\sigma_\alpha^3m_*}{(1+\sigma_\alpha m_*)^3}\\
    &=\frac{1}{m_*^2}-z_0'(m_*)-\frac{m_*}{2}\left(z_0''(m_*)+\frac{2}{m_*^3}\right)=-m_*c_*^3.
\end{align*}
Now, decompose the spectrum of $\widehat\Sigma$ as
\[
    \spec(\widehat\Sigma)=(\spec(\widehat\Sigma)\cap[E_*-\delta',E_*+\delta'])\cup(\spec(\widehat\Sigma)\setminus[E_*-\delta',E_*+\delta']),
\]
where, for all $\lambda\in\spec(\widehat\Sigma)\setminus[E_*-\delta',E_*+\delta']$, we have $|\lambda-z|\geq \delta'/2$. Let $\lambda_1,\ldots,\lambda_{J_{\delta'}}$ be the local eigenvalues near $E_*$. For all $n^\xi\leq i\leq J_{\delta'}$, where $0< \xi<1$, Lemma \ref{lem:eigenvalue rigidity} gives, for any $\eps<\xi$ and $D>0$, with probability at least $1-Cn^{-D}$,
\[
    |\lambda_i-E_*|\geq |E_*-\theta(i)|-|\lambda_i-\theta(i)| \geq c(i/n)^{2/3}-n^\eps i^{-1/3}n^{-2/3}\geq c'(i/n)^{2/3}.
\]
Moreover, for $\xi>3\tau/2$, we then have
\begin{equation}\label{eq:gap lower bound}
    |\lambda_i-z|\geq |\lambda_i-E_*|-|z -E_*| \geq c'(i/n)^{2/3}-|c_*|n^{-2/3+\tau}\geq c''(i/n)^{2/3}.
\end{equation}
In particular, at $i=J_{\delta'}$, we have $|\lambda_i-z|\geq c''$. Let $L:=\{\lambda_i:1\leq i\leq J_{\delta'}\}$. Since the eigenvalues are ordered, it follows that any $\lambda\in\spec(\widehat\Sigma)\setminus L$ must satisfy $|\lambda-z|\geq c$ for some constant $c>0$. Next, by the identity $A^{-1}-B^{-1}=A^{-1}(B-A)B^{-1}$, we have
\[
    (I+\widetilde m_n\Sigma)^{-1}\Sigma=(I+m_*\Sigma)^{-1}\Sigma+(m_*-\widetilde m_n)(I+\widetilde m_n\Sigma)^{-1}(I+m_*\Sigma)^{-1}\Sigma^2.
\]
Thus, Lemmas \ref{lem:properties of m} and \ref{lem:eigenvalue rigidity} give
\[
    \lambda\u_\lambda^*(I+\widetilde m_n\Sigma)^{-1}\Sigma\u_\lambda=\lambda\u_\lambda^*(I+m_*\Sigma)^{-1}\Sigma\u_\lambda+\Oprec(n^{-1/3+\tau/2}).
\]
Then for all $\lambda_i\in L$, Lemma \ref{lem:covariance alignment} implies
\[
    |\lambda_i\u_i^*(I+\widetilde m_n\Sigma)^{-1}\Sigma\u_i+m_*c_*^3|\prec (i/n)^{1/3}+n^{-1/3+\tau/2}.
\]
(Lemma \ref{lem:covariance alignment} applies for $1 \leq i \leq n^{1-\eps}$; for $n^{1-\eps} < i \leq J_{\delta'}$, this bound holds trivially, since its left side is $\prec 1$ and $(i/n)^{1/3} \geq n^{-\eps/3}$, where $\eps >0$ is arbitrary.) For all $\lambda\in\spec(\widehat\Sigma)\setminus L$, we have by Lemma \ref{lem:properties of m}
\[
    |\lambda\u_\lambda^*(I+\widetilde m_n\Sigma)^{-1}\Sigma\u_\lambda+m_*c_*^3|\prec|\lambda\u_\lambda^*(I+m_*\Sigma)^{-1}\Sigma\u_\lambda|+|m_*c_*^3|+n^{-1/3+\tau/2}\prec 1.
\]
Thus, we can write
\begin{align*}
    &n^{-2}\sum_{\lambda\in\spec(\widehat\Sigma)}\frac{|\lambda\u_\lambda^*(I+\widetilde m_n\Sigma)^{-1}\Sigma\u_\lambda+m_*c_*^3|}{|\lambda-z|^2}\\
    &\prec n^{-2}\sum_{\lambda\in\spec(\widehat\Sigma)\setminus L}\frac{1}{|\lambda-z|^2}+n^{-2}\sum_{i=1}^{J_{\delta'}}\frac{(i/n)^{1/3}+n^{-1/3+\tau/2}}{|\lambda_i-z|^2}\\
    &\prec n^{-2}\sum_{i=1}^{n^\xi}\frac{(i/n)^{1/3}+n^{-1/3+\tau/2}}{|\lambda_i-z|^2}+n^{-2}\sum_{i=n^\xi+1}^{J_{\delta'}}\frac{(i/n)^{1/3}+n^{-1/3+\tau/2}}{|\lambda_i-z|^2}+n^{-1},
\end{align*}
where in the last step we applied the bound $|\lambda-z|\geq c$ for all $\lambda\in\spec(\widehat\Sigma)\setminus L$.
Choosing $\xi>3\tau/2$, for the first term, Lemma \ref{lem:eigenvalue rigidity} gives
\[
    n^{-2}\sum_{i=1}^{n^\xi}\frac{(i/n)^{1/3}+n^{-1/3+\tau/2}}{|\lambda_i-z|^2}\prec n^{-2}\|R\|_F^2\times n^{-1/3+\xi/3}\prec n^{-(3-\xi)/3+C\tau}.
\]
For the second term, (\ref{eq:gap lower bound}) gives
\begin{align*}
    &n^{-2}\sum_{i=n^\xi+1}^{J_{\delta'}}\frac{(i/n)^{1/3}+n^{-1/3+\tau/2}}{|\lambda_i-z|^2}\prec n^{-2}\sum_{i=n^\xi+1}^{J_{\delta'}}\frac{1}{|\lambda_i-z|^2}\\
    &\prec n^{-2+4/3}\sum_{i=n^\xi+1}^{J_{\delta'}}i^{-4/3}\leq n^{-2+4/3}\int_{n^\xi}^{J_{\delta'}}x^{-4/3}\;dx\prec n^{-2+4/3}n^{-\xi/3}\prec n^{-(2+\xi)/3}.
\end{align*}
Taking $\xi=1/2$ and combining these estimates,
\[
    n^{-2}\sum_{\lambda\in\spec(\widehat\Sigma)}\frac{|\lambda\u_\lambda^*(I+\widetilde m_n\Sigma)^{-1}\Sigma\u_\lambda+m_*c_*^3|}{|\lambda-z|^2}\prec n^{-5/6+C\tau}.
\]
This proves the first claim of the lemma. The same argument with $m_*$ in place of $\widetilde m_n$ (for which the error term $n^{-1/3+ \tau/2}$ above is absent) proves the first claim with $\widetilde m_n$ replaced by $m_*$.

For the second claim, we similarly have
\begin{align*}
n^{-3/2}\sum_{\lambda\in\spec(\widehat\Sigma)}\frac{1}{|\lambda-z|^{3/2}}
    \prec n^{-2}\sum_{i=1}^{n^\xi}\frac{\sqrt{n}|\lambda_i-z|^{1/2}}{|\lambda_i-z|^2}+n^{-3/2}\sum_{i=n^\xi+1}^{J_{\delta'}}\frac{1}{|\lambda_i-z|^{3/2}}+n^{-1/2}.
\end{align*}
For $1\leq i\leq n^\xi$, Lemma \ref{lem:eigenvalue rigidity} gives
\[
    |\lambda_i-z|\prec |\lambda_i-\theta(i)|+|E_*-\theta
    (i)|+n^{-2/3+\tau}\prec n^{-2/3} + n^{-2/3+2\xi/3}+ n^{-2/3+\tau}\prec n^{-2/3+2\xi/3},
\]
so
\[
    n^{-2}\sum_{i=1}^{n^\xi}\frac{\sqrt{n}|\lambda_i-z|^{1/2}}{|\lambda_i-z|^2}\prec n^{-2}\|R\|_F^2 \times n^{1/6+\xi/3}\prec n^{-1/2+\xi/3+C\tau}.
\]
For the second term, (\ref{eq:gap lower bound}) gives
\[
    n^{-3/2}\sum_{i=n^\xi+1}^{J_{\delta'}}\frac{1}{|\lambda_i-z|^{3/2}}\prec n^{-3/2+1}\sum_{i=n^\xi+1}^{J_{\delta'}}i^{-1}\leq n^{-1/2}\int_{n^\xi}^{J_{\delta'}}x^{-1}\;dx\prec n^{-1/2}\log(n),
\]
so taking $\xi=2\tau$ completes the proof.
\end{proof}

\begin{lemma}\label{lem:differentiation}
For any $p\in\N$ and $w_1,\ldots,w_p\in\C\setminus\R$, let $z_i=E_*+c_*n^{-2/3}w_i$ for all $1\leq i\leq p$. Then
\begin{align*}
    &\sum_{\alpha,\beta=1}^d\Sigma[\alpha,\beta]\partial_{\x_i[\beta]}\left(n^{-1}\e_\alpha^*(I+\widetilde m_n(z_1)\Sigma)^{-1}R(z_1)\x_i\prod_{j=2}^ps_n(w_j)\right)\\
    &=a_i(z_1)\prod_{j=2}^ps_n(w_j)-2\sum_{j=2}^p\Big(c_*n^{-3+1/3}\x_i^*R^2(z_j) (I+\widetilde m_n(z_1)\Sigma)^{-1}\Sigma R(z_1)\x_i\Big)\prod_{\substack{2\leq l\leq p\\l\neq j}}s_n(w_l),
\end{align*}
where
\begin{align*}
    a_i(z)&=(1-n^{-1}\x_i^*R(z)\x_i)n^{-1}\Tr(I+\widetilde m_n(z)\Sigma)^{-1}\Sigma R(z)-n^{-2}\x_i^*R(z)(I+\widetilde m_n(z)\Sigma)^{-1}\Sigma R(z)\x_i\\
    &\hspace{1in}+2n^{-3}\x_i^*R(z)^2(I+\widetilde m_n(z)\Sigma)^{-2}\Sigma^2R(z)\x_i.
\end{align*}
\end{lemma}
\begin{proof}
Since $R(z)=R(z)^\top$ (without complex conjugation), for any $i\in[n]$ and $\alpha,\beta\in[d]$, we have
\begin{align*}
    &\partial_{\x_i[\beta]} \e_\alpha^*(I+\widetilde m_n\Sigma)^{-1}R\x_i\\
    &=\e_\alpha^*(I+\widetilde m_n\Sigma)^{-1}\left(\partial_{\x_i[\beta]}R\right)\x_i
    -\e_\alpha^*(I+\widetilde m_n\Sigma)^{-2}\Sigma R\x_i\left(\partial_{\x_i[\beta]}\widetilde m_n\right)+\e_\alpha^*(I+\widetilde m_n\Sigma)^{-1}R\e_\beta\\
    &=-\e_\alpha^*(I+\widetilde m_n\Sigma)^{-1}R(n^{-1}\e_\beta\x_i^*+n^{-1}\x_i\e_\beta^*)R\x_i\\
    &\qquad+\Big(\e_\alpha^*(I+\widetilde m_n\Sigma)^{-2}\Sigma R\x_i\Big)\Big( n^{-1}\Tr R(n^{-1}\e_\beta\x_i^*+n^{-1}\x_i\e_\beta^*)R\Big)+\e_\alpha^*(I+\widetilde m_n\Sigma)^{-1}R\e_\beta\\
    &=-n^{-1}\e_\alpha^*(I+\widetilde m_n\Sigma)^{-1}R\e_\beta \x_i^*R\x_i-n^{-1}\x_i^*R(I+\widetilde m_n\Sigma)^{-1}\e_\alpha\e_\beta^*R\x_i\\
    &\qquad+2n^{-2}\x_i^*R^2\e_\beta\e_\alpha^*(I+\widetilde m_n\Sigma)^{-2}\Sigma
R\x_i+\e_\alpha^*(I+\widetilde m_n\Sigma)^{-1}R\e_\beta.
\end{align*}
Thus,
\begin{align*}
&n^{-1}\sum_{\alpha,\beta=1}^d\Sigma[\alpha,\beta]\partial_{\x_i[\beta]}(\e_\alpha^*(I+\widetilde m_n\Sigma)^{-1}R\x_i)\\
    &=-\Big(n^{-1}\Tr(I+\widetilde m_n\Sigma)^{-1}\Sigma R\Big)\Big( n^{-1}\x_i^*R\x_i\Big)-n^{-2}\x_i^*R(I+\widetilde m_n\Sigma)^{-1}\Sigma R\x_i\\
    &\qquad+2n^{-3}\x_i^*R^2(I+\widetilde m_n\Sigma)^{-2}\Sigma^2R\x_i+n^{-1}\Tr(I+\widetilde m_n\Sigma)^{-1}\Sigma R\\
    &=(1-n^{-1}\x_i^*R\x_i)n^{-1}\Tr(I+\widetilde m_n\Sigma)^{-1}\Sigma R-n^{-2}\x_i^*R(I+\widetilde m_n\Sigma)^{-1}\Sigma R\x_i\\
    &\qquad+2n^{-3}\x_i^*R^2(I+\widetilde m_n\Sigma)^{-2}\Sigma^2R\x_i=: a_i(z_1).
\end{align*}
The definition of $s_n$ gives $s_n(w_j)=c_*n^{1/3}(\widetilde m_n(z_j)-m_*)$ for all $1\leq j\leq p$, and hence
\begin{align*}
    \partial_{\x_i[\beta]}s_n(w_j)&=c_*n^{1/3}\partial_{\x_i[\beta]}\widetilde m_n(z_j)=-c_*n^{-2/3}\Tr R(n^{-1}\e_\beta\x_i^*+n^{-1}\x_i\e_\beta^*)R\\
    &=-2c_*n^{-2+1/3}\e_\beta^*R^2\x_i.
\end{align*}
It follows from the product rule that
\begin{align*}
&\sum_{\alpha,\beta=1}^d\Sigma[\alpha,\beta]\partial_{\x_i[\beta]}\left(n^{-1}\e_\alpha^*(I+\widetilde m_n(z_1)\Sigma)^{-1}R(z_1)\x_i\prod_{j=2}^ps_n(w_j)\right)\\
    &=a_i(z_1)\prod_{j=2}^ps_n(w_j)-2\sum_{j=2}^p(c_*n^{-3+1/3}\x_i^*R^2(z_j) (I+\widetilde m_n(z_1)\Sigma)^{-1}\Sigma R(z_1)\x_i)\prod_{\substack{2\leq l\leq p\\l\neq j}}s_n(w_l).
\end{align*}
\end{proof}

We now prove Lemma \ref{lem:loop equation verify}.
\begin{proof}[Proof of Lemma \ref{lem:loop equation verify}]
Since for all $w\in\C\setminus\R$, we have $\overline{s_n(\overline{w})}=s_n(w)$ and $\overline{s_n'(\overline{w})}=s_n'(w)$, it suffices to prove Lemma \ref{lem:loop equation verify} when $c_*w_j\in\C^+$. Moreover, since $\overline{R(\overline{z})} = R(z)$ and $\overline{\widetilde m_n (\overline{z})} = \widetilde m_n (z)$, each estimate used below that is stated for $z \in \bD$ holds equally for $\overline{z}$ (by complex conjugation, or, for estimates involving several spectral parameters, by the same proof). To simplify notation, we therefore assume that $c_* w_j \in \C^+$, i.e., $z_j=E_*+c_*n^{-2/3}w_j\in\bD$, for all $1 \leq j \leq p$.

Averaging the approximate Gaussian integration-by-parts identity in Lemma \ref{lem:approximate integration by part} over $i\in[n]$ gives
\begin{align*}
    &\underbrace{\E\left[n^{-1}\Tr(I+\widetilde m_n(z_1)\Sigma)^{-1}R(z_1)\widehat\Sigma\prod_{j=2}^ps_n(w_j)\right]}_{\mathbf{I}}\\
    &\underbrace{-n^{-1}\sum_{i=1}^n\sum_{\alpha,\beta=1}^d\Sigma[\alpha,\beta]\E\left[\partial_{\x_i[\beta]}\left(n^{-1}\e_\alpha^*(I+\widetilde m_n(z_1)\Sigma)^{-1}R(z_1)\x_i\prod_{j=2}^ps_n(w_j)\right)\right]}_{\mathbf{II}}=\Oprec(n^{-5/6+C\tau}).
\end{align*}
Using $R\widehat\Sigma=I+zR$, $(I+\widetilde m_n\Sigma)^{-1}=I-\widetilde m_n (I+\widetilde m_n\Sigma)^{-1}\Sigma$, $n^{-1}\Tr I_d=\gamma$,
the relation $\widetilde m_n=\gamma m_n+(1-\gamma)(-1/z)$, and the definition of $z_0(m)$ in \eqref{eq:z0m}, we have
\begin{align*}
    &n^{-1}\Tr(I+\widetilde m_n\Sigma)^{-1}R\widehat\Sigma=n^{-1}\Tr(I+\widetilde m_n\Sigma)^{-1}+zn^{-1}\Tr(I+\widetilde m_n\Sigma)^{-1}R\\
    &=\gamma-\widetilde m_nn^{-1}\Tr(I+\widetilde m_n\Sigma)^{-1}\Sigma+zn^{-1}\Tr(I+\widetilde m_n\Sigma)^{-1}R\\
    &=\gamma-\widetilde m_nn^{-1}\Tr(I+\widetilde m_n\Sigma)^{-1}\Sigma+z\gamma m_n-z\widetilde m_nn^{-1}\Tr(I+\widetilde m_n\Sigma)^{-1}\Sigma R\\
    &=-\widetilde m_n(-1/\widetilde m_n+n^{-1}\Tr(I+\widetilde m_n\Sigma)^{-1}\Sigma)+z\widetilde m_n-z\widetilde m_nn^{-1}\Tr(I+\widetilde m_n\Sigma)^{-1}\Sigma R\\
    &=\widetilde m_n[z-z_0(\widetilde m_n)]-z\widetilde m_nn^{-1}\Tr(I+\widetilde m_n\Sigma)^{-1}\Sigma R.
\end{align*}
Thus,
\[
    \mathbf{I}=\E\left[\widetilde m_n(z_1)(z_1-z_0(\widetilde m_n(z_1)))\prod_{j=2}^ps_n(w_j)\right]-\E\left[z_1\widetilde m_n(z_1)n^{-1}\Tr(I+\widetilde m_n(z_1)\Sigma)^{-1}\Sigma R(z_1)\prod_{j=2}^ps_n(w_j)\right].
\]
On the other hand, using Lemma \ref{lem:differentiation}, we can write
\begin{align*}
    \mathbf{II}&=\underbrace{-n^{-1}\sum_{i=1}^n\E\left[a_i(z_1)\prod_{j=2}^ps_n(w_j)\right]}_{\mathbf{III}}\\
    &\qquad+\underbrace{2n^{-1}\sum_{i=1}^n\sum_{j=2}^p\E\left[(c_*n^{-3+1/3}\x_i^*R^2(z_j) (I+\widetilde m_n(z_1)\Sigma)^{-1}\Sigma R(z_1)\x_i)\prod_{\substack{2\leq l\leq p\\l\neq j}}s_n(w_l)\right]}_{\mathbf{IV}}
\end{align*}
For $\mathbf{III}$, the definition of $a_i(z)$ gives
\begin{align*}
    n^{-1}\sum_{i=1}^na_i(z)&=(1-n^{-1}\Tr R\widehat\Sigma)n^{-1}\Tr(I+\widetilde m_n\Sigma)^{-1}\Sigma R-n^{-2}\Tr R(I+\widetilde m_n\Sigma)^{-1}\Sigma R\widehat\Sigma\\
        &\qquad+2n^{-3}\Tr \widehat\Sigma R^2(I+\widetilde m_n\Sigma)^{-2}\Sigma^2R.
    \end{align*}
    Applying the relation $\widetilde m_n=\gamma m_n+(1-\gamma)(-1/z)$ which gives
\[
    n^{-1}\Tr R\widehat\Sigma=n^{-1}\Tr R(\widehat\Sigma-zI)+zn^{-1}\Tr R=\gamma+z\gamma m_n=z\widetilde m_n+1,
\]
and applying also Lemma \ref{lem:eigenvalue rigidity} and Cauchy--Schwarz to bound
\[
    |n^{-3}\Tr \widehat\Sigma R^2(I+\widetilde m_n\Sigma)^{-2}\Sigma^2R|\prec \|\widehat\Sigma\|_\op(n^{-1}\|R\|_F)^3\prec n^{-1+C\tau},
\]
we then have
\begin{align*}
n^{-1}\sum_{i=1}^na_i(z)
    &=-z\widetilde m_nn^{-1}\Tr(I+\widetilde m_n\Sigma)^{-1}\Sigma R-n^{-2}\Tr R(I+\widetilde m_n\Sigma)^{-1}\Sigma R\widehat\Sigma+\Oprec(n^{-1+C\tau})\\
    &=-z\widetilde m_nn^{-1}\Tr(I+\widetilde m_n\Sigma)^{-1}\Sigma R+m_*c_*^3n^{-2}\Tr R^2\\
    &\hspace{1in}-(n^{-2}\Tr R(I+\widetilde m_n\Sigma)^{-1}\Sigma R\widehat\Sigma+m_*c_*^3n^{-2}\Tr R^2)+\Oprec(n^{-1+C\tau}).
\end{align*}
For the term in parentheses, by Lemmas \ref{lem:properties of m}, \ref{lem:eigenvalue rigidity}, and \ref{lem:scalar replacement}, we have
\begin{align*}
    &|n^{-2}\Tr R(I+\widetilde m_n\Sigma)^{-1}\Sigma R\widehat\Sigma+m_*c_*^3n^{-2}\Tr R^2|\\
    &\leq |n^{-2}\Tr R(I+m_*\Sigma)^{-1}\Sigma R\widehat\Sigma+m_*c_*^3n^{-2}\Tr R^2|\\
    &\qquad+|\widetilde m_n-m_*||n^{-2}\Tr R(I+\widetilde m_n\Sigma)^{-1}(I+m_*\Sigma)^{-1}\Sigma^2 R\widehat\Sigma|\\
    &\prec n^{-2}\sum_{\lambda\in\spec(\widehat\Sigma)}\frac{|\lambda\u_\lambda^*(I+m_*\Sigma)^{-1}\Sigma\u_\lambda+m_*c_*^3|}{|\lambda-z|^2}+\underbrace{|\widetilde m_n-m_*|\|\widehat\Sigma\|_\op(n^{-1}\|R\|_F)^2}_{\Oprec(n^{-1+C\tau})}\prec n^{-5/6+C\tau}.
\end{align*}
Thus
\begin{align*}
\mathbf{III}&=\E\left[z_1\widetilde m_n(z_1)n^{-1}\Tr(I+\widetilde m_n(z_1)\Sigma)^{-1}\Sigma R(z_1)\prod_{j=2}^p s_n(w_j)\right]\\
&\hspace{1in}-\E\left[m_*c_*^3n^{-2}\Tr R(z_1)^2\prod_{j=2}^ps_n(w_j)\right]+\Oprec(n^{-5/6+C\tau}),
\end{align*}
where we also applied $|s_n(w_j)|=|c_*n^{1/3}(\widetilde m_n(z_j)-m_*)|\prec n^{\tau/2}$ from Lemma \ref{lem:eigenvalue rigidity}. 
Similarly, for $\mathbf{IV}$ and any $2 \leq j \leq p$, we have
\begin{align*}
    &n^{-1}\sum_{i=1}^n c_*n^{1/3}n^{-3}\x_i^*R^2(z_j)(I+\widetilde m_n(z_1)\Sigma)^{-1}\Sigma R(z_1)\x_i\\
    &=c_*n^{1/3}n^{-3}\Tr R^2(z_j)(I+\widetilde m_n(z_1)\Sigma)^{-1}\Sigma R(z_1)\widehat\Sigma,
\end{align*}
and Lemmas \ref{lem:properties of m},
\ref{lem:eigenvalue rigidity}, and \ref{lem:scalar replacement} give the bound
\begin{align*}
    &\Big|c_*n^{1/3}\Big(n^{-3}\Tr R^2(z_j)(I+\widetilde m_n(z_1)\Sigma)^{-1}\Sigma R(z_1)\widehat\Sigma+m_*c_*^3n^{-3}\Tr R^2(z_j)R(z_1)\Big)\Big|\\
    &\prec n^{1/3}n^{-3}\sum_{\lambda\in\spec(\widehat\Sigma)}\frac{|\lambda\u_\lambda^*(I+m_*\Sigma)^{-1}\Sigma\u_\lambda+m_*c_*^3|}{|\lambda-z_j|^2|\lambda-z_1|}+n^{-1+C\tau}\\
    &\prec n^{1/3}n^{-1}\max_{\lambda\in\spec(\widehat\Sigma)}|\lambda-z_1|^{-1}\times n^{-2}\sum_{\lambda\in\spec(\widehat\Sigma)}\frac{|\lambda\u_\lambda^*(I+m_*\Sigma)^{-1}\Sigma\u_\lambda+m_*c_*^3|}{|\lambda-z_j|^2}+n^{-1+C\tau}\\
    &\prec n^{-5/6+C\tau}+n^{-1+C\tau}\prec n^{-5/6+C\tau},
\end{align*}
where the last step uses $n^{-1}|\lambda-z_1|^{-1}\leq |c_*|^{-1}n^{-1}|n^{-2/3}\Im
w_1|^{-1}\prec n^{-1/3}$. Thus,
\begin{align*}
    \mathbf{II}=\mathbf{III}+\mathbf{IV}&=\E\left[z_1\widetilde m_n(z_1)n^{-1}\Tr(I+\widetilde m_n(z_1)\Sigma)^{-1}\Sigma R(z_1)\prod_{j=2}^ps_n(w_j)\right]\\
    &\qquad-\E\left[m_*c_*^3n^{-2}\Tr R(z_1)^2\prod_{j=2}^ps_n(w_j)\right]\\
    &\qquad-2\sum_{j=2}^p\E\left[m_*c_*^4n^{1/3}n^{-3}\Tr R^2(z_j)R(z_1)\prod_{\substack{2\leq l\leq p\\l\neq j}}s_n(w_l)\right]+\Oprec(n^{-5/6+C\tau}).
\end{align*}
Therefore, combining with the expression of $\mathbf{I}$ and rearranging shows
\begin{align*}
    \Oprec(n^{-5/6+C\tau})&=\mathbf{I}+\mathbf{II}\\
    &=\E\left[(\widetilde m_n(z_1)[z_1-z_0(\widetilde m_n(z_1))]-m_*c_*^3n^{-2}\Tr R(z_1)^2)\prod_{j=2}^ps_n(w_j)\right]\\
    &\qquad+2\sum_{j=2}^p\E\left[-m_*c_*^4n^{1/3}n^{-3}\Tr R^2(z_j)R(z_1)\prod_{\substack{2\leq l\leq p\\l\neq j}}s_n(w_l)\right].
\end{align*}
Since $|m_*-\widetilde m_n(z_1)|\prec n^{-1/3+\tau/2}$, $z_0(m_*)=E_*$, $z_0'(m_*)=0$, $z_0''(m_*)=2c_*^3$, and $|z_0'''(m)|\leq C$ in a sufficiently small $O(1)$-sized neighborhood of $m_*$ by \cite[Lemma~B.5]{fan2022tracy}, a Taylor expansion of $z_0$ gives
\[
    z_0(\widetilde m_n(z_1))=E_*+c_*^3(\widetilde m_n(z_1)-m_*)^2+\Oprec(n^{-1+C\tau}).
\]
Using $z_1=E_*+c_*n^{-2/3}w_1$ and $s_n(w_1)=c_*n^{1/3}(\widetilde m_n(z_1)-m_*)$, we deduce
\[
    \widetilde m_n(z_1)[z_1-z_0(\widetilde m_n(z_1))]=m_*c_*n^{-2/3}[w_1-s_n^2(w_1)]+\Oprec(n^{-1+C\tau}).
\]
We also have
\begin{align*}
     s_n'(w_1)&=\frac{d}{d w_1}c_*n^{1/3}(\widetilde m_n(E_*+c_*n^{-2/3}w_1)-m_*)=c_*^2n^{-1/3}\widetilde m_n'(z_1)\\
     &=c_*^2n^{2/3}n^{-2}\Tr R(z_1)^2+c_*^2(1-\gamma)n^{-1/3}z_1^{-2}=c_*^2n^{2/3}n^{-2}\Tr R(z_1)^2+\Oprec(n^{-1/3}).
\end{align*}
Finally, by the resolvent identity $R(z_1)-R(z_j)=(z_1 - z_j)R(z_1)R(z_j)$,
\begin{align*}
    &\frac{\partial }{\partial w_j}\frac{s_n(w_1)-s_n(w_j)}{w_1-w_j}=\frac{s_n(w_1)-s_n(w_j)}{(w_1-w_j)^2}-\frac{s_n'(w_j)}{w_1-w_j}\\
    &=\frac{c_*n^{1/3}n^{-1}(\Tr R(z_1)-\Tr R(z_j))-c_*(1-\gamma)n^{1/3}(1/z_1-1/z_j)}{(w_1-w_j)^2}\\
    &\hspace{1in}-\frac{c_*^2n^{2/3}n^{-2}\Tr R^2(z_j)+c_*^2(1-\gamma)n^{-1/3}z_j^{-2}}{w_1-w_j}\\
    &=\frac{c_*n^{1/3}n^{-1}(z_1-z_j)\Tr R(z_1)R(z_j)}{(w_1-w_j)^2}-\frac{c_*^2n^{2/3}n^{-2}\Tr R^2(z_j)}{w_1-w_j}-\frac{c_*^2(\gamma-1)n^{-1/3}}{z_1z_j(w_1-w_j)}+\frac{c_*^2(\gamma-1)n^{-1/3}}{z_j^2(w_1-w_j)}\\
    &=\frac{c_*n^{1/3}n^{-1}(z_1-z_j)\Tr R^2(z_j)}{(w_1-w_j)^2}+\frac{c_*n^{1/3}n^{-1}(z_1-z_j)^2\Tr R(z_1)R^2(z_j)}{(w_1-w_j)^2}-\frac{c_*^2n^{2/3}n^{-2}\Tr R^2(z_j)}{w_1-w_j}\\
    &\hspace{1in}+\frac{c_*^3(\gamma-1)n^{-1}}{z_1z_j^2}\\
    &=\frac{c_*n^{1/3}n^{-1}(z_1-z_j)^2\Tr
R(z_1)R^2(z_j)}{(w_1-w_j)^2}+\Oprec(n^{-1})\\
&=c_*^3n^{-2}\Tr R^2(z_j)R(z_1)+\Oprec(n^{-1}),
\end{align*}
where we used $z_1-z_j=c_*n^{-2/3}(w_1-w_j)$ so that $(z_1-z_j)^2/(w_1-w_j)^2=c_*^2n^{-4/3}$ and
\[
    \frac{c_*n^{1/3}n^{-1}(z_1-z_j)\Tr R^2(z_j)}{(w_1-w_j)^2}-\frac{c_*^2n^{2/3}n^{-2}\Tr R^2(z_j)}{w_1-w_j}=0.
\]
Rearranging these identities gives
\begin{align*}
    -m_*c_*n^{-2/3}&\left(\E\left[(s_n'(w_1)+(s_n(w_1))^2-w_1)\prod_{j=2}^ps_n(w_j)\right]\right.\\
    &\left.+2\sum_{j=2}^p\E\left[\partial_{w_j}\left(\frac{s_n(w_1)-s_n(w_j)}{w_1-w_j}\right)\prod_{\substack{2\leq l\leq p\\ l\neq j}}s_n(w_l)\right]\right)=\Oprec(n^{-5/6+C\tau}).
\end{align*}
Multiplying both sides by $-n^{2/3}/(m_*c_*)$ completes the proof.
\end{proof}

\section{Proof of Theorem \ref{thm:edge universality}}\label{sec:proof of main theorem}
In this section, we prove Theorem \ref{thm:edge universality}. We first establish the following tightness estimate. Its proof adapts the moment argument of \cite[Proposition~3.4, eq.\ (3.9), and Appendix~C.1]{bourgade2026loop} and the integer-grid argument in \cite[Lemma~C.2, proof of~(C.14)]{bourgade2026loop}.
\begin{lemma}\label{lem:tightness estimates}
Under Assumptions \ref{ass:A1} and \ref{ass:A2}, let $E_*$ be a $\delta$-regular edge for some constant $\delta>0$. Then
\[
    \lim_{M\rightarrow\infty}\limsup_{n,d\rightarrow\infty}\P[c_*^{-1}n^{2/3}(\lambda_1-E_*)>M]=0.
\]
\end{lemma}
\begin{proof}
We prove the result when $E_*$ is a right edge; the case of a left edge is
analogous. We first show how tightness follows from the moment estimate
\begin{equation}\label{eq:fourth moment bound}
    \E|\Im s_n(x+i)|^4\leq C/x^2,
\end{equation}
for any $1\leq x\leq n^\tau/2$. By Lemma \ref{lem:eigenvalue rigidity}(c), applied with $\eps <\tau/10$, we have
\[
    \P[c_*^{-1}n^{2/3}(\lambda_1-E_*)>n^{\tau/10}]\leq Cn^{-D}
\]
for any $D>0$ and a suitable constant $C>0$. For a fixed integer $M\geq 3$, define the event
\[
    \Omega_M:=\{\omega:M< c_*^{-1}n^{2/3}(\lambda_1-E_*)\leq n^{\tau/10}\}.
\]
Then
\[
    \P[c_*^{-1}n^{2/3}(\lambda_1-E_*)>M] \leq \P[c_*^{-1}n^{2/3}(\lambda_1-E_*)>n^{\tau/10}]+\P[\Omega_M]\leq Cn^{-D}+\P[\Omega_M].
\]
On $\Omega_M$, there is a possibly random integer $1\leq K \leq \lfloor n^{\tau/10}\rfloor+1$ such that $|K-c_*^{-1}n^{2/3}(\lambda_1-E_*)|\leq 1/2$. Consequently,
\[
    \Im s_n(K+i)\geq \frac{1}{(K-c_*^{-1}n^{2/3}(\lambda_1-E_*))^2+1}\geq \frac{4}{5}.
\]
A union bound, followed by Markov's inequality and (\ref{eq:fourth moment bound}), gives
\begin{align*}
    \P[\Omega_M]&\leq \P\left[\Im s_n(K+i)\geq\frac{4}{5}\right]\leq \sum_{k=M}^{\lfloor n^{\tau/10}\rfloor+1}\P\left[\Im s_n(k+i)\geq\frac{4}{5}\right]\\
    &\leq (5/4)^4\sum_{k=M}^{\lfloor n^{\tau/10}\rfloor+1}\E|\Im s_n(k+i)|^4\leq C\sum_{k=M}^{\lfloor n^{\tau/10}\rfloor+1}\frac{1}{k^2}\leq C\int_{M-1}^{\lfloor n^{\tau/10}\rfloor+1}\frac{1}{x^2}\;dx
    \leq \frac{C}{M-1}.
\end{align*}
Thus,
\[
    \lim_{M\rightarrow \infty}\limsup_{n,d\rightarrow\infty}\P[c_*^{-1}n^{2/3}(\lambda_1-E_*)>M]=0.
\]

It remains to prove (\ref{eq:fourth moment bound}). For
$\lambda\in\spec(\widetilde\Sigma)$, let
$\xi_\lambda:=c_*^{-1}n^{2/3}(\lambda-E_*)$, so that $s_n(w)=\sum_\lambda(\xi_\lambda-w)^{-1} + c_n$. For $u,v\in\C\setminus\R$, define
\[
    T(u,v)=\frac{\partial }{\partial v}\frac{s_n(u)-s_n(v)}{u-v}=\sum_{\lambda\in\spec(\widetilde\Sigma)}\frac{1}{(\xi_\lambda-u)(\xi_\lambda-v)^2},
\]
where the definition extends directly to $u=v$. Let $w=x+i$ for some $1\leq x\leq n^\tau/2$. Then, for large $n$, $|w|=|\bar w|\leq n^\tau$ and $|\Im w|=|\Im \bar w|=1\geq\tau$, so $w$ and $\bar w$ both satisfy the conditions of Lemma \ref{lem:loop equation verify}. Moreover,
\[
    \Im s_n(w)=\sum_{\lambda\in\spec(\widetilde\Sigma)}\frac{1}{(\xi_\lambda-x)^2+1}\geq 0,
\]
which gives the bounds
\[
    |s_n'(w)|\leq \Im s_n(w),\quad |T(w,w)|\leq \Im s_n(w),\quad |T(w,\bar w)|\leq \Im s_n(w).
\]
For any $a,b\in\N\cup\{0\}$, the identity $\overline{s_n(w)}=s_n(\bar w)$ and Lemma \ref{lem:loop equation verify} (applied with $p = 1+a+b$, $w_1 = \cdots =w_{a+1} = w$, and $w_{a+2} = \cdots = w_p = \bar w$) give, writing $s_n = s_n (w)$ and $s'_n = s'_n (w)$,
\begin{align*}
    &\E[(s_n^2-w)s_n^a\bar s_n^b]
    =-\E[s_n's_n^a\bar s_n^b]-2a\E[T(w,w)s_n^{a-1}\bar s_n^b]-2b\E[T(w,\bar w)s_n^a\bar s_n^{b-1}]+O(n^{-1/6+\eps+C\tau}).
\end{align*}
Expanding the fourth moment and applying this identity term by term yields
\begin{align*}
    \E|s_n^2-w|^4&=\E[(s_n^2-w)(s_n^2-w)(\bar s_n^2-\bar w)^2]\\
    &=\E[(s_n^2-w)(s_n^2-w)(\bar s_n^4-2\bar s_n^2\bar w+\bar w^2)]\\
    &=\E[(s_n^2-w)s_n^2\bar s_n^4]-2\bar w\E[(s_n^2-w)s_n^2\bar s_n^2]+\E[(s_n^2-w)s_n^2\bar w^2]- w\E[(s_n^2-w)\bar s_n^4]\\
    &\qquad+2|w|^2\E[(s_n^2-w)\bar s_n^2]-|w|^2\bar w\E[(s_n^2-w)]\\
    &=-\E[s_n'(s_n^2-w)(\bar s_n^2-\bar w)^2]-4\E[T(w,w)s_n(\bar s_n^2-\bar w)^2]\\
    &\qquad-8\E[T(w,\bar w)(s_n^2-w)(\bar s_n^2-\bar w)\bar s_n]
    +O((1+|w|^3)n^{-1/6+\eps+C\tau}).
\end{align*}
Thus,
\[
    \E|s_n^2-w|^4\leq \E[\Im s_n|s_n^2-w|^3]+12\E[\Im s_n|s_n^2-w|^2|s_n|]+Cn^{-1/6+\eps+C'\tau},
\]
where we used $|w|\leq n^\tau$. Young's inequality gives
\[
    \Im s_n|s_n^2-w|^3\leq \frac{27}{4}(\Im s_n)^4+\frac{1}{4}|s_n^2-w|^4,\quad  \Im s_n|s_n^2-w|^2|s_n|\leq 6(\Im s_n)^2|s_n|^2+\frac{1}{24}|s_n^2-w|^4,
\]
so applying this and rearranging shows
\[
    \E|s_n^2-w|^4\leq C\,\E[(\Im s_n)^4+(\Im s_n)^2|s_n|^2]+Cn^{-1/6+\eps+C'\tau}.
\]
To close this estimate, we use the identity
\[
    |s_n^2-x|^2-(\Im s_n)^2|s_n|^2=((\Re s_n)^2-x)^2+(\Im s_n)^2((\Re s_n)^2+2x)\geq 0,
\]
which implies $(\Im s_n)^2|s_n|^2\leq |s_n^2-x|^2$ and hence also $(\Im s_n)^4 \leq |s_n^2 - x|^2$. Combining this with $s_n^2-x=s_n^2-w+i$, we obtain
\begin{align*}
    \E|s_n^2-w|^4&\leq C\,\E|s_n^2-x|^2+Cn^{-1/6+\eps+C'\tau}
    \leq C[(\E|s_n^2-w|^4)^{1/2}+1]
\end{align*}
for sufficiently small $\eps,\tau>0$. Applying this bound separately in the cases $\E|s_n^2-w|^4\leq 1$ and $\E|s_n^2-w|^4>1$, this implies
\[
    \E|s_n^2-w|^4 \leq C'.
\]
Finally, observe that
\begin{align*}
    |s_n^2-x|^2&=(s_n^2-x)(\bar s_n^2-x)=|s_n|^4-x(s_n^2+\bar s_n^2)+x^2\\
    &=|s_n|^4-2x(\Re s_n)^2 +2x(\Im s_n)^2+x^2=(|s_n|^2-x)^2+4x(\Im s_n)^2\geq 4x(\Im s_n)^2,
\end{align*}
so
\[
    \E|\Im s_n|^4\leq \frac{1}{16x^2}\E|s_n^2-x|^4\leq \frac{C}{x^2}(1+\E|s_n^2-w|^4),
\]
which completes the proof of (\ref{eq:fourth moment bound}).
\end{proof}

We now combine this tightness estimate with the convergence supplied by the loop equation criterion to prove Theorem \ref{thm:edge universality}.
\begin{proof}[Proof of Theorem \ref{thm:edge universality}]
We again consider a right edge $E_*$; the case of a left edge is analogous. Fix $k\in\N$, $s_1,\ldots,s_k\in\R$, and $M>\max\{3,s_1,\ldots,s_k\}$. Let $\xi_j=c_*^{-1}n^{2/3}(\lambda_j-E_*)$ and $B_j:=(s_j,M]$ for $1 \leq j \leq k$. For a fixed $\eps>0$ and each $1\leq j\leq k$, choose continuous functions $h_{\eps,j}^-,h_{\eps,j}^+:\R\rightarrow[0,1]$ with compact support in $[s_j-1,M+1]$ such that
\[
    0\leq h_{\eps,j}^-\leq \1_{B_j}\leq h_{\eps,j}^+\leq 1,
\]
and, away from $\{s_j,M\}$, both $h_{\eps,j}^-,h_{\eps,j}^+$ converge to $\1_{B_j}$ as $\eps\rightarrow 0$. Define
\[
    Y_{n,\eps,j}^-:=\int h_{\eps,j}^-\;d\Theta_n,\quad Y_{n,\eps,j}^+:=\int h_{\eps,j}^+\;d\Theta_n,
\]
where $\Theta_n = \sum_{\lambda \in \spec (\widetilde \Sigma)} \delta_{\xi_{\lambda}}$ is defined as in Theorem \ref{thm:loop equation}. For the limiting process, with $\Theta_{{\rm Airy}_1} = \sum_{i \geq 1} \delta_{\cA_i}$, the counting measure of the ${\rm Airy}_1$ point process, define
\[
    Y_{\eps,j}^-:=\int h_{\eps,j}^-\;d\Theta_{\mathrm{Airy}_1},\quad Y_{\eps,j}^+:=\int h_{\eps,j}^+\;d\Theta_{\mathrm{Airy}_1}.
\]
By Lemma \ref{lem:loop equation verify} and Theorem \ref{thm:loop equation}, the vectors $(Y_{n,\eps,j}^-)_{j=1}^k$ and $(Y_{n,\eps,j}^+)_{j=1}^k$ converge in distribution to $(Y_{\eps,j}^-)_{j=1}^k$ and $(Y_{\eps,j}^+)_{j=1}^k$, respectively. To pass from these integrals to counting events, define
\[
    q_j(y):=\min\{1,\max\{0,j-y\}\}, \quad Q(y_1,\ldots,y_k):=\prod_{j=1}^kq_j(y_j).
\]
These functions are continuous and nonincreasing in each coordinate. For any integer $m\geq 0$,
\[
    q_j(m)=\1_{\{m\leq j-1\}}.
\]
Therefore,
\[
    Q(\Theta_n(B_1),\ldots,\Theta_n(B_k))=\1_{\{\Theta_n(B_j)\leq j-1,\forall 1\leq j\leq k\}}.
\]
For all $1\leq j\leq k$, we have $Y_{n,\eps,j}^-\leq \Theta_n(B_j)\leq Y_{n,\eps,j}^+$. The monotonicity of $q_j$ therefore gives
\[
    \E Q(Y_{n,\eps,1}^+,\ldots,Y_{n,\eps,k}^+)\leq\P[\Theta_n(B_1)\leq 0,\ldots,\Theta_n(B_k)\leq k-1]\leq \E Q(Y_{n,\eps,1}^-,\ldots,Y_{n,\eps,k}^-).
\]
Since $Q$ is bounded and continuous, convergence in distribution implies
\[
    \lim_{n\rightarrow\infty}\E Q(Y_{n,\eps,1}^-,\ldots,Y_{n,\eps,k}^-)=\E Q(Y_{\eps,1}^-,\ldots,Y_{\eps,k}^-),\quad \lim_{n\rightarrow\infty}\E Q(Y_{n,\eps,1}^+,\ldots,Y_{n,\eps,k}^+)=\E Q(Y_{\eps,1}^+,\ldots,Y_{\eps,k}^+).
\]
The ${\rm Airy}_1$ point process almost surely has no points at the endpoints $\{s_1,\ldots,s_k,M\}$. Thus, both $(Y_{\eps,j}^-)_{j=1}^k$ and $(Y_{\eps,j}^+)_{j=1}^k$ converge almost surely to $(\Theta_{\mathrm{Airy}_1}(B_j))_{j=1}^k$ as $\eps\rightarrow 0$. Since $0\leq Q\leq 1$, the dominated convergence theorem gives
\[
    \lim_{\eps\rightarrow 0}\E Q(Y_{\eps,1}^-,\ldots,Y_{\eps,k}^-)=\P[\Theta_{\mathrm{Airy}_1}(B_1)\leq 0,\ldots,\Theta_{\mathrm{Airy}_1}(B_k)\leq k-1]=\lim_{\eps\rightarrow 0}\E Q(Y_{\eps,1}^+,\ldots,Y_{\eps,k}^+).
\]
Combining these limits with the preceding bounds yields
\[
    \lim_{n\rightarrow\infty}\P[\Theta_n(B_1)\leq 0,\ldots,\Theta_n(B_k)\leq k-1]=\P[\Theta_{\mathrm{Airy}_1}(B_1)\leq 0,\ldots,\Theta_{\mathrm{Airy}_1}(B_k)\leq k-1].
\]
It remains to relate these counting events to the ordered eigenvalues. For a decreasing list of real numbers $\xi_1\geq \xi_2\geq\cdots$, we have
\[
    \xi_j\leq s_j \iff |\{i:\xi_i>s_j\}|\leq j-1.
\]
Applying this observation to the limiting process and letting the upper endpoint tend to infinity gives
\[
    \lim_{M\rightarrow\infty}\P[\Theta_{\mathrm{Airy}_1}(B_1)\leq 0,\ldots,\Theta_{\mathrm{Airy}_1}(B_k)\leq k-1]=\P(\cA_1\leq s_1,\ldots,\cA_k\leq s_k).
\]
For the finite-$n$ process, note that for $n$ large, the only points of $\Theta_n$ in $[\min_j s_j - 1, M+1]$ are the rescaled eigenvalues $\xi_1,\xi_2, \ldots$ near $E_*$, since every other eigenvalue $\lambda$ of $\widetilde \Sigma$ satisfies $|\lambda - E_* | \geq c$. Thus, on the event $\xi_1\leq M$, all rescaled eigenvalues near $E_*$ exceeding $s_j$ lie in $B_j$, and $\Theta_n (B_j) = |\{ i : \xi_i >s_j\}|$. Hence,
\begin{align*}
    \{\omega:\xi_1\leq s_1,\ldots,\xi_k\leq s_k\}&=\{\omega:\xi_1\leq s_1,\ldots,\xi_k\leq s_k\}\cap\{\omega:\xi_1\leq M\}\\
    &=\{\omega:\Theta_n(B_1)\leq 0,\ldots,\Theta_n(B_k)\leq k-1\}\cap\{\omega:\xi_1\leq M\},
\end{align*}
where we also used $s_1\leq M$. Consequently,
\[
    0\leq \P[\Theta_n(B_1)\leq 0,\ldots,\Theta_n(B_k)\leq k-1]-\P[\xi_1\leq s_1,\ldots,\xi_k\leq s_k]\leq\P[\xi_1>M].
\]
Combining this bound with Lemma \ref{lem:tightness estimates} gives
\begin{align*}
    &\lim_{n\rightarrow\infty}\P[\xi_1\leq s_1,\ldots,\xi_k\leq s_k]=\lim_{M\rightarrow\infty}\lim_{n\rightarrow\infty}\P[\Theta_n(B_1)\leq 0,\ldots,\Theta_n(B_k)\leq k-1]\\
    &=\lim_{M\rightarrow\infty}\P[\Theta_{\mathrm{Airy}_1}(B_1)\leq 0,\ldots,\Theta_{\mathrm{Airy}_1}(B_k)\leq k-1]=\P[\cA_1\leq s_1,\ldots,\cA_k\leq s_k].
\end{align*}
This completes the proof of the first statement. The second statement follows from applying this with $k=1$, noting that $\P[\cA_1 \leq s]=F_1(s)$ where $F_1(\cdot)$ is the GOE Tracy-Widom distribution.
\end{proof}

\section{Proof of Lemma \ref{lem:covariance alignment}}\label{sec:proof of QUE}
In this section we prove Lemma \ref{lem:covariance alignment}. We begin by proving a quantitative version of the holomorphic implicit function theorem.
\begin{lemma}\label{lem:implicit function}
For $r_1,r_2,c_0,C_0>0$ and $w_0\in\C$, let $B_{r_1}(0)$ and $B_{r_2}(w_0)$ be open disks in $\C$ centered at $0$ and $w_0$, respectively. Suppose $F:B_{r_1}(0)\times B_{r_2}(w_0)\rightarrow\C$ is holomorphic in each of its coordinates, and suppose that, for all $(s,w)\in B_{r_1}(0)\times B_{r_2}(w_0)$,
\[
    |F(s,w)|\leq C_0,\quad F(0,w_0)=0,\quad |\partial_w F(0,w_0)|\geq c_0.
\]
Then there exist constants $\eps_0:=\eps_0(r_1,r_2,c_0,C_0) >0$, $C_1:=C_1(r_1,r_2,c_0,C_0)>0$ and a unique holomorphic function $\phi:B_{\eps_0}(0)\rightarrow\C$ such that, for all $|s|,|s'|<\eps_0$,
\[
    \phi(0)=w_0,\quad F(s,\phi(s))=0,\quad |\phi(s)-\phi(s')|\leq C_1|s-s'|.
\]
Moreover, if $w_0\in\R$ and $F(s,w)\in\R$ whenever $s,w\in\R$, then we also have $\phi(s)\in\R$ for all $s\in (-\eps_0,\eps_0)$.
\end{lemma}
\begin{proof}
Let $\Gamma_1,\Gamma_2$ be the positively oriented circles with radii $r_1/2,r_2/2$ centered at $0$ and $w_0$, respectively. For any $(s,w)\in \bar B_{r_1/4}(0)\times \bar B_{r_2/4}(w_0)$, the Cauchy integral formula gives
\[
    |\partial_s F(s,w)|\leq \frac{1}{2\pi}\left|\oint_{\Gamma_1}\frac{F(s',w)}{(s'-s)^2}\;ds'\right|\leq C_0(r_1/2)(4/r_1)^2=8C_0/r_1,
\]
and similarly $|\partial_w^2 F(s,w)|\leq 64C_0/r_2^2$ and
$|\partial_s\partial_w F(s,w)|\leq 64C_0/(r_1r_2)$. Let
$\alpha=1/\partial_w F(0,w_0)$ and, for such $(s,w)$, define $T_s(w)=w-\alpha F(s,w)$. Applying Taylor expansion in $w$ and $s$, with $F(0,w_0)=0$ and $\partial_w F(0,w_0)=1/\alpha$, gives
\begin{align*}
    &T_s(w)-w_0\\
    &=w-w_0-\alpha F(s,w_0)
    -\alpha (w-w_0)\partial_w F(s,w_0)
    -\alpha (w-w_0)^2\int_0^1 (1-u)\partial_w^2 F(s,w_0+u(w-w_0))\;du\\
    &=
    -\alpha s\int_0^1\partial_sF(us,w_0)\;du-\alpha s(w-w_0)\int_0^1\partial_s\partial_wF(us,w_0)\;du\\
    &\hspace{1in}-\alpha (w-w_0)^2\int_0^1(1-u)\partial_w^2F(s,w_0+u(w-w_0))\;du.
\end{align*}
The derivative bounds therefore imply
\[
    |T_s(w)-w_0|\leq (C_0/c_0)(8/r_1+64/(r_1r_2)+32/r_2^2)\max\{|s|,|s||w-w_0|,|w-w_0|^2\}.
\]
For sufficiently small constants $\eps_0,r_2'>0$, and for all $|s|<\eps_0$ and all $w\in\bar B_{r_2'}(w_0)$, it then follows that
$|T_s(w)-w_0|<r_2'$, so
$T_s$ maps $\bar B_{r_2'}(w_0)$ into its interior. Moreover, since $\alpha \partial_wF(0,w_0)=1$,
\begin{align*}
    \partial_w T_s(w)&=-\alpha (\partial_wF(s,w)-\partial_wF(0,w_0))\\
    &=-\alpha s\int_0^1\partial_s\partial_wF(us,w)\;du-\alpha (w-w_0)\int_0^1\partial_w^2F(0,w_0+u(w-w_0))\;du.
\end{align*}
Thus, for sufficiently small $\eps_0,r_2'>0$ and
any $|s|<\eps_0$ and $w\in\bar B_{r_2'}(w_0)$, we have
\begin{equation}\label{eq:Tscontractive}
    |\partial_w T_s(w)|\leq (C_0/c_0)(64/(r_1r_2)+64/r_2^2)\max\{ |s|,|w-w_0|\}\leq 1/2.
\end{equation}
Thus $T_s$ is a contraction on $\bar B_{r_2'}(w_0)$, so the Banach fixed point theorem gives a unique fixed point $\phi(s)\in\bar B_{r_2'}(w_0)$ satisfying
\[
    T_s(\phi(s))=\phi(s)-\alpha F(s,\phi(s))=\phi(s)\implies F(s,\phi(s))=0.
\]
This fixed point is also the limit of the iteration
\[
    \phi_0(s)=w_0,\quad \phi_{k+1}(s)=T_s(\phi_k(s)),\quad \phi(s)=\lim_{k\rightarrow\infty}\phi_k(s).
\]
This iteration shows that, if $w_0\in\R$ and $F(s,w)\in\R$ whenever $s,w\in\R$, then also $\phi(s)\in\R$ for all $s\in (-\eps_0,\eps_0)$. Furthermore, each function $\phi_k(s)$ is holomorphic over $|s|<\eps_0$, and the contractivity \eqref{eq:Tscontractive} of $T_s$ implies that the convergence $\phi_k(s) \to \phi(s)$ is uniform over $|s|<\eps_0$, so $\phi(s)$ is also holomorphic.

To prove uniqueness, note that if $\psi(s)$ is any other holomorphic function over $|s|<\eps_0$ satisfying $\psi(0)=w_0$ and $F(s,\psi(s))=0$,
then $|\psi(s)-w_0| \leq r_2'$ for all sufficiently small $|s|$, and hence $\psi(s)=\phi(s)$ for all such $s$ by uniqueness of the preceding fixed point. Then $\psi(s)=\phi(s)$ for all $|s|<\eps_0$ by the identity theorem. Finally, since $\phi(s)$ and $\phi(s')$ are the fixed points of $T_s$ and $T_{s'}$, respectively, the preceding bounds give
\begin{align*}
    |\phi(s)-\phi(s')|&=|T_s(\phi(s))-T_{s'}(\phi(s'))|\\
    &\leq |T_s(\phi(s))-T_s(\phi(s'))|+|T_{s}(\phi(s'))-T_{s'}(\phi(s'))|\\
    &\leq \frac{1}{2}|\phi(s)-\phi(s')|+|\alpha||F(s,\phi(s'))-F(s',\phi(s'))|
    \leq \frac{1}{2}|\phi(s)-\phi(s')|+C|s-s'|,
\end{align*}
and rearranging shows the Lipschitz continuity of $\phi(s)$.
\end{proof}

Let $G\in\R^{d\times d}$ be any deterministic symmetric matrix. For $s \in \R$ with $|s|\leq 1/(2\|G\|_\op)$, define
\[
    \Sigma_s=(I-sG)^{-1/2}\Sigma(I-sG)^{-1/2},\quad z_s(m)=-\frac{1}{m}+\frac{1}{n}\Tr\Sigma_s(I+m\Sigma_s)^{-1}.
\]
Let $\mu_s$ and $\tilde\mu_s$ be the deformed Marchenko-Pastur law and its companion measure defined by the covariance $\Sigma_s$, and let $\widetilde m_s(z)$ be the Stieltjes transform of $\tilde \mu_s$. Note that if $\Sigma$ satisfies Assumption \ref{ass:A1}, then so does $\Sigma_s$ (with modified constants), and the support and edges of the spectrum of $\tilde \mu_s$ are characterized by this function $z_s(m)$ as described in Section \ref{sec:model}. 

We continue to write $m_*,E_*$ for the regular edge corresponding to $\Sigma$ with $s=0$. The following lemma provides a continuous extension of $m_*,E_*$ to small $|s|$.

\begin{lemma}\label{lem:edge continuation}
Under the assumptions of Lemma \ref{lem:covariance alignment}, there exist constants $\delta',\eps_0,c,C>0$ depending only on $\delta$, and a continuous function $m_*:(-\eps_0,\eps_0) \to \R$ such that
for all $|s|<\eps_0$,
\[m_*(0)=m_*,\quad
    z_s'(m_*(s))=0,\quad
    |m_*(s)|\geq c,\quad |m_*(s)-m_*|\leq C|s|.
\]
Moreover, $E_*(s)=z_s(m_*(s))$ is a $\delta'$-regular edge of $\tilde\mu_s$ satisfying
\[
    E_*(0)=E_*,\quad |E_*(s)-E_*|\leq C|s|,\quad \left|E_*(s)-E_*-\frac{s}{n}\Tr G\Sigma(I+m_*\Sigma)^{-2}\right| \leq Cs^2,
\]
which is a left (resp.~right) edge of $\tilde \mu_s$ if $E_*$ is a left (resp.\ right) edge of $\tilde \mu_0$.
\end{lemma}
\begin{proof}
Note that $z_s(m)$ admits the equivalent form
\[z_s(m)=-\frac{1}{m}+\frac{1}{n}\Tr
\Sigma(I-sG+m\Sigma)^{-1},\]
and define the function
\[
    F(s,m)=z_s'(m)=\frac{1}{m^2}-\frac{1}{n}\Tr\Sigma(I-sG+m\Sigma)^{-1}\Sigma(I-sG+m\Sigma)^{-1}.
\]
We first extend $F$ to a small neighborhood of $(0,m_*) \in \C\times \C$. Since $E_*$ is $\delta$-regular, it follows from Lemma \ref{lem:properties of m} that, for some constants $C,c>0$ depending only on $\delta$, and for all $\alpha \in [d]$,
\[
    C>|m_*|>c,\quad F(0,m_*)=z'_0(m_*)=0,\quad  |\partial_m F(0,m_*)|=|z_0''(m_*)|>c,\quad |1+\sigma_\alpha m_*|>c.
\]
Thus, for some constants $C,r_1,r_2>0$ depending only on $\delta$, the function $F(s,m)$ is holomorphic in each coordinate on $B_{r_1}(0)\times B_{r_2}(m_*)$ and satisfies $|F(s,m)|\leq C$. By Lemma \ref{lem:implicit function}, there then exist constants $\eps_0,C>0$ (depending only on $\delta$) and a holomorphic function $m_*:B_{\eps_0}(0) \to \C$ such that for all $s,s' \in B_{\eps_0}(0)$,
\[
    m_*(0)=m_*,\quad F(s,m_*(s))=z_s'(m_*(s))=0,\quad |m_*(s)-m_*(s')|\leq C|s-s'|.
\]
In particular, $m_*(s)$ is real for real $s \in (-\eps_0,\eps_0)$.

Letting $\{\sigma_\alpha(s)\}_{\alpha=1}^d$ be the ordered eigenvalues of $\Sigma_s$, note that $|\sigma_\alpha(s)-\sigma_\alpha| \leq \|\Sigma_s-\Sigma\|_\op \leq C|s|$.
Then, reducing $\eps_0$ as necessary, the above Lipschitz bound on $m_*(s)$ and $\delta$-regularity of $E_*$ imply
\[C'>|m_*(s)|>c',
\qquad |\sigma_\alpha(s)^{-1}+m_*(s)|
>\delta'\]
for all $s \in (-\eps_0,\eps_0)$, all $\alpha \in [d]$ where $\sigma_\alpha(s) \neq 0$, and some $C',c',\delta'>0$ depending only on $\delta$.
(The latter bound holds by
$|\sigma_\alpha(s)^{-1}+m_*(s)| \geq |\sigma_\alpha^{-1}+m_*|
-|m_*(s)-m_*|-|\sigma_\alpha(s)^{-1}-\sigma_\alpha^{-1}|>\delta'$
if $\sigma_\alpha(s)>1/(2C')$, and by
$|\sigma_\alpha(s)^{-1}+m_*(s)|
\geq |\sigma_\alpha(s)^{-1}|-|m_*(s)|
\geq |\sigma_\alpha(s)^{-1}|-C'
>\delta'$ if $\sigma_\alpha(s) \in (0,1/(2C'))$.)
Next, setting $E_*(s):=z_s(m_*(s))$, we obtain, by the identity $A^{-1}-B^{-1}=A^{-1}(B-A)B^{-1}$
\begin{align*}
    E_*(s)&=z_0(m_*)+z_s(m_*(s))-z_0(m_*)\\
    &=E_*+\frac{m_*(s)-m_*}{m_*(s)m_*}+\frac{1}{n}\Tr\Sigma(I-sG+m_*(s)\Sigma)^{-1}(sG+(m_*-m_*(s))\Sigma)(I+m_*\Sigma)^{-1}\\
    &=E_*+\frac{m_*(s)-m_*}{m_*^2}+\frac{1}{n}\Tr(sG+(m_*-m_*(s))\Sigma)\Sigma(I+m_*\Sigma)^{-2}+O(s^2)\\
    &=E_*+(m_*(s)-m_*)\underbrace{\left(\frac{1}{m_*^2}-\frac{1}{n}\Tr\Sigma^2(I+m_*\Sigma)^{-2}\right)}_{z_0'(m_*)}+\frac{s}{n}\Tr G\Sigma(I+m_*\Sigma)^{-2}+O(s^2)\\
    &=E_*+\frac{s}{n}\Tr G\Sigma(I+m_*\Sigma)^{-2}+O(s^2),
\end{align*}
where the last line uses $z'_0(m_*)=0$. In particular, $|E_*(s)-E_*|\leq C|s|$ and $E_*(s)>\delta'$. A similar argument shows that $z_s''(m_*(s))$ has the same sign as $z''_0(m_*)$ and
$|z''_s(m_*(s))|\geq c$, so $E_*(s)$ is the same edge type (left or right) as $E_*$, and \cite[Propositions~2.1(b) and~2.6(a)]{fan2022tracy} implies $(E_*(s)-\delta',E_*(s)+\delta')$ contains no other edges of $\tilde\mu_s$. Thus, $E_*(s)$ is a $\delta'$-regular edge of $\tilde\mu_s$.
\end{proof}

We now conclude the proof of Lemma \ref{lem:covariance alignment}.

\begin{proof}[Proof of Lemma \ref{lem:covariance alignment}]
Let $\eps_0$ be as in Lemma \ref{lem:edge continuation} reduced if necessary  so that $\eps_0<1/(2\|G\|_\op)$. For all $s \in (-\eps_0,\eps_0)$, define $X_s=(I-sG)^{-1/2}X$ and $\widehat\Sigma_s=n^{-1}X_sX_s^*$,
and let $E_*(s)$ be the $\delta'$-regular edge continuation given by Lemma \ref{lem:edge continuation}.
Then $X_s$ satisfies Assumptions \ref{ass:A1} and \ref{ass:A2} with covariance $\Sigma_s$ (with modified constants).

Let $\u_i$ be a unit eigenvector of $\widehat\Sigma$ corresponding to the $i$th eigenvalue $\lambda_i$ near $E_*$ and let $\v_i=(I-sG)^{1/2}\u_i/\|(I-sG)^{1/2}\u_i\|_2$. Then we have
\[
    \v_i^*\widehat\Sigma_s\v_i=\frac{\u_i^*\widehat\Sigma\u_i}{1-s\u_i^*G\u_i}=\frac{\lambda_i}{1-s\u_i^*G\u_i}=\lambda_i+\lambda_is\u_i^*G\u_i+O(s^2).
\]
On the other hand, for any $1\leq i\leq n^{1-\eps}$, Lemma \ref{lem:eigenvalue rigidity} gives
\[
    |\lambda_i-E_*|\leq |\lambda_i-\theta(i)|+|E_*-\theta(i)|\prec (i/n)^{2/3}=:\Delta_i,
\]
where we used $|E_*-\theta(i)|^{3/2}\asymp i/n$. Also, by Lemma \ref{lem:eigenvalue rigidity}, for any $D>0$, with probability at least $1-Cn^{-D}$, we have $\|\widehat\Sigma\|_\op\leq C'$. So we can write
\[
    \v_i^*\widehat\Sigma_s\v_i=E_*+sE_*\u_i^*G\u_i+\Oprec(\Delta_i+s^2).
\]

Suppose $E_*$ is a right edge. The conclusion will then follow from the bound
\begin{equation}\label{eq:upper bound on K_s}
    \v_i^*\widehat\Sigma_s\v_i \leq \lambda_1(s)+\Oprec(s^2),
\end{equation}
where $\lambda_1(s)$ is the largest eigenvalue of $\widehat\Sigma_s$ near $E_*(s)$.
Indeed, combining the above two bounds with $|\lambda_1(s)-E_*(s)| \prec n^{-2/3} \prec \Delta_i$ and the approximation of $E_*(s)$ in
Lemma \ref{lem:edge continuation} gives
\begin{align*}
E_*+sE_*\u_i^*G\u_i
\leq E_*+sn^{-1}\Tr G\Sigma(I+m_*\Sigma)^{-2}+\Oprec(\Delta_i+s^2).
\end{align*}
Applying this with $s > 0$ shows
\begin{align*}
\u_i^*G\u_i \leq E_*^{-1}n^{-1}\Tr G\Sigma(I+m_*\Sigma)^{-2}
+\Oprec(\Delta_i/|s|+|s|),
\end{align*}
while applying this with $s < 0$ shows
\begin{align*}
\u_i^*G\u_i \geq E_*^{-1}n^{-1}\Tr G\Sigma(I+m_*\Sigma)^{-2}
-\Oprec(\Delta_i/|s|+|s|),
\end{align*}
and the lemma follows from taking $|s|=\sqrt{\Delta_i}$.

It remains to prove (\ref{eq:upper bound on K_s}). By Lemma \ref{lem:edge continuation}, we have $|E_*-E_*(s)|\leq C|s|$. Thus, Lemma \ref{lem:eigenvalue rigidity}, together with a covering-net argument, shows that, for any $D>0$, with probability at least $1-Cn^{-D}$, no eigenvalues of $\widehat\Sigma_s$ lie in $[E_*+\delta'/4,E_*+\delta']$ or $[\delta'^{-1},\infty)$ for all $|s|<c_0\delta'$ with $c_0$ sufficiently small. On this event, every $\lambda(s)\in\spec(\widehat\Sigma_s)$ with $\lambda(s)>\lambda_1(s)$ must satisfy $\lambda(s)>E_*+\delta'$, while
$\lambda_i<E_*+\delta'/4$ for each $1\leq i\leq n^{1-\eps}$ and ordered eigenvalue $\lambda_i \in \spec(\widehat\Sigma)$ near $E_*$. Thus if $\lambda(s)>\lambda_1(s)$, then for each $1\leq i\leq n^{1-\eps}$, we must have 
\[
    (3\delta'/4)^2(\lambda(s)-\lambda_1(s))\leq (3\delta'/4)^2(|\lambda(s)|+|\lambda_1(s)|) \leq (3\delta'/4)^2(2\delta'^{-1})\leq 2\delta'^{-1}(\lambda(s)-\lambda_i)^2.
\]
If $\lambda(s)<\lambda_1(s)$, then we have $\lambda(s)-\lambda_1(s)<0$. So in either case, we have for some constant $c>0$, for all $\lambda(s)\in\spec(\widehat\Sigma_s)$ and all $1\leq i\leq n^{1-\eps}$,
\[
    c(\lambda(s)-\lambda_1(s))\leq (\lambda(s)-\lambda_i)^2.
\]
Summing this over the spectral decomposition of $\widehat\Sigma_s$ shows, on this event of probability $1-Cn^{-D}$,
\[c\v_i^*(\widehat\Sigma_s-\lambda_1(s)I)\v_i\leq\|(\widehat\Sigma_s-\lambda_i)\v_i\|_2^2.\]
We note that
\begin{align*}
    \|(\widehat\Sigma_s-\lambda_i)\v_i\|_2^2&= \frac{\lambda_i^2\|(I-sG)^{-1/2}\u_i-(I-sG)^{1/2}\u_i\|_2^2}{\|(I-sG)^{1/2}\u_i\|_2^2}\\
    &=\frac{\lambda_i^2\|((I-sG)^{-1}-I)(I-sG)^{1/2}\u_i\|_2^2}{\|(I-sG)^{1/2}\u_i\|_2^2}
    \leq \lambda_i^2 \|(I-sG)^{-1}-I\|_\op^2\prec s^2,
\end{align*}
which shows (\ref{eq:upper bound on K_s}) and completes the proof when $E_*$ is a right edge. The argument for a left edge is analogous and is omitted for brevity.
\end{proof}

\section{Proof of Lemma \ref{lem:approximate integration by part}}\label{sec:proof of integration by part}
In this section we prove Lemma \ref{lem:approximate integration by part}. We use the following convention for matrix minors.
\begin{defi}[Minor]
For $i\in[n]$, we write $X^{(i)}\in\R^{d\times n}$ for the matrix formed by setting the $i$th column of $X$ to $0$; that is,
\[
    X^{(i)}\e_j=\begin{cases}
        \x_{j} & \text{ if $j\neq i$}\\
        0 & \text{otherwise}.
    \end{cases}
\]
We also define
\[
    \widehat\Sigma^{(i)}:=n^{-1}X^{(i)}X^{(i)*},\quad R^{(i)}(z):=(\widehat\Sigma^{(i)}-zI)^{-1},\quad \widetilde m_n^{(i)}(z):=n^{-1}\Tr R^{(i)}(z)+(1-\gamma)(-1/z)
\]
and omit the argument $z \in \C^+$ when it is clear from context.
\end{defi}

The corresponding resolvents satisfy the Sherman--Morrison identity.
\begin{lemma}[Sherman--Morrison]\label{lem:sherman-morrison}
For any $z\in\C^+$ and any $i\in[n]$,
\[
    R=R^{(i)}-\frac{n^{-1}R^{(i)}\x_i\x_i^*R^{(i)}}{1+n^{-1}\x_i^*R^{(i)}\x_i},\qquad R\x_i=\frac{R^{(i)}\x_i}{1+n^{-1}\x_i^*R^{(i)}\x_i}.
\]
\end{lemma}

We next record some local law estimates on minors that we need to establish Lemma \ref{lem:approximate integration by part}.
\begin{lemma}\label{lem:local law estimates}
Under Assumptions \ref{ass:A1} and \ref{ass:A2}, let $E_*$ be a $\delta$-regular edge for some constant $\delta>0$. Then, uniformly over all $i\in[n]$ and $z\in\bD$, we have
\[
    |\widetilde m_n-\widetilde m_n^{(i)}|\prec n^{-2/3+\tau/2},\quad n^{-1}\|R^{(i)}\|_F\prec n^{-1/3+\tau/4},\quad n^{-1}\|R^{(i)}\|_1\prec 1,
\]
\[\|(I+\widetilde m_n^{(i)}\Sigma)^{-1}\|_\op\prec 1,\quad
    \quad |1+n^{-1}\x_i^* R^{(i)}\x_i|^{-1}\prec 1,
\]
\[|1+n^{-1}\Tr\Sigma R^{(i)}|^{-1} \prec 1, \qquad |(1+n^{-1}\Tr\Sigma R^{(i)})^{-1}+z\widetilde m_0|\prec
n^{-1/3+\tau/4}.\]
\end{lemma}
\begin{proof}
All bounds in the first two lines follow from \cite[Lemma~4.2]{fan2026anisotropic}, noting that
Theorem \ref{thm:local law} and Lemma \ref{lem:properties of m} imply $\1_\Xi \prec 1$ and $\Psi_\Theta \prec \Psi \prec n^{-1/3+\tau/4}$ for the event $\Xi$ and the control parameters $\Psi_\Theta,\Psi$ defined therein. The first bound of the last line follows from $|1+n^{-1}\x_i^* R^{(i)}\x_i|^{-1}\prec 1$ and $|n^{-1}\x_i^* R^{(i)}\x_i-n^{-1}\Tr \Sigma R^{(i)}| \prec n^{-1/3+\tau/4}$ by
Assumption \ref{ass:A2}, while the last bound follows from this, Theorem \ref{thm:local law}, and the identity (see, e.g., \cite[Proof of Lemma 4.3]{fan2026anisotropic})
\[\widetilde m_n={-}\frac{1}{nz}\sum_{i=1}^n \frac{1}{1+n^{-1}\x_i^*R^{(i)}\x_i}.\]
\end{proof}

At a high level, the proof of Lemma \ref{lem:approximate integration by part} beyond the setting of Gaussian $\x_i$ will rely on an estimate for quantities of the form
\[
    n^{-k-1}|\E\<\kappa_4(\x_i),R\otimes R^k\>|,
\]
where $\kappa_4(\x_i)\in(\R^d)^{\otimes 4}$ is the fourth cumulant tensor having entries
\begin{align*}
    \kappa_4(\x_i)[\alpha_1,\alpha_2,\alpha_3,\alpha_4]&=\E[\x_i[\alpha_1]\x_i[\alpha_2]\x_i[\alpha_3]\x_i[\alpha_4]]\\
    &\qquad-\Sigma[\alpha_1,\alpha_2]\Sigma[\alpha_3,\alpha_4]-\Sigma[\alpha_1,\alpha_3]\Sigma[\alpha_2,\alpha_4]-\Sigma[\alpha_1,\alpha_4]\Sigma[\alpha_2,\alpha_3].
\end{align*}
(In the Gaussian case $\x_i \sim \cN(0,\Sigma)$, we have simply $\kappa_4(\x_i)=0$.)
We begin by establishing bounds on this fourth cumulant tensor.
\begin{lemma}\label{lem:2-to-2 norm}
Suppose Assumptions \ref{ass:A1} and \ref{ass:A2} hold. 
Then, for any $\eps>0$, there is a constant $C_\eps >0$ such that for all $i\in[n]$ and all matrices $A,B\in\C^{d\times d}$,
\begin{equation}\label{eq:2-to2 norm}
    |\<\kappa_4(\x_i),A\otimes B\>|\leq C_\eps n^\eps \|A\|_F\|B\|_F, 
\end{equation}
where $\<\cdot,\cdot\>$ is the non-conjugate scalar product on $(\C^d)^{\otimes 4}$. Moreover, for all $i,j\in[n]$ and $A,B,C,D\in\C^{d\times d}$,
\begin{align*}
    &\left|\sum_{\substack{\alpha_1,\ldots,\alpha_4\\\beta_1,\ldots,\beta_4}}\kappa_4(\x_i)[\alpha_1,\ldots,\alpha_4]A[\alpha_1,\beta_1]B[\alpha_2,\beta_2]C[\alpha_3,\beta_3]D[\alpha_4,\beta_4]\kappa_4(\x_j)[\beta_1,\ldots,\beta_4]\right|\\
    &\qquad\leq C_\eps n^\eps \|A\|_\op(\Tr|B|^{3/2})^{2/3}(\Tr|C|^{3/2})^{2/3}(\Tr|D|^{3/2})^{2/3}
\end{align*}
where $|\cdot|$ is the operator absolute value.
\end{lemma}
\begin{proof}
Fix $i\in[n]$ and write $\x$ for $\x_i$. We have
\begin{align*}
    \<\kappa_4(\x),A\otimes B\>&=\E[(\x^*A\x)(\x^*B\x)]-(\Tr\Sigma A)(\Tr\Sigma B)-\Tr\Sigma A\Sigma B-\Tr\Sigma A\Sigma B^\top\\
    &=\E[(\x^*A\x-\Tr\Sigma A)(\x^*B\x-\Tr\Sigma B)]-\Tr\Sigma A\Sigma B-\Tr\Sigma A\Sigma B^\top.
\end{align*}
By Assumption \ref{ass:A2} and the Cauchy--Schwarz inequality,
\[
    |\<\kappa_4(\x),A\otimes B\>|\prec \|A\|_F\|B\|_F+2\|\Sigma A\|_F\|\Sigma
B\|_F\prec \|A\|_F\|B\|_F,
\]
where the last step uses $\|\Sigma A\|_F\leq \|\Sigma\|_\op\|A\|_F$ and
Assumption \ref{ass:A1}. For the second claim, split the matrices into their
operator real and imaginary parts,
\[
    \Re A=\frac{A+A^*}{2},\quad \Im A=\frac{A-A^*}{2i}.
\]
Then it suffices to consider the case where $A,B,C,D$ are Hermitian. Let
\[
    B=\sum_\alpha b_\alpha\u_\alpha\u_\alpha^*,\quad C=\sum_\beta c_\beta\v_\beta\v_\beta^*,\quad D=\sum_\gamma d_\gamma\w_\gamma\w_\gamma^*,
\]
be the eigendecompositions of $B,C, D$. For any $\alpha,\beta,\gamma\in[d]$, define
\[
    \y_{\alpha,\beta,\gamma}:=(\kappa_4(\u_\alpha^*\x_i,\v_\beta^*\x_i,\w_\gamma^*\x_i,\e_s^*\x_i))_{s=1}^d,\quad \z_{\alpha,\beta,\gamma}:=(\kappa_4(\u_\alpha^*\x_j,\v_\beta^*\x_j,\w_\gamma^*\x_j,\e_s^*\x_j))_{s=1}^d
\]
where $\kappa_4(\cdot)$ here is the scalar mixed fourth cumulant. We can then write
\begin{align*}
    &\sum_{\substack{\alpha_1,\ldots,\alpha_4\\\beta_1,\ldots,\beta_4}}\kappa_4(\x_i)[\alpha_1,\ldots,\alpha_4]A[\alpha_1,\beta_1]B[\alpha_2,\beta_2]C[\alpha_3,\beta_3]D[\alpha_4,\beta_4]\kappa_4(\x_j)[\beta_1,\ldots,\beta_4]\\
    &=\underbrace{\sum_{\alpha,\beta,\gamma=1}^db_\alpha c_\beta d_\gamma \y_{\alpha,\beta,\gamma}^*A\z_{\alpha,\beta,\gamma}}_{\mathbf{I}}.
\end{align*}
By H\"older's inequality,
\begin{align*}
    &|\mathbf{I}|\leq\sum_{\alpha,\beta,\gamma=1}^d(|b_\alpha|^{3/2} |c_\beta|^{3/2} |\y_{\alpha,\beta,\gamma}^*A\z_{\alpha,\beta,\gamma}|)^{1/3}(|b_\alpha|^{3/2} |d_\gamma|^{3/2} |\y_{\alpha,\beta,\gamma}^*A\z_{\alpha,\beta,\gamma}|)^{1/3}(|c_\beta|^{3/2} |d_\gamma|^{3/2} |\y_{\alpha,\beta,\gamma}^*A\z_{\alpha,\beta,\gamma}|)^{1/3}\\
    &\leq \left(\sum_{\alpha,\beta,\gamma=1}^d|b_\alpha|^{3/2} |c_\beta|^{3/2} |\y_{\alpha,\beta,\gamma}^*A\z_{\alpha,\beta,\gamma}|\right)^{1/3}\left(\sum_{\alpha,\beta,\gamma=1}^d|b_\alpha|^{3/2} |d_\gamma|^{3/2} |\y_{\alpha,\beta,\gamma}^*A\z_{\alpha,\beta,\gamma}|\right)^{1/3}\\
    &\hspace{1in}\left(\sum_{\alpha,\beta,\gamma=1}^d|c_\beta|^{3/2} |d_\gamma|^{3/2} |\y_{\alpha,\beta,\gamma}^*A\z_{\alpha,\beta,\gamma}|\right)^{1/3}.
\end{align*}
For any $\alpha,\beta\in[d]$, since $\sum_\gamma\w_\gamma\w_\gamma^*=I$, we have
\begin{align*}
&\sum_{\gamma=1}^d|\y_{\alpha,\beta,\gamma}^*A\z_{\alpha,\beta,\gamma}|\leq \|A\|_\op\sum_{\gamma=1}^d\|\y_{\alpha,\beta,\gamma}\|_2\|\z_{\alpha,\beta,\gamma}\|_2\leq \frac{\|A\|_\op}{2}\sum_{\gamma=1}^d\y_{\alpha,\beta,\gamma}^*\y_{\alpha,\beta,\gamma}+\frac{\|A\|_\op}{2}\sum_{\gamma=1}^d\z_{\alpha,\beta,\gamma}^*\z_{\alpha,\beta,\gamma}\\
    &=\frac{\|A\|_\op}{2}\underbrace{\sum_{s_1,s_2=1}^d|\kappa_4(\x_i^*\u_\alpha,\x_i^*\v_\beta,\x_i^*\e_{s_1},\x_i^*\e_{s_2})|^2}_{\mathbf{(II)}}+\frac{\|A\|_\op}{2}\sum_{s_1,s_2=1}^d|\kappa_4(\x_j^*\u_\alpha,\x_j^*\v_\beta,\x_j^*\e_{s_1},\x_j^*\e_{s_2})|^2.
\end{align*}
By (\ref{eq:2-to2 norm}), we can bound $\mathbf{(II)}$ as
\[
    \mathbf{(II)}=\|(\kappa_4(\x_i^*\u_\alpha,\x_i^*\v_\beta,\x_i^*\e_{s_1},\x_i^*\e_{s_2}))_{s_1,s_2=1}^d\|_F^2=
\sup_{U\in\C^{d\times d},\|U\|_F=1}|\<\kappa_4(\x_i),\u_\alpha\otimes
\v_\beta\otimes U\>|^2\prec 1.
\]
The same argument for the remaining term gives
\[
    \sum_{\gamma=1}^d|\y_{\alpha,\beta,\gamma}^*A\z_{\alpha,\beta,\gamma}|\prec \|A\|_\op.
\]
Applying the same argument to the remaining two factors in the bound for $|\mathbf{I}|$ gives
\begin{align*}
    |\mathbf{I}|&\prec \|A\|_\op\left(\sum_{\alpha,\beta=1}^d|b_\alpha|^{3/2} |c_\beta|^{3/2} \right)^{1/3}\left(\sum_{\alpha,\gamma=1}^d|b_\alpha|^{3/2} |d_\gamma|^{3/2}\right)^{1/3}\left(\sum_{\beta,\gamma=1}^d|c_\beta|^{3/2} |d_\gamma|^{3/2}\right)^{1/3}\\
    &=\|A\|_\op\left(\sum_{\alpha=1}^d|b_\alpha|^{3/2}\right)^{2/3}\left(\sum_{\beta=1}^d|c_\beta|^{3/2} \right)^{2/3}\left(\sum_{\gamma=1}^d|d_\gamma|^{3/2}\right)^{2/3}\\
    &=\|A\|_\op(\Tr|B|^{3/2})^{2/3}(\Tr|C|^{3/2})^{2/3}(\Tr|D|^{3/2})^{2/3}.
\end{align*}
\end{proof}

Applying the preceding lemma and Lemma \ref{lem:local law estimates} directly gives
\[
    n^{-k-1}|\E\<\kappa_4(\x_i),R\otimes R^k\>|\prec (n^{-1}\|R\|_F)^{k+1}
    \prec n^{-k/3-1/3+(k+1)\tau/2},
\]
but this will not be sufficient for the proof. The following lemma improves this type of bound by a factor of $n^{-1/6}$.
\begin{lemma}\label{lem:kappa 4 expectation}
Under the assumptions of Lemma \ref{lem:approximate integration by part}, let $s\equiv s(X)\in\C$ be a random scalar variable such that, for all $i\in[n]$, there exists $s^{(i)}$ depending only on $X^{(i)}$ and satisfying
\[
    |s-s^{(i)}|\prec n^{-1/3+C\tau},\quad |s|+|s^{(i)}|\prec n^{C\tau},\quad |s|+|s^{(i)}|\leq n^C,
\]
for some constant $C>0$. Then, for each fixed $k\in\N$ and some constant $C' \equiv C'(k)>0$, uniformly over all $z_1,z_2\in\bD$, all deterministic $M\in\C^{d\times d}$ with $\|M\|_\op \leq 1$, and all $i\in[n]$, we have
\[
    n^{-k-1}|\E[\<\kappa_4(\x_i),MR(z_1)\otimes (R(z_2))^k\>s]|\prec n^{-k/3-1/2+C'\tau}.
\]
\end{lemma}
\begin{proof}
For notational convenience, let us consider the case where $z_1=z_2=z$ and omit the dependence of $R(z)$ on $z$ when the meaning is clear; the proof in the general case is the same.
Let $A\in\C^{d\times d}$ be the matrix with entries
\[
    A[\alpha,\beta]=n^{-k}\<\kappa_4(\x_i),M\e_\beta\e_\alpha^*\otimes R^k\>.
\]
Then
\[
    n^{-k-1}\<\kappa_4(\x_i),MR\otimes R^k\>=\sum_{\alpha,\beta=1}^dn^{-1}R[\alpha,\beta]n^{-k}\<\kappa_4(\x_i),M\e_\beta\e_\alpha^*\otimes R^k\>=n^{-1}\Tr RA.
\]
Note that the Frobenius norm of $A$ satisfies
\[
    \|A\|_F=\sup_{\|B\|_F=1}n^{-k}|\<\kappa_4(\x_i),MB\otimes R^k\>|\prec n^{-k}\|R\|_F^k\prec n^{-k/3+k\tau/2}.
\]

By the identity in \cite[Lemma~4.3, equation~(4.2)]{fan2026anisotropic},
\begin{equation}\label{eq:bai-silverstein}
     n^{-1}\Tr RA-n^{-1}\Tr(-zI-z\widetilde m_n\Sigma)^{-1}A=n^{-1}\sum_{j=1}^n\frac{d_j(A)}{z(1+n^{-1}\x_j^*R^{(j)}\x_j)},
\end{equation}
where
\[
    d_j(A)=n^{-1}\x_j^*R^{(j)}A(I+\widetilde m_n\Sigma)^{-1}\x_j-n^{-1}\Tr RA(I+\widetilde m_n\Sigma)^{-1}\Sigma.
\]
We first simplify $d_j$. The identity $P^{-1}-Q^{-1}=P^{-1}(Q-P)Q^{-1}$ gives, for any $L\geq 1$,
\begin{align*}
    (I+\widetilde m_n\Sigma)^{-1}&=\sum_{l=0}^L(m_*-\widetilde m_n)^l(I+m_*\Sigma)^{-l-1}\Sigma^l+(m_*-\widetilde m_n)^{L+1}(I+m_*\Sigma)^{-L-1}(I+\widetilde m_n\Sigma)^{-1}\Sigma^{L+1},
\end{align*}
where $|m_*-\widetilde m_n|\prec n^{-1/3+\tau/2}$ by Lemma \ref{lem:eigenvalue rigidity}. 
Substituting this expansion, note that
Lemma \ref{lem:local law estimates} gives for the last term
\begin{align*}
    &|n^{-1}\x_j^*R^{(j)}A(I+m_*\Sigma)^{-L-1}(I+\widetilde m_n\Sigma)^{-1}\Sigma^{L+1}\x_j|
    \prec\|\x_j\|_2^2(n^{-1}\|R^{(j)}\|_F)\|A\|_F \prec n,
\end{align*}
and similarly
\[
    |n^{-1}\Tr RA(I+m_*\Sigma)^{-L-1}(I+\widetilde m_n\Sigma)^{-1}\Sigma^{L+2}|\prec n^{-1}\|R\|_F\|A\|_F\prec 1.
\]
Thus
\begin{align*}
    d_j(A)
    &=\sum_{l=0}^L(m_*-\widetilde m_n)^l[n^{-1}\x_j^*R^{(j)}A(I+m_*\Sigma)^{-l-1}\Sigma^l\x_j-n^{-1}\Tr RA(I+m_*\Sigma)^{-l-1}\Sigma^{l+1}]\\
    &\hspace{1in}+\Oprec(n^{-(L+1)/3+1+C\tau}).
\end{align*}
For each $l=0,\ldots,L$, Lemmas \ref{lem:sherman-morrison}, \ref{lem:local law estimates}, and Assumption \ref{ass:A2} imply
\begin{align*}
    &n^{-1}\Tr RA(I+m_*\Sigma)^{-l-1}\Sigma^{l+1}\\
    &=n^{-1}\Tr R^{(j)}A(I+m_*\Sigma)^{-l-1}\Sigma^{l+1}
    -\frac{n^{-2}\x_j^*R^{(j)} A(I+m_*\Sigma)^{-l-1}\Sigma^{l+1} R^{(j)}\x_j}{1+n^{-1}\x_j^*R^{(j)}\x_j}\\
    &=n^{-1}\Tr R^{(j)}A(I+m_*\Sigma)^{-l-1}\Sigma^{l+1}+\Oprec(\|A\|_F(n^{-1}\|R^{(j)}\|_F)^2)\\
    &=n^{-1}\Tr R^{(j)}A(I+m_*\Sigma)^{-l-1}\Sigma^{l+1}+\Oprec(n^{-k/3-2/3+C\tau}).
\end{align*}
Then choosing $L$ so that $(L+1)/3-1 \geq k/3+2/3$, we obtain
\begin{align*}
    &d_j(A)=\sum_{l=0}^L(m_*-\widetilde m_n)^ln^{-1}\Tr(\x_j\x_j^*-\Sigma)R^{(j)}A(I+m_*\Sigma)^{-l-1}\Sigma^l+\Oprec(n^{-k/3-2/3+C\tau})\\
    &=\sum_{l=0}^L\underbrace{(m_*-\widetilde m_n)^ln^{-k-1}\<\kappa_4(\x_i),M(I+m_*\Sigma)^{-l-1}\Sigma^l(\x_j\x_j^*-\Sigma)R^{(j)}\otimes R^k\>}_{\mathbf{I}_l}+\Oprec(n^{-k/3-2/3+C\tau}).
\end{align*}
Now to take expectations or apply Assumption \ref{ass:A2}, we further resolve the dependence of $R^k$ on $\x_j$ using Lemma \ref{lem:sherman-morrison}. Define the set of matrix tuples
\[
    \cR:=\{(B_1,\ldots,B_k):B_1,\ldots,B_k\in\{n^{-1}R^{(j)},n^{-2}R^{(j)}\x_j\x_j^*R^{(j)}\}\}\setminus\{(n^{-1}R^{(j)},\ldots,n^{-1}R^{(j)})\},
\]
and let $r(B_1,\ldots,B_k)=|\{q\in[k]:B_q=n^{-2}R^{(j)}\x_j\x_j^*R^{(j)}\}|\geq 1$ be the number of rank-one factors. Then Lemma \ref{lem:sherman-morrison} gives
\begin{align*}
    \mathbf{I}_l&=\underbrace{(m_*-\widetilde m_n)^ln^{-k-1}\<\kappa_4(\x_i),M(I+m_*\Sigma)^{-l-1}\Sigma^l(\x_j\x_j^*-\Sigma)R^{(j)}\otimes (R^{(j)})^k\>}_{\mathbf{II}_l}\\
    &\qquad+\underbrace{\sum_{(B_1,\ldots,B_k)\in\cR}(m_*-\widetilde m_n)^l\frac{n^{-1}\<\kappa_4(\x_i),M(I+m_*\Sigma)^{-l-1}\Sigma^l(\x_j\x_j^*-\Sigma)R^{(j)}\otimes B_1\cdots B_k\>}{(-1)^r(1+n^{-1}\x_j^*R^{(j)}\x_j)^r}}_{\mathbf{III}_l}.
\end{align*}
For each $l\geq 0$, Assumption \ref{ass:A2}, Lemma \ref{lem:2-to-2 norm}, and Lemma \ref{lem:local law estimates} give
\begin{align*}
    |\mathbf{II}_l|&\prec n^{-l/3+C\tau}n^{-k-1}\sup_{B\in\C^{d\times d},\|B\|_F=1}|\<\kappa_4(\x_i),M(I+m_*\Sigma)^{-l-1}\Sigma^lBR^{(j)}\otimes (R^{(j)})^k\>|\\
    &\prec n^{-l/3+C\tau}(n^{-1}\|R^{(j)}\|_F)^{k+1}\prec n^{-k/3-l/3-1/3+C\tau}.
\end{align*}
In particular, $|\mathbf{II}_l|\prec n^{-k/3-2/3+C\tau}$ for $l\geq 1$. For  $\mathbf{III}_l$, Assumption \ref{ass:A2}, Lemma \ref{lem:2-to-2 norm}, and Lemma \ref{lem:local law estimates} give, for any $(B_1,\ldots,B_k)\in\cR$ with $r(B_1,\ldots,B_k)=r$ and any $l\geq 0$,
\begin{align*}
    &|(m_*-\widetilde m_n)^ln^{-1}\<\kappa_4(\x_i),M(I+m_*\Sigma)^{-l-1}\Sigma^l(\x_j\x_j^*-\Sigma)R^{(j)}\otimes B_1\cdots B_k\>|\\
    &\prec  n^{-l/3+C\tau}n^{-1}\|(\x_j\x_j^*-\Sigma)R^{(j)}\|_F(n^{-1}\|R^{(j)}\x_j\|_2)^{2r}(n^{-1}\|R^{(j)}\|_F)^{k-r}\\
    &\prec n^{-k/3-r/3-l/3+C\tau}n^{-1}\|(\x_j\x_j^*-\Sigma)R^{(j)}\|_F,
\end{align*}
where
\begin{align*}
    &n^{-2}\|(\x_j\x_j^*-\Sigma)R^{(j)}\|_F^2=n^{-2}\Tr(\x_j\x_j^*-\Sigma)^2R^{(j)}R^{(j)*}\\
    &\leq  2n^{-2}(\x_j^*\x_j)\x_j^*R^{(j)}R^{(j)*}\x_j+2n^{-2}\Tr\Sigma^2
R^{(j)}R^{(j)*}\\
    &\prec \|\x_j\|_2^2(n^{-1}\|R^{(j)}\|_F)^2+(n^{-1}\|R^{(j)}\|_F)^2\prec n^{1-2/3+C\tau}=n^{1/3+C\tau}.
\end{align*}
Thus, for all $l\geq 0$, since $r\geq 1$, we have by Lemma \ref{lem:local law estimates}
\[
    |\mathbf{III}_l| \prec n^{-k/3-1/3-l/3+1/6+C\tau}=n^{-k/3-l/3-1/6+C\tau}.
\]
In particular, $\E|\mathbf{III}_l|\prec n^{-k/3-1/2+C\tau}$ for $l\geq 1$. So, multiplying by $s$ satisfying $|s| \prec n^{C\tau}$,
\begin{align*}
    \E[d_j(A)s]&=\E[\mathbf{II_0}s]+\E[\mathbf{III}_0s]+\Oprec(n^{-k/3-1/2+C\tau})\\
    &=\E[\mathbf{II_0}s^{(j)}]+\E[\mathbf{III}_0s^{(j)}]+\E[\mathbf{II_0}(s-s^{(j)})]+\E[\mathbf{III}_0(s-s^{(j)})]+\Oprec(n^{-k/3-1/2+C\tau})\\
    &=\E[\mathbf{III}_0s^{(j)}]+\Oprec(n^{-k/3-1/2+C\tau}),
\end{align*}
where we applied $\E[\mathbf{II_0}s^{(j)}]=\E [s^{(j)}\E[\mathbf{II_0}|X^{(j)}]]=0$ and $|s-s^{(j)}|\prec n^{-1/3+C\tau}$ so that
\[
    |\E[\mathbf{II_0}(s-s^{(j)})]+\E[\mathbf{III}_0(s-s^{(j)})]|\prec \E|s-s^{(j)}|n^{-k/3-1/6+C\tau}\prec n^{-k/3-1/2+C\tau}.
\]
It remains to bound $\E[\mathbf{III}_0s^{(j)}]$. Note that the summands for $(B_1,\ldots,B_k) \in \cR$ with $r \geq 2$ may be absorbed into the $\Oprec(n^{-k/3-1/2+C\tau})$ error by the above arguments. Then
\begin{align*}
    &|\E[\mathbf{III}_0s^{(j)}]|\\
    &\prec \sum_{\substack{(B_1,\ldots,B_k)\in\cR\\r=1}}n^{-1}|\E\<\kappa_4(\x_i),M(I+m_*\Sigma)^{-1}(\x_j\x_j^*-\Sigma)R^{(j)}\otimes B_1\cdots B_k\>(1+n^{-1}\x_j^*R^{(j)}\x_j)^{-1}s^{(j)}|\\
    &\hspace{1in}+n^{-k/3-1/2+C\tau}\\
    &\prec \sum_{\substack{(B_1,\ldots,B_k)\in\cR\\r=1}}n^{-1}|\E\<\kappa_4(\x_i),M(I+m_*\Sigma)^{-1}(\x_j\x_j^*-\Sigma)R^{(j)}\otimes
B_1\cdots B_k\>z\widetilde m_0s^{(j)}|+n^{-k/3-1/2+C\tau}\\
&\prec \sum_{q=1}^kn^{-2-k}|\underbrace{\E\<\kappa_4(\x_i),M(I+m_*\Sigma)^{-1}(\x_j\x_j^*-\Sigma)R^{(j)}\otimes (R^{(j)})^q\x_j\x_j^*(R^{(j)})^{k-q+1}\>s^{(j)}}_{\mathbf{IV}_q}|+n^{-k/3-1/2+C\tau},
\end{align*}
where in the second line we have applied $|(1+n^{-1}\x_j^*R^{(j)}\x_j)^{-1}+z\widetilde m_0|\prec n^{-1/3+C\tau}$ from Lemma \ref{lem:local law estimates} so that we can bound, by the same argument as above,
\begin{align*}
    & n^{-1}\E|((1+n^{-1}\x_j^*R^{(j)}\x_j)^{-1}+z\widetilde m_0)\<\kappa_4(\x_i),M(I+m_*\Sigma)^{-1}(\x_j\x_j^*-\Sigma)R^{(j)}\otimes B_1\cdots B_k\>s^{(j)}|\\
    &\prec n^{-1/3+C\tau}n^{-k/3-1/6+C\tau}\prec n^{-k/3-1/2+C'\tau}.
\end{align*}
For any $1\leq q\leq k$, taking the conditional expectation over $\x_j$, the definition of $\kappa_4$ (the moment-cumulant formula) gives
\begin{align*}
    \mathbf{IV}_q&=\E[\E[\<\kappa_4(\x_i),M(I+m_*\Sigma)^{-1}\x_j\x_j^*R^{(j)}\otimes (R^{(j)})^q\x_j\x_j^*(R^{(j)})^{k-q+1}\>|X^{(j)}]s^{(j)}]\\
    &\qquad-\E[\<\kappa_4(\x_i),M(I+m_*\Sigma)^{-1}\Sigma R^{(j)}\otimes (R^{(j)})^q\Sigma(R^{(j)})^{k-q+1}\>s^{(j)}]\\
    &=\E\<\kappa_4(\x_i),M(I+m_*\Sigma)^{-1}\Sigma(R^{(j)})^q\otimes R^{(j)}\Sigma(R^{(j)})^{k-q+1}\>s^{(j)}\\
    &\qquad+\E\<\kappa_4(\x_i),M(I+m_*\Sigma)^{-1}\Sigma(R^{(j)})^{k-q+1}\otimes R^{(j)}\Sigma(R^{(j)})^q\>s^{(j)}\\
    &\qquad+\E s^{(j)}\sum_{\substack{\alpha_1,\ldots,\alpha_4\\\beta_1,\ldots,\beta_4}}\kappa_4(\x_i)[\alpha_1,\ldots,\alpha_4]\times M(I+m_*\Sigma)^{-1}[\alpha_1,\beta_1]\times R^{(j)}[\alpha_2,\beta_2]\\
    &\hspace{1in}\times (R^{(j)})^q[\alpha_3,\beta_3]\times (R^{(j)})^{k-q+1}[\alpha_4,\beta_4]\kappa_4(\x_j)[\beta_1,\ldots,\beta_4].
\end{align*}
So Lemma \ref{lem:2-to-2 norm} implies
\[
        |\mathbf{IV}_q|\prec n^{C\tau}(\E\|R^{(j)}\|_F^{k+2}+\E(\Tr|R^{(j)}|^{3/2})^{2(k+2)/3}).
\]
Thus, Lemma \ref{lem:scalar replacement} (whose second bound also holds with $R^{(j)}$ in place of $R$, by the same proof, since the eigenvalues of $\widehat \Sigma^{(j)}$ interlace with those of $\widehat \Sigma$) and Lemma \ref{lem:local law estimates} imply
\begin{align*}
    |\E[\mathbf{III}_0s^{(j)}]|&\prec n^{C\tau}(\E(n^{-1}\|R^{(j)}\|_F)^{k+2}+\E(n^{-3/2}\Tr|R^{(j)}|^{3/2})^{2(k+2)/3}) +n^{-k/3-1/2+C\tau}\\
    &\prec n^{-k/3-2/3+C\tau}+n^{-k/3-1/2+C\tau}\prec n^{-k/3-1/2+C\tau}.
\end{align*}
So $|\E[d_j(A)s]| \prec n^{-k/3-1/2+C\tau}$. Recall
also from above the bound $\E|\mathbf{I}_l|\prec \E|\mathbf{II}_l|+\E|\mathbf{III}_l|\prec n^{-k/3-1/6+C\tau}$ for all $l\geq 0$, which implies
$\E|d_j(A)s|\prec n^{-k/3-1/6+C\tau}$.
It follows from Lemma \ref{lem:properties of m}, Lemma \ref{lem:local law estimates}, and the above estimates that
\begin{align*}
    &n^{-1}\E\sum_{j=1}^n\frac{d_j(A)s}{z(1+n^{-1}\x_j^*R^{(j)}\x_j)}\\
    &=-\widetilde m_0n^{-1}\sum_{j=1}^n\E[d_j(A)s]+n^{-1}\E\sum_{j=1}^nd_j(A)s\left(\frac{1}{z(1+n^{-1}\x_j^*R^{(j)}\x_j)}+\widetilde m_0\right)=\Oprec(n^{-k/3-1/2+C\tau}).
\end{align*}
Consequently, (\ref{eq:bai-silverstein}) gives
\begin{align*}
    &n^{-k-1}|\E\<\kappa_4(\x_i),MR\otimes R^k\>s|\\
    &\leq n^{-k-1}|\E\<\kappa_4(\x_i),M(-zI-z\widetilde m_n\Sigma)^{-1}\otimes R^k\>s|+n^{-1}\left|\E\sum_{j=1}^n\frac{d_j(A)s}{z(1+n^{-1}\x_j^*R^{(j)}\x_j)}\right|\\
    &\prec n^{-k-1+C\tau}\E\|(-zI-z\widetilde m_n\Sigma)^{-1}\|_F\|R\|_F^k+n^{-k/3-1/2+C\tau}\\
    &\prec n^{-1/2+C\tau}\E\|(-zI-z\widetilde m_n\Sigma)^{-1}\|_\op (n^{-1}\|R\|_F)^k+n^{-k/3-1/2+C\tau}\prec n^{-k/3-1/2+C\tau},
\end{align*}
where we used Lemmas \ref{lem:eigenvalue rigidity}, \ref{lem:2-to-2 norm} and \ref{lem:local law estimates}. This completes the proof.
\end{proof}

We can now prove the approximate integration-by-parts identity, Lemma \ref{lem:approximate integration by part}.
\begin{proof}
Since for all $z,w\in\C\setminus\R$
\[
    \overline{R(\overline{z})}=R(z),\quad \overline{\widetilde m_n(\overline{z})}=\widetilde m_n(z),\quad \overline{s_n(\overline{w})}=s_n(w),
\]
it suffices to prove the lemma when $c_*w_j\in\C^+$. As in the proof of Lemma \ref{lem:loop equation verify}, since Lemmas \ref{lem:local law estimates} and \ref{lem:kappa 4 expectation} hold equally (with the same proofs) when any of the spectral parameters is replaced by its complex conjugate, we may moreover assume that $c_* w_j \in \C^+$, i.e., $z_j = E_* + c_* n^{-2/3} w_j \in \bD$, for all $1 \leq j \leq p$. The product rule gives, for any $\alpha,\beta\in[d]$,
\begin{align*}
    &\partial_{\x_i[\beta]}\left(n^{-1}\e_\alpha^*(I+\widetilde m_n(z_1)\Sigma)^{-1}R(z_1)\x_i\prod_{j=2}^ps_n(w_j)\right)\\
    &=\left(\partial_{\x_i[\beta]}n^{-1}\e_\alpha^*(I+\widetilde m_n(z_1)\Sigma)^{-1}R(z_1)\x_i\right)\prod_{j=2}^ps_n(w_j)\\
    &\qquad+n^{-1}\e_\alpha^*(I+\widetilde m_n(z_1)\Sigma)^{-1}R(z_1)\x_i\sum_{j=2}^p\left(\partial_{\x_i[\beta]}s_n(w_j)\right)\prod_{\substack{2\leq l\leq p\\ l\neq j}}s_n(w_l).
\end{align*}
By Lemma \ref{lem:sherman-morrison},
\begin{align*}
    \partial_{\x_i[\beta]}n^{-1}\e_\alpha^*(I+\widetilde m_n\Sigma)^{-1}R\x_i&=\partial_{\x_i[\beta]}\frac{n^{-1}\e_\alpha^*(I+\widetilde m_n\Sigma)^{-1}R^{(i)}\x_i}{1+n^{-1}\x_i^*R^{(i)}\x_i}\\
    &=\frac{n^{-1}\e_\alpha^*(I+\widetilde m_n\Sigma)^{-1}R^{(i)}\e_\beta}{1+n^{-1}\x_i^*R^{(i)}\x_i}-\frac{2n^{-2}\x_i^*R^{(i)}\e_\beta\e_\alpha^*(I+\widetilde m_n\Sigma)^{-1}R^{(i)}\x_i}{(1+n^{-1}\x_i^*R^{(i)}\x_i)^2}\\
    &\qquad+\frac{2n^{-3}\x_i^*R^2\e_\beta\e_\alpha^*(I+\widetilde m_n\Sigma)^{-2}\Sigma R^{(i)}\x_i}{1+n^{-1}\x_i^*R^{(i)}\x_i}.
\end{align*}
Therefore,
\begin{align*}
&\underbrace{\sum_{\alpha,\beta=1}^d\Sigma[\alpha,\beta]\left(\partial_{\x_i[\beta]}n^{-1}\e_\alpha^*(I+\widetilde m_n(z_1)\Sigma)^{-1}R(z_1)\x_i\right)}_{\mathbf{I}}\\
    &\hspace{1in}=\underbrace{\frac{n^{-1}\Tr(I+\widetilde m_n\Sigma)^{-1}\Sigma R^{(i)}}{1+n^{-1}\x_i^*R^{(i)}\x_i}}_{\prec 1}-\underbrace{\frac{2n^{-2}\x_i^*R^{(i)}(I+\widetilde m_n\Sigma)^{-1}\Sigma R^{(i)}\x_i}{(1+n^{-1}\x_i^*R^{(i)}\x_i)^2}}_{\prec n^{-2/3+C\tau}}\\
    &\hspace{1.2in}+\underbrace{\frac{2n^{-3}\x_i^*R^2(I+\widetilde m_n\Sigma)^{-2}\Sigma^2 R^{(i)}\x_i}{1+n^{-1}\x_i^*R^{(i)}\x_i}}_{\prec n^{-1+C\tau}},
\end{align*}
where these estimates come from applying Assumption \ref{ass:A2} and Lemma \ref{lem:local law estimates} so that
\[
    \frac{|n^{-1}\Tr(I+\widetilde m_n\Sigma)^{-1}\Sigma R^{(i)}|}{|1+n^{-1}\x_i^*R^{(i)}\x_i|}\prec 
n^{-1}\|R^{(i)}\|_1\prec 1,
\]
\[
    \frac{|n^{-2}\x_i^*R^{(i)}(I+\widetilde m_n\Sigma)^{-1}\Sigma R^{(i)}\x_i|}{|1+n^{-1}\x_i^*R^{(i)}\x_i|^2}\prec (n^{-1}\|R^{(i)}\x_i\|_2)^2\prec n^{-2/3+C\tau},
\]
and
\[
    \frac{|n^{-3}\x_i^*R^2(I+\widetilde m_n\Sigma)^{-2}\Sigma^2 R^{(i)}\x_i|}{|1+n^{-1}\x_i^*R^{(i)}\x_i|}\prec (n^{-1}\|R^{(i)}\x_i\|_2)^2(n^{-1}\|R^{(i)}\|_F)\prec n^{-1+C\tau}.
\]
In particular, these bounds also imply $|\mathbf{I}|\prec 1$. Similarly, Lemma \ref{lem:sherman-morrison} gives
\begin{align*}
    &\partial_{\x_i[\beta]}s_n(w_j)=\partial_{\x_i[\beta]}c_*n^{1/3}(\widetilde m_n(z_j)-m_*)=-\partial_{\x_i[\beta]}c_*n^{1/3}\frac{n^{-2}\x_i^*R^{(i)}R^{(i)}\x_i}{1+n^{-1}\x_i^*R^{(i)}\x_i}\\
    &=-2c_*n^{1/3}\frac{n^{-2}\e_\beta^*R^{(i)}R^{(i)}\x_i}{1+n^{-1}\x_i^*R^{(i)}\x_i}+2c_*n^{1/3}\frac{(n^{-1}\e_\beta^*R^{(i)}\x_i)(n^{-2}\x_i^*R^{(i)}R^{(i)}\x_i)}{(1+n^{-1}\x_i^*R^{(i)}\x_i)^2}.
\end{align*}
Thus, using Assumption \ref{ass:A2} and Lemma \ref{lem:local law estimates}, the same argument as above implies
\begin{align*}
&\underbrace{\sum_{\alpha,\beta=1}^d\Sigma[\alpha,\beta]n^{-1}\x_i^*R(z_1)(I+\widetilde m_n(z_1)\Sigma)^{-1}\e_\alpha\partial_{\x_i[\beta]}s_n(w_j)}_{\mathbf{II}_j}\\
    &=-\underbrace{2c_*n^{1/3}\frac{n^{-3}\x_i^*R(z_1)(I+\widetilde m_n(z_1)\Sigma)^{-1}\Sigma R^{(i)}(z_j)R^{(i)}(z_j)\x_i}{1+n^{-1}\x_i^*R^{(i)}(z_j)\x_i}}_{\prec n^{-2/3+C\tau}}\\
    &+\underbrace{2c_*n^{1/3}\frac{(n^{-2}\x_i^*R(z_1)(I+\widetilde m_n(z_1)\Sigma)^{-1}\Sigma R^{(i)}(z_j)\x_i)(n^{-2}\x_i^*R^{(i)}(z_j)R^{(i)}(z_j)\x_i)}{(1+n^{-1}\x_i^*R^{(i)}(z_j)\x_i)^2}}_{\prec n^{-1+C\tau}},
\end{align*}
which also implies $|\mathbf{II}_j|\prec n^{-2/3+C\tau}$. By Lemma \ref{lem:eigenvalue rigidity}, $|s_n(w_j)|=|c_*|n^{1/3}|\widetilde m_n(z_j)-m_*|\prec n^{C\tau}$, so we can write, by Lemma \ref{lem:sherman-morrison} and the above calculations,
\begin{align*}
    &n^{-1}\x_i^*(I+\widetilde m_n(z_1)\Sigma)^{-1}R(z_1)\x_i\prod_{j=2}^ps_n(w_j)\\
    &-\sum_{\alpha,\beta=1}^d\Sigma[\alpha,\beta]\partial_{\x_i[\beta]}\left(n^{-1}\e_\alpha^*(I+\widetilde m_n(z_1)\Sigma)^{-1}R(z_1)\x_i\prod_{j=2}^ps_n(w_j)\right)\\
    &=\left(\frac{n^{-1}\x_i^*(I+\widetilde m_n(z_1)\Sigma)^{-1}R^{(i)}(z_1)\x_i}{1+n^{-1}\x_i^*R^{(i)}(z_1)\x_i}-\mathbf{I}\right)\prod_{j=2}^ps_n(w_j)-\sum_{j=2}^p\mathbf{II}_j\prod_{\substack{2\leq l\leq p\\ l\neq j}}s_n(w_l)\\
    &=\underbrace{\frac{n^{-1}\Tr(\x_i\x_i^*-\Sigma)(I+\widetilde m_n(z_1)\Sigma)^{-1}R^{(i)}(z_1)}{1+n^{-1}\x_i^*R^{(i)}(z_1)\x_i}\prod_{j=2}^ps_n(w_j)}_{\mathbf{a}}\\
    &+\underbrace{\frac{2n^{-2}\x_i^*R^{(i)}(z_1)\Sigma(I+\widetilde m_n(z_1)\Sigma)^{-1}R^{(i)}(z_1)\x_i}{(1+n^{-1}\x_i^*R^{(i)}(z_1)\x_i)^2}\prod_{j=2}^ps_n(w_j)}_{\mathbf{b}}\\
    &+\underbrace{\sum_{j=2}^p2c_*n^{1/3}\frac{n^{-3}\x_i^*R^{(i)}(z_1)(I+\widetilde m_n(z_1)\Sigma)^{-1}\Sigma R^{(i)}(z_j)R^{(i)}(z_j)\x_i}{(1+n^{-1}\x_i^*R^{(i)}(z_1)\x_i)(1+n^{-1}\x_i^*R^{(i)}(z_j)\x_i)}\prod_{\substack{2\leq l\leq p\\l\neq j}}s_n(w_l)}_{\mathbf{c}}+\Oprec(n^{-1+C\tau}).
\end{align*}
To take expectations of the above quantities, we resolve the dependence of $\widetilde m_n$ and $s_n$ on $\x_i$. We begin with $\mathbf{b}$ and $\mathbf{c}$, which are simpler computationally: The identity $A^{-1}-B^{-1}=A^{-1}(B-A)B^{-1}$ gives
\[
    (I+\widetilde m_n\Sigma)^{-1}=(I+\widetilde m_n^{(i)}\Sigma)^{-1}+\underbrace{(\widetilde m_n^{(i)}-\widetilde m_n)(I+\widetilde m_n\Sigma)^{-1}\Sigma(I+\widetilde m_n^{(i)}\Sigma)^{-1}}_{\mathbf{A}}.
\]
By Lemma \ref{lem:local law estimates}, we have $|\widetilde m_n^{(i)}-\widetilde m_n|\prec n^{-2/3+C\tau}$, so also $\|\mathbf{A}\|_\op\prec n^{-2/3+C\tau}$. Therefore,
\[
    \mathbf{b}=\underbrace{\frac{2n^{-2}\x_i^*R^{(i)}(z_1)\Sigma(I+\widetilde m_n^{(i)}(z_1)\Sigma)^{-1}R^{(i)}(z_1)\x_i}{(1+n^{-1}\x_i^*R^{(i)}(z_1)\x_i)^2}}_{\prec n^{-2/3+C\tau}}\prod_{j=2}^ps_n(w_j)+\Oprec(n^{-4/3+C\tau}),
\]
and also
\[
    \mathbf{c}=\underbrace{\sum_{j=2}^p2c_*n^{1/3}\frac{n^{-3}\x_i^*R^{(i)}(z_1)(I+\widetilde m_n^{(i)}(z_1)\Sigma)^{-1}\Sigma R^{(i)}(z_j)R^{(i)}(z_j)\x_i}{(1+n^{-1}\x_i^*R^{(i)}(z_1)\x_i)(1+n^{-1}\x_i^*R^{(i)}(z_j)\x_i)}}_{\prec n^{-2/3+C\tau}}\prod_{\substack{2\leq l\leq p\\l\neq j}}s_n(w_l)+\Oprec(n^{-4/3+C\tau}),
\]
where the above estimates are deduced similarly as before using Assumption \ref{ass:A2}, Lemma \ref{lem:properties of m}, and Lemma \ref{lem:local law estimates}. Next, let $s_n^{(i)}(w_j)=c_*n^{1/3}(\widetilde m_n^{(i)}(z_j)-m_*)$. By Lemmas \ref{lem:sherman-morrison} and \ref{lem:local law estimates}, we have
\begin{equation}\label{eq:s_N minor}
    s_n(w_j)=s_n^{(i)}(w_j)-c_*n^{1/3}\frac{n^{-2}\x_i^*R^{(i)}(z_j)R^{(i)}(z_j)\x_i}{1+n^{-1}\x_i^*R^{(i)}(z_j)\x_i}=s_n^{(i)}(w_j)+\Oprec(n^{-1/3+C\tau}),
\end{equation}
so we may further resolve the dependence of $s_n$ on $\x_i$ as
\[
    \mathbf{b}=\frac{2n^{-2}\x_i^*R^{(i)}(z_1)\Sigma(I+\widetilde m_n^{(i)}(z_1)\Sigma)^{-1}R^{(i)}(z_1)\x_i}{(1+n^{-1}\x_i^*R^{(i)}(z_1)\x_i)^2}\prod_{j=2}^ps_n^{(i)}(w_j)+\Oprec(n^{-1+C\tau}),
\]
and also
\[
    \mathbf{c}=\sum_{j=2}^p2c_*n^{1/3}\frac{n^{-3}\x_i^*R^{(i)}(z_1)(I+\widetilde m_n^{(i)}(z_1)\Sigma)^{-1}\Sigma R^{(i)}(z_j)R^{(i)}(z_j)\x_i}{(1+n^{-1}\x_i^*R^{(i)}(z_1)\x_i)(1+n^{-1}\x_i^*R^{(i)}(z_j)\x_i)}\prod_{\substack{2\leq l\leq p\\l\neq j}}s_n^{(i)}(w_l)+\Oprec(n^{-1+C\tau}).
\]
Finally, using the identity
\[
    (1+n^{-1}\x_i^*R^{(i)}(z)\x_i)^{-1}=(1+n^{-1}\Tr\Sigma R^{(i)}(z))^{-1}-\underbrace{\frac{n^{-1}\Tr(\x_i\x_i^*-\Sigma)R^{(i)}(z)}{(1+n^{-1}\Tr\Sigma R^{(i)}(z))(1+n^{-1}\x_i^*R^{(i)}(z)\x_i)}}_{\prec n^{-1/3+C\tau}},
\]
we may further resolve the dependence of the denominators of $\mathbf{b,c}$ on $\x_i$ as
\begin{equation}\label{eq:expansion of b}
    \mathbf{b}=\frac{2n^{-2}\x_i^*R^{(i)}(z_1)\Sigma(I+\widetilde m_n^{(i)}(z_1)\Sigma)^{-1}R^{(i)}(z_1)\x_i}{(1+n^{-1}\Tr\Sigma R^{(i)}(z_1))^2}\prod_{j=2}^ps_n^{(i)}(w_j)+\Oprec(n^{-1+C\tau}),
\end{equation}
and also
\begin{equation}\label{eq:expansion of c}
    \mathbf{c}=\sum_{j=2}^p2c_*n^{1/3}\frac{n^{-3}\x_i^*R^{(i)}(z_1)(I+\widetilde m_n^{(i)}(z_1)\Sigma)^{-1}\Sigma R^{(i)}(z_j)R^{(i)}(z_j)\x_i}{(1+n^{-1}\Tr\Sigma R^{(i)}(z_1))(1+n^{-1}\Tr\Sigma R^{(i)}(z_j))}\prod_{\substack{2\leq l\leq p\\l\neq j}}s_n^{(i)}(w_l)+\Oprec(n^{-1+C\tau}).
\end{equation}
It remains to resolve the dependence of $\mathbf{a}$ on $\x_i$. The identity $A^{-1}-B^{-1}=A^{-1}(B-A)B^{-1}$ gives, for any $L\geq 1$,
\begin{align*}
    (I+\widetilde m_n\Sigma)^{-1}&=(I+\widetilde m_n^{(i)}\Sigma)^{-1}+\sum_{l=1}^L(\widetilde m_n^{(i)}-\widetilde m_n)^l\underbrace{(I+\widetilde m_n^{(i)}\Sigma)^{-l-1}\Sigma^l}_{\mathbf{A}_l}\\
    &\qquad+(\widetilde m_n^{(i)}-\widetilde m_n)^{L+1}\underbrace{(I+\widetilde m_n^{(i)}\Sigma)^{-L-1}(I+\widetilde m_n\Sigma)^{-1}\Sigma^{L+1}}_{\mathbf{A}_{L+1}}.
\end{align*}
Substituting this into the expression of $\mathbf{a}$ gives
\begin{align*}
\mathbf{a}&=\underbrace{\frac{n^{-1}\Tr(\x_i\x_i^*-\Sigma)(I+\widetilde m_n^{(i)}(z_1)\Sigma)^{-1}R^{(i)}(z_1)}{1+n^{-1}\x_i^*R^{(i)}(z_1)\x_i}\prod_{j=2}^ps_n(w_j)}_{\mathbf{a}_0}\\
    &\qquad+\sum_{l=1}^L\underbrace{(\widetilde m_n^{(i)}(z_1)-\widetilde m_n(z_1))^l\frac{n^{-1}\Tr(\x_i\x_i^*-\Sigma)\mathbf{A}_lR^{(i)}(z_1)}{1+n^{-1}\x_i^*R^{(i)}(z_1)\x_i}\prod_{j=2}^ps_n(w_j)}_{\mathbf{a}_l}\\
    &\qquad+\underbrace{(\widetilde m_n^{(i)}(z_1)-\widetilde m_n(z_1))^{L+1}\frac{n^{-1}\Tr(\x_i\x_i^*-\Sigma)\mathbf{A}_{L+1}R^{(i)}(z_1)}{1+n^{-1}\x_i^*R^{(i)}(z_1)\x_i}\prod_{j=2}^ps_n(w_j)}_{\mathbf{a}_{L+1}}.
\end{align*}
For every $l\geq 1$, since $\|\mathbf{A}_l\|_\op\prec 1$ and $\mathbf{A}_l$ is independent of $\x_i$, Assumption \ref{ass:A2} and Lemma \ref{lem:local law estimates} give
\[
    |\mathbf{a}_l|\prec n^{C\tau}|\widetilde m_n^{(i)}(z_1)-\widetilde m_n(z_1)|^ln^{-1}\|R^{(i)}(z_1)\|_F\prec n^{-1+C\tau}.
\]
On the other hand, since $\|\mathbf{A}_{L+1}\|_\op\prec 1$, we also have by Lemma \ref{lem:local law estimates}
\[
    |\mathbf{a}_{L+1}|\prec n^{-2L/3-2/3+C\tau}\|\x_i\x_i^*-\Sigma\|_\op n^{-1}\|R^{(i)}\|_1\prec n^{-2L/3+1/3+C\tau}.
\]
So taking $L$ large enough gives
\[
    \mathbf{a}=\mathbf{a}_0+\Oprec(n^{-1+C\tau}).
\]
Next (\ref{eq:s_N minor}) implies
\[
    \prod_{j=2}^p s_n(w_j)=\prod_{j=2}^p s_n^{(i)}(w_j)-\sum_{j=2}^pc_*n^{1/3}\frac{n^{-2}\x_i^*R^{(i)}(z_j)R^{(i)}(z_j)\x_i}{1+n^{-1}\x_i^*R^{(i)}(z_j)\x_i}\prod_{\substack{2\leq l\leq p\\l\neq j}}s_n^{(i)}(w_l)+\Oprec(n^{-2/3+C\tau}).
\]
Substituting this into the expression of $\mathbf{a}_0$ gives
\begin{align*}
    &\mathbf{a}_0=\underbrace{\frac{n^{-1}\Tr(\x_i\x_i^*-\Sigma)(I+\widetilde m_n^{(i)}(z_1)\Sigma)^{-1}R^{(i)}(z_1)}{1+n^{-1}\x_i^*R^{(i)}(z_1)\x_i}\prod_{j=2}^ps_n^{(i)}(w_j)}_{\mathbf{a}_{0,1}}\\
    &-\underbrace{\sum_{j=2}^pc_*n^{1/3}\frac{(n^{-1}\Tr(\x_i\x_i^*-\Sigma)(I+\widetilde m_n^{(i)}(z_1)\Sigma)^{-1}R^{(i)}(z_1))(n^{-2}\x_i^*R^{(i)}(z_j)R^{(i)}(z_j)\x_i)}{(1+n^{-1}\x_i^*R^{(i)}(z_1)\x_i)(1+n^{-1}\x_i^*R^{(i)}(z_j)\x_i)}\prod_{\substack{2\leq l\leq p\\l\neq j}}s_n^{(i)}(w_l)}_{\mathbf{a}_{0,2}}\\
    &+\Oprec(n^{-1+C\tau}).
\end{align*}
Finally, to resolve the dependence of both denominators on $\x_i$, note that we have the similar identity
\begin{align*}
    (1+n^{-1}\x_i^*R^{(i)}(z)\x_i)^{-1}&=(1+n^{-1}\Tr\Sigma R^{(i)}(z))^{-1}-\underbrace{\frac{n^{-1}\Tr(\x_i\x_i^*-\Sigma)R^{(i)}(z)}{(1+n^{-1}\Tr\Sigma R^{(i)}(z))^2}}_{\prec n^{-1/3+C\tau}}\\
    &\qquad+\underbrace{\frac{(n^{-1}\Tr(\x_i\x_i^*-\Sigma)R^{(i)}(z))^2}{(1+n^{-1}\Tr\Sigma R^{(i)}(z))^2(1+n^{-1}\x_i^*R^{(i)}(z)\x_i)}}_{\prec n^{-2/3+C\tau}}.
\end{align*}
Substituting this identity into the expressions of $\mathbf{a}_{0,1}$ and $\mathbf{a}_{0,2}$ gives
\begin{align*}
\mathbf{a}_{0,1}&=\underbrace{\frac{n^{-1}\Tr(\x_i\x_i^*-\Sigma)(I+\widetilde m_n^{(i)}(z_1)\Sigma)^{-1}R^{(i)}(z_1)}{1+n^{-1}\Tr\Sigma R^{(i)}(z_1)}\prod_{j=2}^ps_n^{(i)}(w_j)}_{\mathbf{i}}\\
    &\qquad-\underbrace{\frac{(n^{-1}\Tr(\x_i\x_i^*-\Sigma)(I+\widetilde m_n^{(i)}(z_1)\Sigma)^{-1}R^{(i)}(z_1))(n^{-1}\Tr(\x_i\x_i^*-\Sigma)R^{(i)}(z_1))}{(1+n^{-1}\Tr\Sigma R^{(i)}(z_1))^2}\prod_{j=2}^ps_n^{(i)}(w_j)}_{\mathbf{ii}}\\
    &\qquad+\Oprec(n^{-1+C\tau}),
\end{align*}
and similarly
\begin{align*}
    \mathbf{a}_{0,2}&=\underbrace{\sum_{j=2}^pc_*n^{1/3}\frac{(n^{-1}\Tr(\x_i\x_i^*-\Sigma)(I+\widetilde m_n^{(i)}(z_1)\Sigma)^{-1}R^{(i)}(z_1))(n^{-2}\x_i^*R^{(i)}(z_j)R^{(i)}(z_j)\x_i)}{(1+n^{-1}\Tr\Sigma R^{(i)}(z_1))(1+n^{-1}\Tr\Sigma R^{(i)}(z_j))}\prod_{\substack{2\leq l\leq p\\l\neq j}}s_n^{(i)}(w_l)}_{\mathbf{iii}}\\
    &\qquad+\Oprec(n^{-1+C\tau}).
\end{align*}
Putting everything together and taking expectation gives
\begin{align*}
    &\E[\mathbf{a}]+\E[\mathbf{b}]+\E[\mathbf{c}]=\E[\mathbf{i}]-\E[\mathbf{ii}]+\E[\mathbf{b}]-\E[\mathbf{iii}]+\E[\mathbf{c}]+\Oprec(n^{-1+C\tau})\\
    &=-\E[\mathbf{ii}]+2n^{-2}\E\left[\frac{\Tr\Sigma R^{(i)}(z_1)\Sigma(I+\widetilde m_n^{(i)}(z_1)\Sigma)^{-1}R^{(i)}(z_1)}{(1+n^{-1}\Tr\Sigma R^{(i)}(z_1))^2}\prod_{j=2}^ps_n^{(i)}(w_j)\right]\\
    &\qquad-\E[\mathbf{iii}]+\sum_{j=2}^p2c_*n^{1/3}n^{-3}\E\left[\frac{\Tr\Sigma R^{(i)}(z_1)(I+\widetilde m_n^{(i)}(z_1)\Sigma)^{-1}\Sigma R^{(i)}(z_j)R^{(i)}(z_j)}{(1+n^{-1}\Tr\Sigma R^{(i)}(z_1))(1+n^{-1}\Tr\Sigma R^{(i)}(z_j))}\prod_{\substack{2\leq l\leq p\\l\neq j}}s_n^{(i)}(w_l)\right]\\
    &\qquad+\Oprec(n^{-1+C\tau}),
\end{align*}
where we applied $\E[\mathbf{i}]=\E[\E[\mathbf{i}|X^{(i)}]]=0$ and evaluated $\E[\mathbf{b}]$ and $\E[\mathbf{c}]$ by first taking the expectation over $\x_i$, conditionally on $X^{(i)}$, in (\ref{eq:expansion of b}) and (\ref{eq:expansion of c}). Evaluating $\E[\mathbf{ii}]$ and $\E[\mathbf{iii}]$ in the same way, and recalling the expression for $\< \kappa_4 (\x_i), A \otimes B\>$ in the proof of  Lemma \ref{lem:2-to-2 norm}, we obtain
\begin{align*}
    &\E[\mathbf{a}]+\E[\mathbf{b}]+\E[\mathbf{c}]=-\underbrace{n^{-2}\E\left[\frac{\<\kappa_4(\x_i),(I+\widetilde m_n^{(i)}(z_1)\Sigma)^{-1}R^{(i)}(z_1)\otimes R^{(i)}(z_1)\>}{(1+n^{-1}\Tr\Sigma R^{(i)}(z_1))^2}\prod_{j=2}^ps_n^{(i)}(w_j)\right]}_{\prec n^{-2/3+C\tau}}\\
    &-\sum_{j=2}^p\underbrace{c_*n^{1/3}n^{-3}\E\left[\frac{\<\kappa_4(\x_i),(I+\widetilde m_n^{(i)}(z_1)\Sigma)^{-1}R^{(i)}(z_1)\otimes R^{(i)}(z_j)R^{(i)}(z_j)\>}{(1+n^{-1}\Tr\Sigma R^{(i)}(z_1))(1+n^{-1}\Tr\Sigma R^{(i)}(z_j))}\prod_{\substack{2\leq l\leq p\\ l\neq j}}s_n^{(i)}(w_l)\right]}_{\prec n^{-2/3+C\tau}}+\Oprec(n^{-1+C\tau}),
\end{align*}
where the above estimates follow from Lemma \ref{lem:2-to-2 norm} and Lemma \ref{lem:local law estimates}. Using the bounds
\[
    |(1+n^{-1}\Tr\Sigma R^{(i)})^{-1}+z\widetilde m_0|\prec n^{-1/3+C\tau},\quad \|(I+\widetilde m_n^{(i)}\Sigma)^{-1}-(I+m_*\Sigma)^{-1}\|_\op\prec n^{-1/3+C\tau}
\]
which follow from Lemmas \ref{lem:eigenvalue rigidity} and \ref{lem:local law estimates}, and applying also Lemmas \ref{lem:sherman-morrison} and \ref{lem:local law estimates}, we may replace $(1 + n^{-1} \Tr \Sigma R^{(i)} (z) )^{-1}$ by $-z\widetilde m_0 (z)$, $(I + \widetilde m_n^{(i)} \Sigma)^{-1}$ by $(I+m_*\Sigma)^{-1}$, $R^{(i)}$ by $R$, and $s_n^{(i)}$ by $s_n$, and obtain
\begin{align*}
    &\E[\mathbf{a}]+\E[\mathbf{b}]+\E[\mathbf{c}]=-(z_1\widetilde m_0(z_1))^2n^{-2}\E\left[\<\kappa_4(\x_i),(I+m_*\Sigma)^{-1}R(z_1)\otimes R(z_1)\>\prod_{j=2}^ps_n(w_j)\right]\\
    &-(z_1\widetilde m_0(z_1))\sum_{j=2}^p(z_j\widetilde m_0(z_j))c_*n^{1/3}n^{-3}\E\left[\<\kappa_4(\x_i),(I+m_*\Sigma)^{-1}R(z_1)\otimes R(z_j)R(z_j)\>\prod_{\substack{2\leq l\leq p\\ l\neq j}}s_n(w_l)\right]\\
    &+\Oprec(n^{-1+C\tau}),
\end{align*}
Now let $M=(I+m_*\Sigma)^{-1}$ and define
\[
    S:=\prod_{j=2}^ps_n(w_j),\quad S^{(i)}:=\prod_{j=2}^ps_n^{(i)}(w_j),\quad S_j:=\prod_{\substack{2\leq l\leq p\\ l\neq j}}s_n(w_l),\quad S_j^{(i)}:=\prod_{\substack{2\leq l\leq p\\ l\neq j}}s_n^{(i)}(w_l).
\]
By Lemmas \ref{lem:properties of m}, \ref{lem:eigenvalue rigidity}, and \ref{lem:local law estimates}, together with (\ref{eq:s_N minor}) and the deterministic bounds $|s_n (w)|, |s_n^{(i)} (w) |\leq Cn$ (valid since $|\Im w| \geq \tau$), the pairs $(M,S)$ and $(M,S_j)$ satisfy the assumptions of Lemma \ref{lem:kappa 4 expectation}, with $(s,s^{(i)} ) = (S,S^{(i)})$ and $(s,s^{(i)} ) = (S_j,S_j^{(i)})$, respectively. Hence, by Lemma \ref{lem:kappa 4 expectation} with $k = 1$ and $k=2$, $|\E[\mathbf{a}]+\E[\mathbf{b}]+\E[\mathbf{c}]|\prec n^{-5/6+C\tau}$, which completes the proof.
\end{proof}

\subsection*{Statement on AI use}
We used AI tools to help develop the simulation code, search the literature, refine the manuscript’s prose, and expedite some calculations. The authors take full responsibility for the accuracy and integrity of the final manuscript.

\subsection*{Acknowledgments}
This research was supported in part by NSF DMS-2142476. We would like to thank Elliot Paquette and Zhichao Wang for helpful conversations, and for the earlier collaboration \cite{fan2026anisotropic} on which these results depend.

\bibliographystyle{plain}
\bibliography{biblio}

\end{document}

%% file: Fig/fig_deformed_mp.tex
% ---------------------------------------------------------------------------
% Figure: edges of the deformed Marchenko--Pastur law as critical points of z_0.
% Setting: Sigma = diag(I_{n/2}, 6 I_{n/2}), gamma = n/N = 0.15.
% z_0(m) = -1/m + (gamma/2) (1/(1+m) + 6/(1+6m)).
% Critical points m_j and edges E_j = z_0(m_j) (computed numerically):
%   m_1 = -0.130812,  E_1 = 9.822624
%   m_2 = -0.229815,  E_2 = 3.261025
%   m_3 = -0.773850,  E_3 = 1.500357
%   m_4 = -1.404738,  E_4 = 0.465993
% Generated by fig_tikz.py.  Requires: \usepackage{pgfplots}, \usepgfplotslibrary{groupplots},
% \pgfplotsset{compat=1.18}.  Text is typeset in the document font at natural size.
% ---------------------------------------------------------------------------
\definecolor{mpBlue}{HTML}{2A78D6}
\definecolor{mpInk}{HTML}{0B0B0B}
\definecolor{mpInkTwo}{HTML}{52514E}
\definecolor{mpMuted}{HTML}{898781}
\definecolor{mpHair}{HTML}{C3C2B7}
\begin{tikzpicture}
\begin{groupplot}[
  group style={group size=2 by 1, horizontal sep=0.22cm, y descriptions at=edge left},
  scale only axis, height=0.36\linewidth,
  ymin=0.0, ymax=11.5,
  axis line style={draw=mpHair, line width=0.5pt}, tick style={draw=mpMuted, line width=0.4pt},
  tick label style={font=\small, text=mpInkTwo}, label style={text=mpInkTwo},
  clip mode=individual,
]
\nextgroupplot[
  width=0.58\linewidth,
  xmin=-2.0, xmax=0.02,
  axis x line*=bottom, axis y line*=left,
  xtick={-2,-1,-0.1666667,0}, xticklabels={$-2$,$-1$,$-\tfrac16$,$0$},
  ytick={0,2,4,6,8,10},
  xlabel={$m$}, ylabel={$E=z_0(m)$},
  xlabel style={yshift=5pt}, ylabel style={yshift=-4pt},
  legend style={at={(0.015,0.985)}, anchor=north west, draw=none, fill=none, font=\small,
    text=mpInk, row sep=3pt, inner sep=1pt}, legend cell align=left,
  legend image post style={xscale=0.9},
]
% poles of z_0
\draw[mpHair, line width=0.5pt] (axis cs:-1.0000000,0.0) -- (axis cs:-1.0000000,11.5);
\draw[mpHair, line width=0.5pt] (axis cs:-0.1666667,0.0) -- (axis cs:-0.1666667,11.5);
\draw[mpHair, line width=0.5pt] (axis cs:0.0000000,0.0) -- (axis cs:0.0000000,11.5);
% guides from the critical points to the density panel
\draw[mpHair, line width=0.5pt] (axis cs:-0.13081,9.82262) -- (axis cs:0.02,9.82262);
\draw[mpHair, line width=0.5pt] (axis cs:-0.22982,3.26103) -- (axis cs:0.02,3.26103);
\draw[mpHair, line width=0.5pt] (axis cs:-0.77385,1.50036) -- (axis cs:0.02,1.50036);
\draw[mpHair, line width=0.5pt] (axis cs:-1.40474,0.46599) -- (axis cs:0.02,0.46599);
% decreasing branches (z_0' < 0)
\addplot[mpMuted, line width=0.8pt, forget plot] coordinates {(-1.4047,0.466) (-1.3086,0.455) (-1.2376,0.422) (-1.1837,0.363) (-1.1423,0.272) (-1.1101,0.140) (-1.0853,-0.040) (-1.0660,-0.281) (-1.0511,-0.600)};
\addplot[mpMuted, line width=0.8pt, forget plot] coordinates {(-0.9933,12.094) (-0.9896,8.119) (-0.9838,5.560) (-0.9749,3.917) (-0.9687,3.334) (-0.9610,2.868) (-0.9513,2.496) (-0.9392,2.202) (-0.9242,1.972) (-0.9055,1.796) (-0.8820,1.664) (-0.8528,1.573) (-0.8170,1.518) (-0.7738,1.500)};
\addplot[mpMuted, line width=0.8pt, forget plot] coordinates {(-0.2298,3.261) (-0.2232,3.250) (-0.2174,3.217) (-0.2077,3.082) (-0.2000,2.844) (-0.1938,2.489) (-0.1846,1.335) (-0.1786,-0.598)};
\addplot[mpMuted, line width=0.8pt, forget plot] coordinates {(-0.1530,12.100) (-0.1492,11.078) (-0.1444,10.377) (-0.1383,9.961) (-0.1347,9.857) (-0.1308,9.823)};
% increasing branches (z_0' > 0): here E = z_0(m) lies outside supp mu_0 and m = tilde m_0(E)
\addplot[mpBlue, line width=1.7pt, line cap=round, forget plot] coordinates {(-2.0000,0.384) (-1.4047,0.466)};
\addplot[mpBlue, line width=1.7pt, line cap=round, forget plot] coordinates {(-0.7738,1.500) (-0.7046,1.534) (-0.6286,1.630) (-0.5540,1.780) (-0.4844,1.974) (-0.4309,2.169) (-0.3812,2.395) (-0.3315,2.674) (-0.2560,3.168) (-0.2412,3.238) (-0.2298,3.261)};
\addplot[mpBlue, line width=1.7pt, line cap=round, forget plot] coordinates {(-0.1308,9.823) (-0.1263,9.862) (-0.1214,9.979) (-0.1111,10.437) (-0.1006,11.157) (-0.0907,12.100)};
% critical points
\fill[mpInk] (axis cs:-0.13081,9.82262) circle[radius=1.9pt];
\node[anchor=south east, inner sep=1.5pt, text=mpInk] at (axis cs:-0.13681,9.70262) {$m_1$};
\fill[mpInk] (axis cs:-0.22982,3.26103) circle[radius=1.9pt];
\node[anchor=south, inner sep=1.5pt, text=mpInk] at (axis cs:-0.22982,3.44103) {$m_2$};
\fill[mpInk] (axis cs:-0.77385,1.50036) circle[radius=1.9pt];
\node[anchor=north, inner sep=1.5pt, text=mpInk] at (axis cs:-0.77385,1.32036) {$m_3$};
\fill[mpInk] (axis cs:-1.40474,0.46599) circle[radius=1.9pt];
\node[anchor=south, inner sep=1.5pt, text=mpInk] at (axis cs:-1.40474,0.62599) {$m_4$};
% legend
\addlegendimage{mpBlue, line width=1.7pt, line cap=round}
\addlegendentry{$z_0'(m)>0$:\ $E\notin\operatorname{supp}\mu_0$}
\addlegendimage{mpMuted, line width=0.8pt}
\addlegendentry{$z_0'(m)<0$}
\nextgroupplot[
  width=0.15\linewidth,
  xmin=0, xmax=0.7224,
  axis x line*=bottom, axis y line*=left, xtick=\empty, ytick={0,2,4,6,8,10}, yticklabels={},
  xlabel={density of $\mu_0$}, xlabel style={yshift=2pt},
]
\draw[mpHair, line width=0.5pt] (axis cs:0,9.82262) -- (axis cs:0.7224,9.82262);
\draw[mpHair, line width=0.5pt] (axis cs:0,3.26103) -- (axis cs:0.7224,3.26103);
\draw[mpHair, line width=0.5pt] (axis cs:0,1.50036) -- (axis cs:0.7224,1.50036);
\draw[mpHair, line width=0.5pt] (axis cs:0,0.46599) -- (axis cs:0.7224,0.46599);
\addplot[draw=none, fill=mpBlue, fill opacity=0.16, forget plot] coordinates {(0.0000,0.4660) (0.2947,0.4831) (0.5098,0.5306) (0.6302,0.6049) (0.6594,0.6537) (0.6689,0.7118) (0.6641,0.7595) (0.6497,0.8136) (0.5912,0.9445) (0.4902,1.1089) (0.3721,1.2646) (0.2729,1.3691) (0.1787,1.4426) (0.0884,1.4860) (0.0000,1.5004)} -- cycle;
\addplot[mpBlue, line width=1.0pt, forget plot] coordinates {(0.0000,0.4660) (0.2947,0.4831) (0.5098,0.5306) (0.6302,0.6049) (0.6594,0.6537) (0.6689,0.7118) (0.6641,0.7595) (0.6497,0.8136) (0.5912,0.9445) (0.4902,1.1089) (0.3721,1.2646) (0.2729,1.3691) (0.1787,1.4426) (0.0884,1.4860) (0.0000,1.5004)};
\addplot[draw=none, fill=mpBlue, fill opacity=0.16, forget plot] coordinates {(0.0000,3.2610) (0.0241,3.2893) (0.0461,3.3719) (0.0648,3.5036) (0.0799,3.6819) (0.0911,3.9008) (0.0988,4.1656) (0.1049,4.8599) (0.1020,5.5117) (0.0929,6.3393) (0.0775,7.3577) (0.0592,8.3258) (0.0435,8.9880) (0.0285,9.4548) (0.0141,9.7312) (0.0070,9.7999) (0.0000,9.8226)} -- cycle;
\addplot[mpBlue, line width=1.0pt, forget plot] coordinates {(0.0000,3.2610) (0.0241,3.2893) (0.0461,3.3719) (0.0648,3.5036) (0.0799,3.6819) (0.0911,3.9008) (0.0988,4.1656) (0.1049,4.8599) (0.1020,5.5117) (0.0929,6.3393) (0.0775,7.3577) (0.0592,8.3258) (0.0435,8.9880) (0.0285,9.4548) (0.0141,9.7312) (0.0070,9.7999) (0.0000,9.8226)};
\node[anchor=west, inner sep=2pt, font=\small, text=mpInk] at (axis cs:0.7224,9.82262) {$E_1$ (right edge)};
\node[anchor=west, inner sep=2pt, font=\small, text=mpInk] at (axis cs:0.7224,3.26103) {$E_2$ (left edge)};
\node[anchor=west, inner sep=2pt, font=\small, text=mpInk] at (axis cs:0.7224,1.50036) {$E_3$ (right edge)};
\node[anchor=west, inner sep=2pt, font=\small, text=mpInk] at (axis cs:0.7224,0.46599) {$E_4$ (left edge)};
\end{groupplot}
\end{tikzpicture}